\documentclass[11pt]{amsart}
\usepackage{}
\usepackage{amssymb}

\usepackage{tikz-cd}
\tikzset{
  symbol/.style={
    draw=none,
    every to/.append style={
      edge node={node [sloped, allow upside down, auto=false]{$#1$}}}
  }
}

\usepackage{amsmath}
\usepackage{txfonts}

\input xy
\xyoption{all}

\usepackage{amsfonts}
\usepackage{mathrsfs}

\usepackage{latexsym}
\usepackage{graphicx}
\usepackage{amscd,amssymb,amsmath,amsbsy,amsthm}
\usepackage[all]{xy}
\usepackage[colorlinks,plainpages,backref,urlcolor=blue]{hyperref}
\usepackage{verbatim}

\usepackage{tikz}
\usetikzlibrary{arrows,calc}
\usetikzlibrary{shapes.geometric}
\tikzset{
>=stealth',
help lines/.style={dashed, thick},
axis/.style={<->},
important line/.style={thick},
connection/.style={thick, dotted},
}

\newcommand{\nc}{\newcommand}
\nc{\rnc}{\renewcommand}
\nc{\bb}[1]{{\mathbb #1}}
\nc{\bbA}{\bb{A}}\nc{\bbB}{\bb{B}}\nc{\bbC}{\bb{C}}\nc{\bbD}{\bb{D}}
\nc{\bbE}{\bb{E}}\nc{\bbF}{\bb{F}}\nc{\bbG}{\bb{G}}\nc{\bbH}{\bb{H}}
\nc{\bbI}{\bb{I}}\nc{\bbJ}{\bb{J}}\nc{\bbK}{\bb{K}}\nc{\bbL}{\bb{L}}
\nc{\bbM}{\bb{M}}\nc{\bbN}{\bb{N}}\nc{\bbO}{\bb{O}}\nc{\bbP}{\bb{P}}
\nc{\bbQ}{\bb{Q}}\nc{\bbR}{\bb{R}}\nc{\bbS}{\bb{S}}\nc{\bbT}{\bb{T}}
\nc{\bbU}{\bb{U}}\nc{\bbV}{\bb{V}}\nc{\bbW}{\bb{W}}\nc{\bbX}{\bb{X}}
\nc{\bbY}{\bb{Y}}\nc{\bbZ}{\bb{Z}}
\nc{\mbf}[1]{{\mathbf #1}}
\nc{\bfA}{\mbf{A}}\nc{\bfB}{\mbf{B}}\nc{\bfC}{\mbf{C}}\nc{\bfD}{\mbf{D}}
\nc{\bfE}{\mbf{E}}\nc{\bfF}{\mbf{F}}\nc{\bfG}{\mbf{G}}\nc{\bfH}{\mbf{H}}
\nc{\bfI}{\mbf{I}}\nc{\bfJ}{\mbf{J}}\nc{\bfK}{\mbf{K}}\nc{\bfL}{\mbf{L}}
\nc{\bfM}{\mbf{M}}\nc{\bfN}{\mbf{N}}\nc{\bfO}{\mbf{O}}\nc{\bfP}{\mbf{P}}
\nc{\bfQ}{\mbf{Q}}\nc{\bfR}{\mbf{R}}\nc{\bfS}{\mbf{S}}\nc{\bfT}{\mbf{T}}
\nc{\bfU}{\mbf{U}}\nc{\bfV}{\mbf{V}}\nc{\bfW}{\mbf{W}}\nc{\bfX}{\mbf{X}}
\nc{\bfY}{\mbf{Y}}\nc{\bfZ}{\mbf{Z}}
\nc{\bfa}{\mbf{a}}\nc{\bfb}{\mbf{b}}\nc{\bfc}{\mbf{c}}\nc{\bfd}{\mbf{d}}
\nc{\bfe}{\mbf{e}}\nc{\bff}{\mbf{f}}\nc{\bfg}{\mbf{g}}\nc{\bfh}{\mbf{h}}
\nc{\bfi}{\mbf{i}}\nc{\bfj}{\mbf{j}}\nc{\bfk}{\mbf{k}}\nc{\bfl}{\mbf{l}}
\nc{\bfm}{\mbf{m}}\nc{\bfn}{\mbf{n}}\nc{\bfo}{\mbf{o}}\nc{\bfp}{\mbf{p}}
\nc{\bfq}{\mbf{q}}\nc{\bfr}{\mbf{r}}\nc{\bfs}{\mbf{s}}\nc{\bft}{\mbf{t}}
\nc{\bfu}{\mbf{u}}\nc{\bfv}{\mbf{v}}\nc{\bfw}{\mbf{w}}\nc{\bfx}{\mbf{x}}
\nc{\bfy}{\mbf{y}}\nc{\bfz}{\mbf{z}}

\newcommand{\op}{\text{op}}

\nc{\mcal}[1]{{\mathcal #1}}
\nc{\calA}{\mcal{A}}\nc{\calB}{\mcal{B}}\nc{\calC}{\mcal{C}}\nc{\calD}{\mcal{D}}
\nc{\calE}{\mcal{E}} \nc{\calF}{\mcal{F}}\nc{\calG}{\mcal{G}}\nc{\calH}{\mcal{H}}
\nc{\calI}{\mcal{I}}\nc{\calJ}{\mcal{J}}\nc{\calK}{\mcal{K}}\nc{\calL}{\mcal{L}}
\nc{\calM}{\mcal{M}}\nc{\calN}{\mcal{N}}\nc{\calO}{\mcal{O}}\nc{\calP}{\mcal{P}}
\nc{\calQ}{\mcal{Q}}\nc{\calR}{\mcal{R}}\nc{\calS}{\mcal{S}}\nc{\calT}{\mcal{T}}
\nc{\calU}{\mcal{U}}\nc{\calV}{\mcal{V}}\nc{\calW}{\mcal{W}}\nc{\calX}{\mcal{X}}
\nc{\calY}{\mcal{Y}}\nc{\calZ}{\mcal{Z}}
\nc{\fA}{\frak{A}}\nc{\fB}{\frak{B}}\nc{\fC}{\frak{C}} \nc{\fD}{\frak{D}}
\nc{\fE}{\frak{E}}\nc{\fF}{\frak{F}}\nc{\fG}{\frak{G}}\nc{\fH}{\frak{H}}
\nc{\fI}{\frak{I}}\nc{\fJ}{\frak{J}}\nc{\fK}{\frak{K}}\nc{\fL}{\frak{L}}
\nc{\fM}{\frak{M}}\nc{\fN}{\frak{N}}\nc{\fO}{\frak{O}}\nc{\fP}{\frak{P}}
\nc{\fQ}{\frak{Q}}\nc{\fR}{\frak{R}}\nc{\fS}{\frak{S}}\nc{\fT}{\frak{T}}
\nc{\fU}{\frak{U}}\nc{\fV}{\frak{V}}\nc{\fW}{\frak{W}}\nc{\fX}{\frak{X}}
\nc{\fY}{\frak{Y}}\nc{\fZ}{\frak{Z}}
\nc{\fa}{\frak{a}}\nc{\fb}{\frak{b}}\nc{\fc}{\frak{c}} \nc{\fd}{\frak{d}}
\nc{\fe}{\frak{e}}\nc{\fFf}{\frak{f}}\nc{\fg}{\frak{g}}\nc{\fh}{\frak{h}}
\nc{\fri}{\frak{i}}\nc{\fj}{\frak{j}}\nc{\fk}{\frak{k}}\nc{\fl}{\frak{l}}
\nc{\fm}{\frak{m}}\nc{\fn}{\frak{n}}\nc{\fo}{\frak{o}}\nc{\fp}{\frak{p}}
\nc{\fq}{\frak{q}}\nc{\fr}{\frak{r}}\nc{\fs}{\frak{s}}\nc{\ft}{\frak{t}}
\nc{\fu}{\frak{u}}\nc{\fv}{\frak{v}}\nc{\fw}{\frak{w}}\nc{\fx}{\frak{x}}
\nc{\fy}{\frak{y}}\nc{\fz}{\frak{z}}

\newtheorem{theorem}{Theorem}[section]
\newtheorem{lemma}[theorem]{Lemma}
\newtheorem{corollary}[theorem]{Corollary}
\newtheorem{prop}[theorem]{Proposition}

\newtheorem{assumption}[theorem]{Assumption}

\theoremstyle{definition}
\newtheorem{definition}[theorem]{Definition}
\newtheorem{example}[theorem]{Example}
\newtheorem{remark}[theorem]{Remark}

\DeclareMathOperator{\Dist}{Dist}

\DeclareMathOperator{\sph}{sph}

\DeclareMathOperator{\Image}{Im} \DeclareMathOperator{\Sym}{Sym}

\DeclareMathOperator{\Char}{char}

\DeclareMathOperator{\Int}{int}

\DeclareMathOperator{\Hom}{{Hom}}

\DeclareMathOperator{\fac}{{fac}}
\DeclareMathOperator{\loc}{{loc}}

\DeclareMathOperator{\Spec}{{Spec}}

\DeclareMathOperator{\Fr}{\mathrm{Fr}}

\DeclareMathOperator{\SH}{SH}

\DeclareMathOperator{\fin}{fin}

\DeclareMathOperator{\Gr}{Gr}

\DeclareMathOperator{\inc}{in}
\DeclareMathOperator{\out}{out}

\DeclareMathOperator{\colim}{colim}

\newcommand{\Omit}[1]{}

\DeclareMathOperator{\Rep}{Rep}
\DeclareMathOperator{\Res}{Res}

\newcommand{\surj}{\twoheadrightarrow}
\newcommand{\inj}{\hookrightarrow}

\newcommand{\pt}{\text{pt}}

\newcommand{\PP}{\bbP}

\newcommand{\Z}{\bbZ}
\newcommand{\C}{\bbC}

\newcommand{\Q}{\bbQ}
\newcommand{\N}{\bbN}

\usepackage{enumerate} 

\newcount\cols
{\catcode`,=\active\catcode`|=\active
 \gdef\Young(#1){\hbox{$\vcenter
 {\mathcode`,="8000\mathcode`|="8000
  \def,{\global\advance\cols by 1 &}%
  \def|{\cr
        \multispan{\the\cols}\hrulefill\cr
        &\global\cols=2 }%
  \offinterlineskip\everycr{}\tabskip=0pt
  \dimen0=\ht\strutbox \advance\dimen0 by \dp\strutbox
  \halign
   {\vrule height \ht\strutbox depth \dp\strutbox##
    &&\hbox to \dimen0{\hss$##$\hss}\vrule\cr
    \noalign{\hrule}&\global\cols=2 #1\crcr
    \multispan{\the\cols}\hrulefill\cr%
   }
 }$}}
}

\definecolor{GPTcolor}{rgb}{0.0,0.45,0.25}

\newcommand{\btau}{\boldsymbol{\tau}}
\newcommand{\tw}{\mathrm{tw}}
\DeclareMathOperator{\Tr}{Tr}

\title{Frobenii on shuffle algebras in positive characteristic}

\author[Y.~Yang]{Yaping~Yang}
\address{The University of Melbourne,
	School of Mathematics and Statistics,
	813 Swanston Street, Parkville VIC 3010,
	Australia}
\email{yaping.yang1@unimelb.edu.au}

\author[G.~Zhao]{Gufang~Zhao}
\address{The University of Melbourne,
	School of Mathematics and Statistics,
	813 Swanston Street, Parkville VIC 3010,
	Australia}
\email{gufangz@unimelb.edu.au}

\date{\today}

\begin{document}
\begin{abstract} 
  For each quiver and each formal group law, the authors introduced a shuffle algebra in an earlier work \cite{YZ14} as a generalization of affine quantum groups. In the present paper, assuming the target ring has characteristic $p$, we construct explicitly, for each subgroup $H\cong(\bbZ/p)^d$ of the $p$-torsion points of the associated formal group whose non-zero points are invertible in the target ring, an algebra homomorphism between two shuffle algebras. It is defined on the $H$-invariant subalgebra and factors through the corresponding Brauer quotient. The map shrinks the $\bbN^I$-grading by $|H|$, where $I$ is the set of simple roots. We provide three examples. In the first, the formal group laws arise from Morava $E$-theories, and the map lowers the height of the formal group law by $d$. In the second, the formal group law is additive, and on the subalgebra of constant loops the map recovers the Frobenius homomorphism on the positive part of the hyperalgebra of a semisimple algebraic group over $\mathbb{F}_p$. In the third, the group $H$ degenerates to the infinitesimal group scheme $\alpha_p$, the kernel of the Frobenius morphism of the additive group. The $H$-invariants are replaced by the kernel of a derivation $D$ satisfying $D^p=0$, and the map identifies the homology $\ker D/\operatorname{im}D^{p-1}$ with the shuffle algebra associated to the second Frobenius twist of $F$. In an appendix, we show that when $H\cong\mathbb Z/p\mathbb Z$ and the quantization parameters are specialized to points of $H$, the construction extends to the entire shuffle algebra in arbitrary characteristic. This specialization is the formal group analogue of specializing the quantum parameter at a root of unity. 
  \end{abstract}

\maketitle
\tableofcontents

\section{Introduction}
Representations of algebraic groups in positive characteristic are well known to behave differently from those in characteristic zero.  Contributing to the complexity and simultaneously bringing in new structures is the Frobenius endomorphism of algebraic groups over fields of positive characteristic. Such a Frobenius homomorphism induces an algebra endomorphism of the distribution algebra of the algebraic group. 
In the present paper, we explore the existence of analogous Frobenius maps in affine-type quantum groups associated to a formal group law over a base ring of positive characteristic. The purpose of the paper is to make formulas and calculations explicit in the shuffle algebra realization of affine-type quantum groups. The conceptual reason why the map $\Phi$ of Theorem~\ref{prop:grouphomF} below is an algebra homomorphism is the Brauer quotient in characteristic $p$ (\S\ref{sec:Brauer}). 

The map $\Phi$ of Theorem~\ref{prop:grouphomF} has the following description. The $v$-graded piece of the shuffle algebra is the ring of functions on $I$-coloured effective divisors of degree $v$ on the formal group of $F$, and $\star_F$ is a sum over the ways of splitting such a divisor into two. The substitution defining $\Phi$ restricts a function to the divisors pulled back along the isogeny $f_H$ of \S\ref{subsec:Lubin} (the quotient by $H$ if $H\neq0$, the Frobenius if $H=0$). A cyclic group of order $p$ permutes the splittings of such a divisor. Those which it fixes are pulled back from the quotient. The others form orbits of size $p$ whose contributions to the product of two $H$-invariant functions are equal, so they cancel in characteristic $p$. 
The shuffle factor of the target is the norm of that of $F$ along $f_H$, raised to the $p$-th power. 
The parameters transform in the same way, $\btau\mapsto f_H(\btau)^p$ (Corollary~\ref{cor:PhiRes}).

\subsection{} Let $F$ be a formal group law over a commutative ring $R$ and let $Q=(I, H)$ be a quiver, where $I$ is the set of vertices and $H$ is the set of arrows. Associated to $(R, F)$ and $Q$, there is a shuffle algebra $(\SH_{R[\![\btau]\!]}, \star_F)$, with quantization parameters $\btau=(\tau_1, \ldots, \tau_k)$, constructed in \cite{YZ14} and briefly recalled in \S~\ref{subsec:shuffle} for the convenience of the reader.
The shuffle algebra provides a combinatorial and algebraic approach to expressing the geometrically defined multiplication of the cohomological Hall algebra associated with the preprojective algebra of the quiver $Q$. The shuffle algebra is analogous to the positive part of an affine-type quantum group. 

The shuffle algebra $(\SH_{R[\![\btau]\!]}, \star_{F})$ is graded by $\bbN^I$. For each $v=(v^i)_{i\in I}\in \bbN^I$, the $v$-graded piece is the ring of symmetric power series 
$\SH_{R[\![\btau]\!], v}
=R[\![\btau]\!]
[\![x^i_s]\!]_{i\in I, s=1, \ldots, v^i}^{\prod_{i\in I}\fS_{v^i}}, 
$ where the symmetric group $\fS_{v^i}$ acts by permuting the variables $\{x^i_s\}_{s=1, 2, \ldots, v^i}$. The shuffle multiplication $$\star_F: \SH_{R[\![\btau]\!], v_1}\otimes \SH_{R[\![\btau]\!], v_2}\to \SH_{R[\![\btau]\!], v_1+v_2}, \forall v_1, v_2\in \bbN^I$$  depends on $F$; see \eqref{mul:starF} for the definition of $\star_F$. 

\subsection{}\label{intro:1.2}
Let $R_1$ be a complete local Noetherian $R$-algebra
with residue characteristic $p$.

Fix a group homomorphism
\[
\alpha:\Z/p\Z\longrightarrow {}_pF(R_1),
\]
where ${}_pF(R_1)$ denotes the group of $p$-torsion points
of $F$ over $R_1$. Write $\xi:=\alpha(1)$ and
$H:=\operatorname{Im}(\alpha)$. Thus, either $\alpha=0$,
in which case $\xi=0$ and $H=0$, or $\alpha\neq0$,
in which case $H\cong\Z/p\Z$ is generated by $\xi$.
Associated to $\alpha$ is the power series
\[
f_H(x):=\prod_{a\in\Z/p\Z}(x+_F\alpha(a)).
\]
In particular, $f_H(x)=x^p$ when $\alpha=0$.
See \S\ref{subsec:Lubin} for details.

Let $\tilde{R}$ be a commutative ring  satisfying assumption \ref{assump:tildeR}. In particular, $\Char(\tilde{R})=p$ and there is a ring homomorphism from $R$ to $\tilde{R}$. 

In Theorem~\ref{prop:grouphomF}, in the case where $\alpha=0$ and the quantization parameters $\btau$ are all zero, we construct an algebra homomorphism $\Phi$ from  $(\SH_{R}, \star_F)$ to another shuffle algebra. The target shuffle algebra is closely related to the shuffle algebra $(\SH_{\tilde{R}}, \star_{F^{(2)}})$, where $F^{(2)}$ is the second Frobenius twist of $F$ (see Example~\ref{cor:fin_non-deformed}). The homomorphism $\Phi$ shrinks the $\bbN^I$-grading of $\SH_{R}$ by $p$. That is, \begin{enumerate}
\item If $p\nmid v$, then $\Phi_{v}$ maps the $v$-graded piece $\SH_{R, v}$ to zero. 
\item If $p\mid v$, $\Phi_{v}$ is a map from $\SH_{R, v}$  to $\SH_{\tilde{R}, \frac{v}{p}}$. 
\end{enumerate}

Let $(\SH^{\fin}_{R}, \star_{F})\subset (\SH_{R}, \star_{F})$ be the subalgebra of constant loops, which is generated by the elements $\{1_{ne_i}\mid n\in \bbN, i\in I\}$. Here $e_i$ is the simple root at $i\in I$. Then, $\Phi$ (with $\btau=0$) induces an algebra homomorphism 
\[
\Phi: 
(\SH^{\fin}_{R}, \star_{F})\to 
(\SH^{\fin}_{\tilde{R}}, \star_{F^{(2)}}), 
\]
for any formal group law $F$. 

Consider the special case when $R=\tilde{R}=\mathbb{F}_p$, the finite field with $p$ elements, and let $F=F_a$ be the additive formal group law. For the comparison with Lie theory, we use the sign twisted additive shuffle algebra $(\SH_{\mathbb{F}_p[\![\btau]\!]}, \star^{\tw})$ of Definition~\ref{def:twisted}, whose multiplication differs from the untwisted one by a sign coming from the Euler--Ringel form, specified in \cite[\S5.6]{YZ14}. 
We take its subalgebra $(\SH^{\fin}_{\mathbb{F}_p[\![\btau]\!]}, \star^{\tw})\subset (\SH_{\mathbb{F}_p[\![\btau]\!]}, \star^{\tw})$ of constant loops, which is generated by the elements $\{1_{ne_i}\mid n\in \bbN, i\in I\}$. It is known that this subalgebra is independent of $\btau$: it is the image of the positive part of the hyperalgebra of the Lie algebra $\fg$ associated with $Q$ (recalled below), with scalars extended to $\mathbb{F}_p[\![\btau]\!]$, under the homomorphism of Lemma~\ref{lem:gtoSH}. This reflects the fact that the Yangian of $\fg$ contains $U(\fg)$; see \S\ref{subsec:additive}. The resulting algebra is denoted by $(\SH^{\fin}_{R[\![\btau]\!]}, \star^{\tw})$. Caution: This is different from the algebra $(\SH^{\fin}_{R}, \star^{\tw})$ (see Remark \ref{rmk:ordering}). The homomorphism $\Phi$ in Theorem~\ref{prop:grouphomF}, in the case $\alpha\neq0$, restricted to the subalgebra of constant loops, is an algebra homomorphism
\[
\Phi: (\SH^{\fin}_{R[\![\btau]\!]}, \star^{\tw})\to (\SH^{\fin}_{R[\![\btau]\!]}, \star^{\tw}).
\]

Let $G$ be a split semisimple algebraic group over the finite field $\mathbb{F}_p$ and let $\fg$ be its Lie algebra. Let $U(\fg)_{\mathbb{F}_p}$ be the algebra of distributions on $G$ supported at the identity, which is also known as the hyperalgebra. 
The Frobenius morphism on $G$ induces an algebra homomorphism  $\Fr: U(\fg)_{\mathbb{F}_p}\to U(\fg)_{\mathbb{F}_p}$. Let $e_i$ be the Chevalley generators of the positive part of $ U(\fg)_{\bbQ}$. 

Under the Frobenius $\Fr$, we have that the divided powers $e_i^{(n)}:=\frac{e_i^n}{n!}$ go to either $0$ if $p\nmid n$, or to $e_i^{(\frac{n}{p})}$ if $p|n$ (see Proposition \ref{prop:Frg}). The Frobenius homomorphism  $\Phi$ on the subalgebra $(\SH^{\fin}_{R[\![\btau]\!]}, \star^{\tw})$ recovers the above Frobenius $\Fr$ on the positive part $U(\fg)^+_{\mathbb{F}_p}$ (Proposition~\ref{prop:recover_hyper}). The set of dimension vectors $\bbN^I$ is identified with the positive cone of the root lattice, and the divided powers $e_i^{(n)}$ in $U(\fg)^+_{\mathbb{F}_p}$ correspond to the elements $1_{ne_i}$ in $\SH^{\fin}_{R[\![\btau]\!]}$. Thus, the homomorphism $\Phi$ should be thought of as an affinization of the Frobenius on hyperalgebras.

\subsection{}\label{introsec1.3}
Assume that the quantization parameters $\btau$ are formal variables (for parameters specialized at torsion points, see \S\ref{subsec:rootsof1} and Appendix~\ref{app:resonance}). Let $E_n$ be the Morava $E$-theory associated to the universal deformation of a height $n$ formal group law over a perfect field of characteristic $p$. Let $R$ be the coefficient ring of $E_n$. For each integer $t$ such that $0\leq t<n$, Stapleton in  \cite{St} (reviewed in \S\ref{subse:st}) constructed a ring $C_t$, which plays an important role in constructing the transchromatic character map from Morava $E$-theory of height $n$ to Morava $E$-theory of height $t$, generalizing the  character map of Hopkins, Kuhn, and Ravenel that lands in a height 0  cohomology theory. The ring $C_t$ is a colimit, over $k$, of localizations of the rings
\[
L_{K(t)} E_n^0 \otimes _{E_n^0} E_n^0(B(\Z/p^k)^{n-t}),
\] (see \S\ref{subse:st}), where $L_{K(t)}(E_n)$ is the localization of $E_n$ with respect to Morava $K(t)$-theory. Let $R_d$ be the quotient of $E_n^0(B(\Z/p)^d)$ which classifies level-$(\Z/p)^d$-structures on the formal group of $E_n$ (Definition~\ref{def:Rd}); for example, $R_1=R[\![\xi]\!]/(\langle p\rangle_F(\xi))$, where $\langle p\rangle_F(x):=[p]_F(x)/x$. The ring $R_d$ is a complete regular local ring, and there are ring homomorphisms $
R\to R_d\to C_{n-d}$.

Let $\tilde{R}_d:=C_{n-d}/(p)$ be the quotient ring of $C_{n-d}$ by the ideal generated by $p$. It is discussed in Remark \ref{rem:tilR0} that $\tilde{R}_d$ is non-zero if $0<d<n$. 
Let $H\subset {}_p F(R_d):=\Hom_{R\text{-alg}}(R[\![x]\!]/[p]_F(x), R_d)$ be the image of the universal level structure; it is isomorphic to $(\Z/p)^d$. By a theorem of Lubin, there is a formal group law $F_H$ defined over $R_d$, such that $f_{H}: F\to F_H$ \eqref{def:f_H2} is a homomorphism of formal group laws (Lemma~\ref{lem:iterLubin}).

The group $H$ acts on $\SH_{R_d[\![\btau]\!], v}$ via $+_{F}$, for each $v\in \bbN^I$. Let $\SH_{R_d[\![\btau]\!]}^H$ denote the $H$-invariant functions. Theorem~\ref{thm2} and Corollary \ref{cor:MoravaPhi} imply that there is an algebra homomorphism 
\[
\Phi^{[d]}: (\SH_{R_d[\![\btau]\!]}^H, \star_{F})\to (\SH_{C_{n-d}/(p)[\![\btau]\!], \tilde{\loc}}, \star^{(d)}_{F_H}), \text{for any $0<d<n$,}
\] where the target, a localized shuffle algebra (Definition~\ref{def:stard}), is closely related to the shuffle algebra $(\SH_{C_{n-d}/(p)[\![\btau]\!]}, \star_{F_H^{(d)}})$ as discussed in Corollary \ref{cor:PhiRes}, where  $F_H^{(d)}$ is the $d$-th Frobenius twist of the formal group law $F_H$. Similarly to the homomorphism discussed in \S\ref{intro:1.2}, $\Phi^{[d]}$ shrinks the $\bbN^I$-grading by $p^d$. In particular, if $p^d\nmid v$, then $\Phi_{v}^{[d]}$ maps the $v$-graded piece $\SH_{R_d[\![\btau]\!], v}$ to zero. 
\subsection{} 
Both constructions in \S\ref{intro:1.2} and \S\ref{introsec1.3} are special cases of a more general version of the algebra homomorphism, as stated in Theorem~\ref{prop:grouphomF} and Theorem~\ref{thm2}. The goal of the present paper is to focus on explicit formulas in terms of shuffle algebras and formal group laws. A geometric interpretation of the construction is expected to follow from \cite{YZ14}, which we do not pursue here.

In Appendix~\ref{sec:alphap}, we study the specialization $\xi=0$
in characteristic $p$, keeping the quantization parameters formal.
Assume that the Hasse invariant $h_F$, the coefficient of $x^p$
in $[p]_F(x)$, vanishes. This holds, for example, for the additive
formal group law and for any formal group law of height at least
two over a field. The Frobenius kernel of $F$ is then isomorphic
to $\alpha_p$ (Lemma~\ref{ah:lem:phi}). Its invariants are the
kernel of the derivation $D_F$ induced by simultaneous translation
in $F$, and $D_F^p=0$.

The diagonal restriction $\Phi|_{\xi=0}$ is an algebra
homomorphism on $\ker D_F$. Moreover, it induces an algebra
isomorphism between the homology $\ker D_F/\operatorname{im}D_F^{p-1}$
and the shuffle algebra associated to the second Frobenius twist
$F^{(2)}$ after the base change $\mathbf{s}\mapsto\btau^{p^2}$
(Theorem~\ref{ah:thm:main}). 
This homology is the infinitesimal analogue of the Brauer quotient.
In the additive case, $D_F=\sum_{i,s}\partial/\partial x_s^i$
is the lowering operator in the $\mathfrak{sl}_2$-action
of Elias and Qi~\cite[(1.3)]{EQ}.

In Appendix~\ref{app:resonance}, we consider the case where
$H\cong\Z/p\Z$ and the quantization parameters are specialized
to points of $H$ such that the induced parameter $t_i$
at each vertex $i\in I$ is nonzero
(see \S\ref{subsec:NotaSets}).
This specialization is the formal group analogue of
specializing the quantum parameter at a root of unity.
In this case, $\Phi$ is an algebra homomorphism on the
entire shuffle algebra, without any restriction on the
characteristic of the target ring
(Theorem~\ref{thm:general}(2) and
Lemma~\ref{lem:unevenvanish}).

\subsection{}
We record some further features of the construction. 

For $H\cong(\bbZ/p)^d$, the map $\Phi^{[d]}$ of
Theorem~\ref{thm2} divides the $\bbN^I$-degree by $p^d$
and lowers the height of the formal group law by $d$
(\S\ref{sec:Morava}).
Such a rescaling of degrees is a general feature of maps
of Frobenius type in representation theory.
The lowering of the height requires the existence of a
level structure, which in turn imposes a constraint on
the height of the formal group law in the source. 

In the additive polynomial case, the restriction of $\Phi$
to constant loops recovers the Frobenius homomorphism on
the positive part of the distribution algebra
(Proposition~\ref{prop:recover_hyper}). 
Thus, Proposition~\ref{prop:recover_hyper} provides a lift
of the Frobenius homomorphism on the distribution algebra
to the loop level. It also suggests a geometric origin
of this Frobenius homomorphism in terms of the Brauer
morphism for a cyclic group acting on a quiver variety.
In the present paper, we focus on explicit formulas and
leave the geometric interpretation for future work.

For $\alpha\neq0$, Theorem~\ref{prop:grouphomF} holds,
with the same proof, for the shuffle algebras of
Remark~\ref{rmk:otherkernels}.
In these algebras, the shuffle factor is a product over
pairs $(s,r)$, with $x_s$ a variable of the first factor
and $x_r$ a variable of the second.
Each term depends only on the colours of $s$ and $r$
and on the difference $x_s-_Fx_r$.
Examples include the shuffle algebras describing the
cohomological Hall algebras of quivers without
potential~\cite{KS}.
The shuffle factor of the target is the norm of the
original shuffle factor along $f_H$, raised to the
$p$-th power. 


We point out a similarity with the $p$-curvature
of periodic pencils of flat connections studied
in~\cite{EV}. In Theorem~\ref{prop:grouphomF}, each
quantization parameter $\tau$ is replaced in the
target shuffle factor by $f_H(\tau)^p$. For the
additive formal group law, we have
\[
f_H(\tau)=\prod_{a\in\mathbb F_p}(\tau+a\xi)
=\tau^p-\xi^{p-1}\tau
=\xi^p(s^p-s),\qquad s=\tau/\xi.
\]
The same Artin--Schreier map appears, up to sign,
in the description of the spectrum of the $p$-curvature
in~\cite[Theorem~3.3]{EV}. In both cases, its appearance
reflects the translation symmetry $s\mapsto s+1$
in characteristic $p$.
At $\xi=0$, the isogeny $f_H$ degenerates to the
Frobenius $\tau\mapsto\tau^p$
(Appendix~\ref{sec:alphap}).

We now comment on the scope of our results. 

The map in \S\ref{sec:Frobenius} is not a specialization
of Lusztig's quantum Frobenius homomorphism~\cite{Lu90},
which is defined when the quantum parameter is a root
of unity. We discuss the case of roots of unity in
Appendix~\ref{app:resonance}. 

Our motivation comes from Steinberg's tensor product
theorem and Lusztig's character formulas~\cite{Lus15},
both of which involve Frobenius twists.
See also~\cite{F}.
Pulling back a graded module along $\Phi$ multiplies
its degrees by $p$, as does a Frobenius twist.
We do not construct a coproduct or a version of $\Phi$
that retains the degrees not divisible by $p$,
and we make no assertion about simple modules.
Geometrically, we expect $\Phi$ to correspond to the
Brauer morphism for a cyclic group acting on a quiver
variety through its framing (\S\ref{sec:Brauer}).
The present paper establishes only the shuffle formulas.

\subsection*{Acknowledgements} 
An earlier attempt was made by the authors to construct Frobenii in quantum groups associated to Morava $E$-theories in characteristic zero \cite{YZ21}.
However, the statement \cite[Prop.~2.13]{YZ21} as written does not apply to Corollary~8.4 in {\it loc. cit.}. 
As a consequence, the existence of Frobenii in quantum groups associated to formal group laws in characteristic zero is more complex than stated in {\it loc. cit.}. In positive characteristic, we find in the present paper two types of Frobenii, as summarized above. The original motivation, coming from \cite{Lus15}, was to construct new quantum groups in characteristic zero with a certain prescribed Steinberg tensor product formula. The exploration in that direction is still ongoing, jointly with Peter Fiebig. We hope the output with a clearer exposition will appear in the near future. We appreciate the patience of anyone interested in outputs in that direction. We hope that the reader will regard the results of this paper as an exploration of a general phenomenon in its own right.

During the preparation of this paper,
Y.Y. was partially supported by the Australian Research Council (ARC) via grants DE190101231 and DP210103081;
G.Z. was partially supported by ARC via DE190101222 and DP210103081.

\subsection*{AI assistance disclosure}
The bulk of the manuscript was written between 2022 and 2023. The process of finalisation was carried out in 2026, with assistance from Anthropic's Claude AI in copyediting, language polishing, and proofreading. Furthermore, the mathematical contents in Appendix~\ref{sec:alphap} were discovered during interactions with the AI and written by the authors with the AI's editorial assistance. They are included in the final version for completeness. The authors take full responsibility for the final version of the manuscript.

\section{Recap on formal group laws}\label{sec:GFLNot}
\subsection{Basic notions}
Let $R$ be a commutative ring. Let $F$ be a (one-dimensional) formal group law over $R$. That is, $F(u, v)\in R[\![u, v]\!]$ is a power series with coefficients in $R$, such that
\begin{itemize}
\item (Commutativity)
$F(u,v) = F(v, u)$. 
\item(Identity)
$F(u, 0)=F(0, u)=u$. 
\item(Associativity)
$F(u, F(v,w)) = F(F(u,v), w)$ as formal power series. 
\end{itemize}
In particular, $F(u, v)$ has the expansion $F(u, v)=u+v+\text{higher order terms}$. For example, the additive formal group law is given by $F_a(u, v)=u+v$. For simplicity, we write $F(u, v)$ as $u+_{F}v$, and define \[[n]_F(x):=\overbrace
{x+_Fx+_Fx +\cdots +_F x}^{n\text{ copies}}\] to be the $n$-series of $F$ for $n\in\bbN$.

Let $F, G$ be two formal group laws over $R$. A homomorphism from $F$ to $G$, denoted by $f: F\to G$,  is a power series $f(x)\in xR[\![x]\!]$ such that
\[
f(F(u,v))=G(f(u), f(v)). 
\]

Let $F$ be a formal group law over $R$. For any $R$-algebra $A$ which is a complete local Noetherian ring with residue characteristic $p$, and for each $k\in\bbN$, define the abelian group
${}_{p^k}F(A)$ to be the set of continuous $R$-algebra homomorphisms 
\[R[\![x]\!]/[p^k]_F(x)\to A\]
with the group structure given by $+_F$. 

Examples of formal group laws come from oriented cohomology theories. This aspect is not used explicitly in the present paper, although various facts collected below from \cite{A95,HKR,St} are  proved through this perspective. Let $E^*$ be a complex-oriented, even periodic cohomology theory and choose $R$ to be the coefficient ring $R=E^0(\pt)$. The first Chern class induces an isomorphism $E^0(BS^1)\cong R[\![x]\!]$, while the formal group law $F$ associated to $E^*$ is determined by $c_1(\calL\otimes \calM)=F(c_1(\calL),c_1(\calM))$, where $\calL$ and $\calM$ are two line bundles. We have $E^0(B\bbZ/p^k)\cong R[\![x]\!]/[p^k]_F(x)$, so that ${}_{p^k}F(A)=\Hom_{R\text{-alg}}(E^0(B\bbZ/p^k), A)$.
If $F$ has finite height, the natural embeddings ${}_{p^k}F(A)\to {}_{p^{k+1}}F(A)$, $k\in \N$, induce the structure of a $p$-divisible group on this inductive system.
In what follows, we consider a cyclic subgroup of ${}_{p}F(A)$. Nevertheless, with minor changes we expect that the results in the present paper work for any finite subgroup of this $p$-divisible group.
\subsection{Lubin's isogeny}\label{subsec:Lubin}
Let $R_1$ be a complete local Noetherian $R$-algebra with  residue characteristic $p$. 
Assume we are given a group homomorphism
\begin{equation}\label{eq:alphahom}
\alpha: (\Z/p\Z, +) \to {}_pF(R_1).
\end{equation} Then, $\alpha$ is necessarily either the zero homomorphism or injective. Let $H$ be the image of $\alpha$ in ${}_pF(R_1)$.
The completion assumption on $R_1$ implies that the series 
\begin{equation}\label{def:f_H}
f_H(x):=\prod_{h\in \Z/p} (x+_{F} \alpha(h))\end{equation} is an element in $R_1[\![x]\!]$. 
In the case when $H$ is zero, we have $f_H(x)=x^p$. 
In the case when $H\cong\bbZ/p$, we assume in addition that $R_1$ is an integral domain. Then, by a theorem of Lubin \cite[Theorem~1.4]{Lub67} (see also \cite[\S2]{A95} and \cite[\S5]{Str97}), there is a unique formal group law $F_H$ defined over $R_1$ such that $f_{H}: F\to F_H$ is a homomorphism of formal group laws.
In particular,
\begin{equation}\label{eq:ig}
f_{H}(u)+_{F_H} f_{H}(v)=f_{H}(u+_Fv).
\end{equation}
The main example is the following. Assume that $R$ itself is a complete local Noetherian ring with residue characteristic $p$. Let $\langle p\rangle_F(x):=[p]_F(x)/x\in R[\![x]\!]$, and let
\begin{equation}\label{eq:R1univ}
R_1:=R[\![\xi]\!]/(\langle p\rangle_F(\xi)), \qquad \alpha(1):=\xi.
\end{equation}
Then $R_1$ is a complete local Noetherian $R$-algebra, and $[p]_F(\xi)=\xi\cdot\langle p\rangle_F(\xi)=0$ in $R_1$, so that $\xi\in{}_pF(R_1)$. When $R$ is the coefficient ring of a Morava $E$-theory, the ring $R_1$ in \eqref{eq:R1univ} is a complete regular local ring, in particular an integral domain, and $\alpha$ is injective (Lemma~\ref{lem:R1regular}). 

\subsection{Geometric Frobenius}\label{subsec:tildeR}
Consider a ring $\tilde{R}$ with the following assumptions.
\begin{assumption}\label{assump:tildeR}
\begin{enumerate}
\item $\tilde{R}$ is a commutative ring of characteristic $p$;
\item there is a ring homomorphism from $R_1$ in \S\ref{subsec:Lubin} to $\tilde{R}$; 
\item for any non-zero element $h$ in $H$, the image of $h$ in $\tilde{R}$ is invertible.
\end{enumerate}
\end{assumption}

For any $\tilde{R}$-algebra $A$, let $(-)^{(1)}: A\to A, a\mapsto a^{(1)}:=a^p$ be the absolute Frobenius map. We then have the following commutative diagram
\[
\xymatrix{
A &&\\
&\tilde{R}\otimes_{\tilde{R}} A=:A^{(1)} \ar[lu]& A\ar[l] \ar[llu]_{(-)^{(1)}}\\
& \tilde{R} \ar[u] \ar[luu]& \tilde{R}\ar[l]_{(-)^{(1)}} \ar[u]
}
\]
Here $A^{(1)}:=\tilde{R}\otimes_{\tilde{R}} A$ is the Frobenius twist, where $\tilde{R}$ is regarded as an algebra over $\tilde{R}$ via the map $(-)^{(1)}$. The map $A\to A^{(1)}$ is called the arithmetic Frobenius, and $A^{(1)}\to A$ the geometric Frobenius or relative Frobenius. 
For example, when $A=\tilde{R}[x, y]$, the geometric Frobenius identifies $A^{(1)}$ with the subring $\tilde{R}[x^p, y^p]\subset A$. 

We maintain the assumption that $\Char(\tilde{R})=p$, and denote by $F^{(1)}$ the formal group law obtained via the ring homomorphism $\tilde{R}[\![u, v]\!]\xrightarrow{(-)^{(1)}} \tilde{R}[\![u, v]\!], F(u, v) \mapsto F^{(1)}(u, v)$, which applies $(-)^{(1)}$ to the coefficients and fixes $u$ and $v$. 
Thus, if $F(u, v)=\sum_{i, j} c_{ij} u^i v^j$ is the power series expansion of $F$, then $F^{(1)}(u, v)=\sum_{i, j} (c_{ij})^p u^i v^j$. 

Consider the power series $f_{(1)}(x)=x^p\in \tilde{R}[x]$. 
\begin{lemma}
The power series $f_{(1)}: F\to F^{(1)}$ is a homomorphism from the formal group law $F$ to $F^{(1)}$ over $\tilde{R}$. 
\end{lemma}
\begin{proof}
As before, let $F(u, v)=\sum_{i, j} c_{ij} u^i v^j$ be the power series expansion of $F$. 
We have 
\begin{align}
f_{(1)}(u+_Fv)=(u+_Fv)^p=(\sum_{i, j} c_{ij} u^i v^j)^p=\sum_{i, j} c_{ij}^p u^{ip} v^{jp}=F^{(1)}(u^{p}, v^{p})=f_{(1)}(u)+_{F^{(1)}} f_{(1)}(v).
\label{eq:fgeo}
\end{align}
Therefore, $f_{(1)}$ is a homomorphism from $F$ to $F^{(1)}$. 
\end{proof}
We call the homomorphism $f_{(1)}$ the \textit{geometric Frobenius} from $F$ to $F^{(1)}$. The formal group law $(R_1, F_H)$ from \S\ref{subsec:Lubin} gives a formal group law $(\tilde{R}, F_H)$ via the ring homomorphism $R_1\to \tilde{R}$. Note that $f_{(1)}$ agrees with $f_H$ \eqref{def:f_H} in the case when $H$ is zero. For this reason, we abuse notation and write $F^{(1)}$  simply as $F_H$ when working over $\tilde{R}$ with $\Char(\tilde{R})=p$ and $H=0$. 

\section{Shuffle algebras}
\subsection{Setup}\label{subsec:NotaSets}
Let $Q=(I, H)$ be a quiver with $I$ the set of vertices and $H$ the set of arrows. 
For each $h\in H$, there is an associated incoming vertex $\inc(h)$, and an outgoing vertex $\out(h)$. Let $H^\op$ be a set in bijection with $H$, where the bijection maps $h\in H$ to $h^*\in H^\op$, with the incoming and outgoing vertices of $h^*$ opposite to those of $h$. Here, we follow the tradition in quiver representations of denoting the arrow set by $H$, which coincidentally uses the same notation as the subgroup in the isogeny \S\ref{subsec:Lubin}, following \cite{A95}. Fortunately, this clash does not cause confusion, as the meaning of
$H$ is always clear from context.

A dimension vector of the quiver  $Q$ is an $I$-tuple of natural numbers $v=(v^i)_{i\in I}\in \bbN^I$. 
For simplicity, for each $v=(v^i)_{i\in I}\in \bbN^I$ we denote by $
[1, v]$ the $I$-tuple of sets $[1, v^i]=\{s\in \bbN \mid 1\leq s \leq v^i\}$, for $i\in I$.  
Similarly, an  $I$-tuple of sets $A=(A^i)_{i\in I}$ with each $A^i$ a subset of $[1, v^i]$ is simply referred to as a subset and written as  $A\subset [1, v]$. We use $|A|\in \bbN^I$ to denote the vector $(|A|^i)_{i\in I}$, such that the $i$-th component $|A|^i$ is the cardinality of the set $A^i$.
For $v_1+v_2=v$ with $v_1, v_2\in \bbN^I$, we say $(A, B)$ is \textit{a partition} of $[1, v]$, denoted by $(A, B)\vdash [1, v]$, if $A, B$ are subsets of $[1, v]$ such that $A\sqcup B=[1, v]$ and $|A|=v_1, |B|=v_2$.
For $v_1, v_2\in \bbN^I$, let
\[
\langle v_1, v_2\rangle:=\sum_{i\in I}v_1^iv_2^i-\sum_{h\in H}v_1^{\out(h)}v_2^{\inc(h)}
\]
be the Euler form of $Q$.

The shuffle algebra to be introduced below depends on quantization parameters $\btau=(\tau_1,\dots,\tau_k)$, for some $k\in \N$, and a function (called the weight function)
\[m:H\sqcup H^\op\sqcup I\to\bbZ^k,\]
and we write the value of $h\in H$ as $m_h=(m_h^1,\ldots,m_h^k)$, and similarly for $h^*\in H^{\op}$ and $i\in I$. For $i\in I$, $h\in H$ and $h^{*}\in H^{\op}$, consider the following elements  in $R[\![\btau]\!]=R[\![\tau_1, \ldots, \tau_k]\!]$, for any ring $R$ with a formal group law $F$: 
\begin{equation*}
t_i=\sum_{\alpha\in [1, k], F}[m_i^\alpha]_F \tau_\alpha, \,\  t_h=\sum_{\alpha\in [1, k], F}[m_h^\alpha]_{F} \tau_\alpha, \text{and $t_{h^*}=\sum_{\alpha\in [1, k], F} [m_{h^*}^\alpha]_{F} \tau_\alpha$}, 
\end{equation*}
where $\sum_F$ denotes the addition using the formal group law $F$.
\begin{remark}\label{rmkYZ14}
The choice of $\btau$ in \cite{YZ14} is given as follows. 
To each arrow $h\in H$, we associate two integers $m(h)\in \Z$ and $m(h^*)\in \Z$. Let $k=2$ and $\btau=(\tau_1, \tau_2)$. 
The weight function $H\sqcup H^\op\sqcup I\to\bbZ^2$ is given by 
\begin{align*}
m_h=(m(h), 0), \,\ 
m_{h^*}=(0, m(h^*)),\,\ 
m_i=(1, 1). 
\end{align*}
We then have
\[
t_i=\tau_1+_F\tau_2, \,\ t_h=[m(h)]_F \tau_1,  \text{ and }\,\ t_{h^*}=[m(h^*)]_F \tau_2, 
\] for each $i\in I$ and $h\in H$. 
\end{remark}

\subsection{The shuffle algebra associated to a formal group law}
\label{subsec:shuffle}
We recall the formal shuffle algebra $(\SH_{R[\![\btau]\!]}, \star_{F})$ associated to the formal group law $(R,F)$ and the quiver $Q$ from \cite[\S3.1]{YZ14}.

For each $v\in\bbN^I$, 
we assign a set of indeterminates $\{ x^i_s \mid {i\in I, s=1,\dots, v^i}\}$, which we abbreviate simply as $x_{[1, v]}$. The product of symmetric groups \[\fS_v=\prod_{i\in I}\fS_{v^i}\] acts on $x_{[1, v]}$ by component-wise permutations.
For $A\subset [1, v]$, denote $\{x^i_s\mid i\in I, s\in A^i\}$ by $x_A$. 
Let \[\SH_{R[\![\btau]\!], v}=R[\![\btau]\!]
[\![x_{[1, v]}]\!]^{\fS_v}.\]
The shuffle algebra $(\SH_{R[\![\btau]\!]}, \star_{F})$ is an $\bbN^I$-graded $R[\![\btau]\!]$-algebra. As an $R[\![\btau]\!]$-module, we have 
\[
\SH_{R[\![\btau]\!]}=\bigoplus_{v\in\bbN^I}\SH_{R[\![\btau]\!], v}
.\]
We now describe the multiplication, denoted by $\star_{F}$, which is $\bbN^I$-graded. Notice that this should not be confused with the commutative power series multiplication, under which each $\SH_{R[\![\btau]\!], v}$ is closed.
For $v_1+v_2=v$, we identify $x_{[1, v_1]}\sqcup x_{[1, v_2]}$ with $x_{[1, v]}$,  by the embedding $x_{[1, v_1]}\to x_{[1, v]}$ sending $x^i_s$ to $x^i_s$, and the embedding $x_{[1, v_2]}\to x_{[1, v]}$ sending $x^i_r$ to $x^i_{r+v_1^i}$. In particular,  $\SH_{R[\![\btau]\!], v_1}\otimes \SH_{R[\![\btau]\!], v_2}$ is considered as a subalgebra of $R[\![\btau]\!][\![ x_{[1, v]}]\!]$.
For $f\otimes g\in \SH_{R[\![\btau]\!], v_1}\otimes \SH_{R[\![\btau]\!], v_2}$,
their multiplication is defined to be
\begin{equation}\label{mul:starF}
f(x_{[1, v_1]})\star g(x_{[1, v_2]}):=\sum_{A\sqcup B=[1, v], |A|=v_1} f(x_{A})\cdot g(x_B) \cdot \fac_F(x_A|x_B; \btau),  
\end{equation}
where $\fac_F(x_A|x_B; \btau)=\fac_{1, F}(x_A|x_B; \btau)\cdot \fac_{2, F}(x_A|x_B; \btau)$, with $\fac_{1, F}$ and $\fac_{2, F}$ given explicitly as follows: 
\begin{small}\begin{align}
\fac_{1, F}&(x_{A}| x_{B}; \btau):
=
\prod_{i\in I}\prod_{s\in A^i}
\prod_{r\in B^i}\frac{x^i_s-_{F}x^i_r+_Ft_i}{x^i_r-_{F}x^i_s}, \label{equ:fac1}\\
 \fac_{2, F}&(x_{A}| x_{B}; \btau):=
\prod_{h\in H}\Big(
\prod_{s\in A^{\out(h)}}
\prod_{r\in B^{\inc(h)}}
(x_r^{ \inc(h)}-_{F}x_s^{\out(h)}+_{F} t_h)
\prod_{s\in A^{\inc(h)}}
\prod_{r\in B^{\out(h)}}
(x_r^{\out(h)}-_{F}x_s^{\inc(h)}+_{F}t_{h^*})
\Big). \label{equ:fac2}
\end{align}\end{small}

Note that the factor $\fac_F(x_A\mid x_B; \btau)$ has the property that 
\begin{align}
&\fac_F(x_{A\sqcup C}\mid x_B; \btau)=\fac_F(x_{A}\mid x_B; \btau)\fac_F(x_{C}\mid x_B;\btau), \notag\\
&\fac_F(x_{A}\mid x_{B \sqcup C};\btau)=\fac_F(x_{A}\mid x_B;\btau)\fac_F(x_{A}\mid x_C;\btau),  \label{eq:biproduct}
\end{align} for any pairwise disjoint subsets $A, B, C$ of $[1, v]$.
\begin{remark}\label{rmk:signtwist}
Let $\epsilon:\bbN^I\times\bbN^I\to\{\pm1\}$ be a bicharacter, that is, $\epsilon(v_1+v_2, v_3)=\epsilon(v_1, v_3)\epsilon(v_2, v_3)$ and $\epsilon(v_1, v_2+v_3)=\epsilon(v_1, v_2)\epsilon(v_1, v_3)$ for all $v_1, v_2, v_3\in\bbN^I$. Replacing the shuffle factor $\fac_F(x_A|x_B; \btau)$ in \eqref{mul:starF} by $\epsilon(|A|, |B|)\fac_F(x_A|x_B; \btau)$ gives again an associative multiplication on $\SH_{R[\![\btau]\!]}$, since the new shuffle factor also satisfies \eqref{eq:biproduct}. Equivalently, the new product of $f\in\SH_{R[\![\btau]\!], v_1}$ and $g\in\SH_{R[\![\btau]\!], v_2}$ is $\epsilon(v_1, v_2)f\star_Fg$. The main example is the sign $\epsilon(v_1, v_2)=(-1)^{\langle v_1, v_2\rangle}$ given by the Euler form of $Q$. For the additive formal group law, the shuffle algebra twisted by this sign is the twisted additive shuffle algebra of Definition~\ref{def:twisted}; it is the one used for the comparison with $U(\fg)^+$ (Lemma~\ref{lem:gtoSH}). 

Such sign twists are compatible with the Frobenius maps constructed below. If $p\mid v_1$ and $p\mid v_2$, then $\langle v_1, v_2\rangle=p^2\langle \frac{v_1}{p}, \frac{v_2}{p}\rangle$. In a ring of characteristic $p$, one has $(-1)^{p^2m}=(-1)^m$ for all $m\in\bbZ$; for $p=2$ both sides equal $1$. 
\end{remark}

\begin{example}\label{ex:shufflealgebras}
We have the following examples of shuffle algebras for various choices of the pair $(R, F)$. 

\begin{enumerate}
\item Given a pair $(R, F)$, let $R\to R_{1}$ be a ring homomorphism such that $R_1$ is finite free over $R$. 
It induces a shuffle algebra $(\SH_{R_1[\![\btau]\!]}, \star_F)$ via the base change $(\SH_{R_1[\![\btau]\!]}, \star_F):=(\SH_{{R}[\![\btau]\!]}\otimes_R R_1, \star_F)$ on the underlying graded $R_1$-module and with the same multiplication $\star_F$. This agrees with $\bigoplus_v R_1[\![\btau]\!][\![x_{[1,v]}]\!]^{\fS_v}$ as $R_1$ is finite free over $R$ (e.g.\ the rings $R_1$ and $R_d$ of Section~\ref{sec:Morava}). 
\item Let $R\to R_1$ be a ring homomorphism and let $\alpha: \Z/p\to {}_{p}F(R_1)$ be the group homomorphism as in \S\ref{subsec:Lubin}. By \S\ref{subsec:Lubin}, we have the formal group law $F_H$ on $R_1$. The pair $(R_1, {F_H})$ gives the shuffle algebra $(\SH_{R_1[\![\btau]\!]}, \star_{F_H})$.
\item Let $R_1 \to \tilde{R}$ be the ring homomorphism as in \S\ref{subsec:tildeR}. The pair $(\tilde{R}, {F_H})$ gives a shuffle algebra $(\SH_{\tilde{R}[\![\btau]\!]}, \star_{F_H})$. 
\item As $\Char{\tilde{R}}=p$, we have the formal group law $F_H^{(1)}$ over $\tilde{R}$ defined in \S\ref{subsec:tildeR} via the ring homomorphism $\tilde{R}[\![u, v]\!]\xrightarrow{(-)^{(1)}} \tilde{R}[\![u, v]\!]$, $F_H(u, v)\mapsto F_H^{(1)}(u, v)$. The pair $(\tilde{R}, F_H^{(1)})$ gives the shuffle algebra $(\SH_{\tilde{R}[\![\btau]\!]}, \star_{{F}_H^{(1)}})$. 
\end{enumerate}
\end{example}
We keep the notation of Example \ref{ex:shufflealgebras}. For later use (in Theorem \ref{prop:grouphomF}), we introduce another shuffle algebra as follows. It is defined on a localization, since its shuffle factor has poles of order $p$ in general (see Remark~\ref{rmk:notclosed}).
\begin{definition}\label{shuffle:F_H(1)}
For $v\in\bbN^I$, let $\tilde{R}[\![\btau]\!][\![x_{[1, v]}]\!]_{\tilde{\loc}}$ be the localization of $\tilde{R}[\![\btau]\!][\![x_{[1, v]}]\!]$ that inverts the elements $f_H(x^i_r-_Fx^i_s)$, for $i\in I$ and $r\neq s$ in $[1, v^i]$. We define the localized shuffle algebra $(\SH_{\tilde{R}[\![\btau]\!], \tilde{\loc}}, \star^{(1)}_{F_H})$, where, as a graded $\tilde{R}[\![\btau]\!]$-module,
\[
\SH_{\tilde{R}[\![\btau]\!], \tilde{\loc}}=\bigoplus_{v\in\bbN^I}\SH_{\tilde{R}[\![\btau]\!], v, \tilde{\loc}}, \qquad \SH_{\tilde{R}[\![\btau]\!], v, \tilde{\loc}}:=\big(\tilde{R}[\![\btau]\!][\![x_{[1, v]}]\!]_{\tilde{\loc}}\big)^{\fS_v}.
\]
The multiplication $\star^{(1)}_{F_H}$ is defined similarly to \eqref{mul:starF}, where the shuffle factor is given by 
\begin{align}
\fac_{F_H^{(1)}}(f_{(1)} f_{H}(x_{A}) \mid 
f_{(1)} f_{H}(x_{B}); 
f_{(1)} f_{H}(\btau))=
\Big(\fac_{F_H}(f_{H}(x_{A}) \mid 
f_{H}(x_{B}); f_{H}(\btau))\Big)^p &\notag\\
=\Big(\fac_{F_H}(\prod_{a\in \Z/p}(x_{A}+_{F}\alpha(a)) \mid
\prod_{a\in \Z/p}(x_{B}+_{F} \alpha(a)); \prod_{a\in \Z/p}(\btau+_{F}\alpha(a)))\Big)^p. &\label{eq:fac}
\end{align}
\end{definition}
Here $f_H(x_A)$ means that $f_H$ is applied to each variable in $x_A$. By \eqref{eq:ig}, the denominators in \eqref{eq:fac} are the elements $\big(f_H(x^i_r)-_{F_H}f_H(x^i_s)\big)^p=f_H(x^i_r-_Fx^i_s)^p$, where $r\in B^i$ and $s\in A^i$, and these are invertible in $\tilde{R}[\![\btau]\!][\![x_{[1, v]}]\!]_{\tilde{\loc}}$. Hence $\star^{(1)}_{F_H}$ is well defined, and it is associative, since \eqref{eq:fac} satisfies the analogue of \eqref{eq:biproduct}.

We regard $\SH_{\tilde{R}[\![\btau]\!]}=\bigoplus_{v\in\bbN^I} \tilde{R}[\![\btau]\!][\![x_{[1, v]}]\!]^{\fS_v}$ as a graded $\tilde{R}[\![\btau]\!]$-submodule of $\SH_{\tilde{R}[\![\btau]\!], \tilde{\loc}}$. We have $f_H(x)=x^p$ if $\alpha=0$, and $f_H(x)=x\cdot u(x)$ with $u(0)=\prod_{a=1}^{p-1}[a]_F\xi$ if $\alpha\neq0$; this constant is invertible in $\tilde{R}$ by Assumption~\ref{assump:tildeR}(3). So $f_H(x^i_r-_Fx^i_s)$ is a power of $x^i_r-x^i_s$ times a unit, and the localization $\tilde{\loc}$ is the same as the localization at the differences $x^i_r-x^i_s$. These differences are non-zero-divisors. Hence the localization map is injective.

\begin{remark}\label{rmk:notclosed}
(1) If $\btau=\bold{0}$, no localization is needed. 
Hence $\SH_{\tilde{R}}$ is a subalgebra of $(\SH_{\tilde{R}, \tilde{\loc}}, \star^{(1)}_{F_H})$.

(2) If $\alpha\neq0$ and $\btau$ consists of formal variables, then $\SH_{\tilde{R}[\![\btau]\!]}$ is not closed under $\star^{(1)}_{F_H}$ in general, as explained in the following Example \ref{ex:needLoc}. 
\end{remark}
\begin{example}\label{ex:needLoc}
Let $Q$ have one vertex $i$ and no arrows. Let the weight of the vertex be $m_i=1$ and $t_i=\tau$. Let $F=F_a$, $R_1=\mathbb{F}_p[\![\xi]\!]$, $\tilde{R}=\mathbb{F}_p(\!(\xi)\!)$. As $\Char(R_1)=p$, we have $[p]_{F_a}(\xi)=p\xi=0$. Write $H=\{a\xi\mid a\in\mathbb{F}_p\}$. The non-zero elements $a\xi$ of $H$ are invertible in $\tilde{R}$. By \eqref{def:f_H},
\[
f_H(x)=\prod_{a\in\mathbb{F}_p}(x+a\xi)=x^p-\xi^{p-1}x\in R_1[x]. 
\]

Choose the two elements $x_1, 1$ in $\SH_{\tilde{R}[\![\tau]\!], 1}=\tilde{R}[\![\tau]\!][\![x_1]\!]$. 
We now compute the product $x_1\star 1$. 
We use the abbreviations
\[
y_s:=f_H(x_s)=x_s^p-\xi^{p-1}x_s\in\tilde{R}[x_s]\quad (s=1, 2), \qquad T:=f_H(\tau)=\tau^p-\xi^{p-1}\tau\in\tilde{R}[\tau].
\]

Let  $v_1=v_2=1$, and $v=v_1+v_2=2$. 
The shuffle factors in $\tilde{R}[\![\tau]\!][\![x_1, x_2]\!]_{\tilde{\loc}}$ are:
\begin{align*}
\Big(\fac_{F_a}(y_s\mid y_r; T)\Big)^p
&=\frac{(y_s-y_r+T)^p}{(y_r-y_s)^p}
=\frac{(y_s-y_r)^p+T^p}{(y_r-y_s)^p} 
=-1-\frac{T^p}{(y_s-y_r)^p}. 
\end{align*}
By \eqref{mul:starF}, we obtain
\begin{align*}
x_1\star^{(1)}_{F_H}1
&=x_1\Big(\fac_{F_a}(y_1\mid y_2; T)\Big)^p+x_2\Big(\fac_{F_a}(y_2\mid y_1; T)\Big)^p\\
&=x_1\Big(-1-\frac{T^p}{(y_1-y_2)^p}\Big)+x_2\Big(-1-\frac{T^p}{(y_2-y_1)^p}\Big)\\
&=-(x_1+x_2)-f_H(\tau)^p\,\frac{x_1-x_2}{\big(f_H(x_1)-f_H(x_2)\big)^p}.
\end{align*}
As $f_H$ is additive, we have 
$
f_H(x_1)-f_H(x_2)=f_H(x_1-x_2)=(x_1-x_2)\big((x_1-x_2)^{p-1}-\xi^{p-1}\big). 
$
The element $(x_1-x_2)^{p-1}-\xi^{p-1}$ is a unit of $\tilde{R}[\![\tau, x_1, x_2]\!]$, since its constant term $-\xi^{p-1}$ is invertible in $\tilde{R}$. Therefore, the product $x_1\star^{(1)}_{F_H}1$ has poles along $x_1=x_2$, and it lies in the degree 2 localized shuffle algebra $
\SH_{\tilde{R}[\![\tau]\!], 2, \tilde{\loc}}=\big(\tilde{R}[\![\tau]\!][\![x_1, x_2]\!]_{\tilde{\loc}}\big)^{\fS_2},
$ and the localization $\tilde{\loc}$ inverts $f_H(x_1-x_2)$. 
\end{example}
\section{The main theorem}\label{sec:Frobenius}
 
\subsection{Definition of the map $\Phi$}\label{eqref:grouphom}
For a dimension vector $v=(v^i)_{i\in I}\in \bbN^I$ and a prime number $p$,  
we say  $p\mid v$ if $p\mid v^i$, for each $i\in I$. 
In this case, we write $\frac{v}{p}$ for the $I$-tuple of natural numbers $(\frac{v^i}{p})_{i\in I}$.

If $p\mid v$, the indeterminates $\{x^i_s\mid i\in I, s\in [1, v^i]\}$ can be rewritten as 
\[
\left\{x^i_{k(\frac{v^i}{p})+s}\mid i\in I, 0\leq k\leq  p-1, \text{and} \,\ 1\leq s\leq \frac{v^i}{p} \right\}. 
\]
Recall there is a group epimorphism  $\alpha: \Z/p\surj H$ as in \eqref{eq:alphahom}. Let $\xi:=\alpha(1)\in H$. Then, we either have $\xi=0$ in the case $H=0$, or $\xi$ is a generator of $H$ in the case $H\cong \Z/p$. Define an $R_1$-module homomorphism \begin{equation}\label{defPhi}
\Phi: \SH_{R_1[\![\btau]\!]}\to \SH_{\tilde{R}[\![\btau]\!]}
\end{equation}
as follows.  \begin{enumerate}
\item If $p\nmid v$, then $\Phi_{v}$ maps the $v$-graded piece $\SH_{R_1[\![\btau]\!], v}$ to zero.
\item If $p\mid v$, the map $\Phi_v: \SH_{R_1[\![\btau]\!], v}=R_1[\![\btau]\!]
[\![x_{[1, v]} ]\!]^{\fS_v} \to \SH_{\tilde{R}[\![\btau]\!], \frac{v}{p}}
=\tilde{R}[\![\btau]\!]
[\![x_{[1, \frac{v}{p}]} ]\!]^{\fS_{\frac{v}{p}}}$ is the restriction of the following map
\begin{align}
R_1[\![\btau]\!]
[\![x_{[1, v]} ]\!] &\to 
\tilde{R}[\![\btau]\!]
[\![x_{[1, \frac{v}{p}]} ]\!],  \notag \\ 
\btau&\mapsto \btau, \,\  x^{i}_{k(\frac{v^i}{p})+s}\mapsto x_{s}^i+_{F} [k]_{F}\xi \hbox{ for each }i\in I, k=0, 1, \cdots, p-1, s=1, \cdots, \frac{v^i}{p}. \label{eq:stoxXi}\end{align}
\end{enumerate}
Here the substitution \eqref{eq:stoxXi} is performed over $R_1$, where it converges since $\xi$ lies in the maximal ideal of $R_1$, and it is followed by the base change along $R_1\to\tilde{R}$.

\begin{lemma}\label{lem:perm_inv}
The assignment \eqref{eq:stoxXi} sends $\mathfrak{S}_{v}$-invariant functions to $\mathfrak{S}_{\frac{v}{p}}$-invariant functions. 
\end{lemma}
The proof of Lemma~\ref{lem:perm_inv} is postponed to \S\ref{proofTHM}.
\subsection{Statement of the main theorem}\label{subsec:mainthm}
There is an action of $H$ on $R_1[\![\btau]\!]
[\![x_{[1, v]}]\!]$ by the shifting operator 
\[
\xi\cdot x^i_s= x^i_s+_{F}\xi, \text{ for all} \,\ i\in I, s\in [1, v^i].
\] Clearly, the action of $H$ on $R_1[\![\btau]\!]
[\![x_{[1, v]}]\!]$ (that simultaneously shifts $x^i_s$) commutes with the action of $\fS_v$. 
Let 
\[(\SH_{R_1[\![\btau]\!]}^H, \star_F)=(\oplus_{v\in \N^I} R_1[\![\btau]\!]
 [\![x_{[1, v]}]\!]^{H\times \fS_v}, \star_{F})\subset  (\SH_{R_1[\![\btau]\!]}, \star_F)\] be the subspace consisting of $H\times \fS_v$-invariant elements in $R_1[\![\btau]\!]
 [\![x_{[1, v]}]\!]$ as $v$ varies in $\bbN^I$. Note that $(\SH_{R_1[\![\btau]\!]}^H, \star_F)$ is a subalgebra of $(\SH_{R_1[\![\btau]\!]}, \star_F)$, as $\SH_{R_1[\![\btau]\!]}^H$ is closed under $\star_F$. Indeed, using the formulas \eqref{equ:fac1} and \eqref{equ:fac2}, it is straightforward to verify that, under simultaneously shifting the variables $x^i_s$ by $\xi$, we have $$\fac_{F}(x_{A}\mid x_{B}; \btau)= \xi\cdot\fac_{F}( x_{A} \mid x_{B} ; \btau).$$ 
 Thus, for any $f, g\in \SH_{R_1[\![\btau]\!]}^H$, we have $f\star_F g\in \SH_{R_1[\![\btau]\!]}^H$. 
 
\begin{theorem}\label{prop:grouphomF}\label{prop:additiveF}
Assume that $\alpha\neq0$ or $\btau=\bold{0}$. Then the map $\Phi: (\SH_{R_1[\![\btau]\!]}^H, \star_{F})\to (\SH_{\tilde{R}[\![\btau]\!], \tilde{\loc}}, \star^{(1)}_{F_H})$ defined as the restriction of \eqref{defPhi} to $\SH_{R_1[\![\btau]\!]}^H$, where the target is the localized shuffle algebra of Definition~\ref{shuffle:F_H(1)}, is an algebra homomorphism. The image of $\Phi$ consists of power series, and so it is a subalgebra of $(\SH_{\tilde{R}[\![\btau]\!], \tilde{\loc}}, \star^{(1)}_{F_H})$ contained in $\SH_{\tilde{R}[\![\btau]\!]}$. \end{theorem}
\begin{remark}\label{rmk:twocases}
If $\alpha=0$ and $\btau$ is formal, then $\Phi$ does not extend to the localization.
We return to this case in Appendix~\ref{sec:alphap}, where
we show that, in characteristic $p$ and under the assumption
that the Hasse invariant of $F$ vanishes, $\Phi$ restricts
to an algebra homomorphism on the kernel of the invariant
derivation $D_F$ (Theorem~\ref{ah:thm:main}).
\end{remark}
The proof of Theorem \ref{prop:grouphomF} is in Section \ref{proofTHM}. 

To illustrate the map $\Phi$, we have the following example. 
\begin{example}\label{ex:p=3}
Let $Q$ be the $A_1$-quiver consisting of one vertex and no arrows. Let $p=3$ and $k=1$, so that $\btau=(\tau)$ is a single parameter, and let $t_i=\tau$ for the vertex $i$. 
Then, there is a cyclic permutation of $\{1, 2, 3\}=[1, 3]$, denoted by $b$. It gives an action of $\langle b\rangle=\Z/3$
on the set $[1, 3]$. The map $\Phi: \SH_{R_1[\![\tau]\!], 3}=R_1[\![\tau, x_1, x_2, x_3]\!]^{\mathfrak{S}_3} \to \SH_{\tilde{R}[\![\tau]\!], 1}=\tilde{R}[\![\tau, x_1]\!]$ is the restriction of the following map
\begin{align*}
&R_1[\![\tau, x_1, x_2, x_3]\!]
\to \tilde{R}[\![\tau, x_1]\!]\\
&\tau\mapsto \tau, x_1\mapsto x_1, x_2\mapsto x_1+_{F}\xi, x_3\mapsto x_1+_{F}[2]_F\xi, 
\end{align*}
where $\xi=\alpha(1)\in H$. 
Similarly, the $\langle b \rangle=\Z/3$ action on $[1, 6]$ is such that $b$ cyclically permutes $(1, 3, 5)$ and $(2, 4, 6)$. The map
$\Phi: \SH_{R_1[\![\tau]\!], 6}=
R_1[\![\tau, x_1, x_2, \ldots, x_6]\!]^{\mathfrak{S}_6}
\to \SH_{\tilde{R}[\![\tau]\!], 2}=\tilde{R}[\![\tau, x_1, x_2]\!]^{\mathfrak{S}_2}$ is the restriction of the following map
\begin{align*}
R_1[\![\tau, x_1,& x_2, \ldots, x_6]\!]
\to \tilde{R}[\![\tau, x_1, x_2]\!]\\
\tau\mapsto \tau, &x_1\mapsto x_1, x_3\mapsto x_1+_{F}\xi, x_5\mapsto x_1+_{F}[2]_F\xi,\\
&x_2\mapsto x_2, x_4\mapsto x_2+_{F}\xi, x_6\mapsto x_2+_{F}[2]_F\xi. 
\end{align*}
\end{example}

\subsection{The target of $\Phi$ in Theorem \ref{prop:grouphomF}}
In this section, we analyze the target shuffle algebra $(\SH_{\tilde{R}[\![\btau]\!], \tilde{\loc}}, \star^{(1)}_{F_H})$ of $\Phi$ as in Theorem \ref{prop:grouphomF}. 

\begin{lemma}\label{lem:gamma}
There is a graded algebra monomorphism
\[
\iota: (\SH_{\tilde{R}[\![\btau]\!]}, \star_{F_H^{(1)}})\to (\SH_{\tilde{R}[\![\btau]\!], \tilde{\loc}}, \star^{(1)}_{F_H})
\] induced from the ring homomorphism
\[
\tilde{R}[\![\btau]\!][\![x_{[1, v]}]\!]\to \tilde{R}[\![\btau]\!][\![x_{[1, v]}]\!]
\] with assignments $x^i_s\mapsto (f_H(x^i_s))^p$ and $\tau_\alpha\mapsto (f_H(\tau_\alpha))^p$, $\alpha\in [1, k]$. The image of $\iota$ consists of power series.
\end{lemma}
\begin{proof}
The ring homomorphism above extends to the localizations in which the summands of the two products live. Indeed, the summands of \eqref{mul:starF} for $\star_{F_H^{(1)}}$ lie in the localization of $\tilde{R}[\![\btau]\!][\![x_{[1, v]}]\!]$ at the elements $x^i_r-_{F_H^{(1)}}x^i_s$, and these elements are sent to $f_H(x^i_r)^p-_{F_H^{(1)}}f_H(x^i_s)^p=f_H(x^i_r-_Fx^i_s)^p$, which are invertible in $\tilde{R}[\![\btau]\!][\![x_{[1, v]}]\!]_{\tilde{\loc}}$.
For any element $f(x_{[1, v_1]})\in \SH_{\tilde{R}[\![\btau]\!], v_1}$, and $g(x_{[1, v_2]})\in \SH_{\tilde{R}[\![\btau]\!], v_2}$, we have
\begin{align*}
&\iota( f(x_{[1, v_1]})\star_{ F_H^{(1)}} g(x_{[1, v_2]}))\\
=& \iota(\sum_{(A, B)\vdash [1, v], |A|=v_1}f(x_{A})g(x_{B}) \fac_{F_H^{(1)}}(x_A|x_B; \btau) )\\
=& \sum_{(A, B)\vdash [1, v], |A|=v_1}f(f_H(x_{A})^p) g(f_H(x_{B})^p) \fac_{F_H^{(1)}}(f_H(x_A)^p|f_H(x_B)^p; f_H(\btau)^p)\\
=&\sum_{(A, B)\vdash [1, v], |A|=v_1}f(f_H(x_{A})^p) g(f_H(x_{B})^p) \fac_{F_H}\big(f_H(x_A)|f_H(x_B); f_H(\btau)\big)^p
\end{align*}
On the other hand, by definition \eqref{eq:fac}, we have
\begin{align*}
& \iota( f(x_{[1, v_1]}))\star^{(1)}_{F_H} \iota(g(x_{[1, v_2]}))\\
=&\sum_{(A, B)\vdash [1, v], |A|=v_1} f(f_H(x_{A})^p)  g(f_H(x_{B})^p) \fac_{F_H}(f_{H}(x_{A}) \mid 
f_{H}(x_{B}); f_{H}(\btau))^p. 
\end{align*}
Therefore, we have $\iota( f(x_{[1, v_1]})\star_{ F_H^{(1)}} g(x_{[1, v_2]}))= \iota( f(x_{[1, v_1]}))\star^{(1)}_{F_H} \iota(g(x_{[1, v_2]}))$. 

The injectivity of $\iota$ follows from the fact that the variables $\{f_H(x^i_s)^p\mid i\in I, s\in [1, v^i]\}$, whose leading terms are $(x^i_s)^{p^2}$ if $\alpha=0$, and $c^p(x^i_s)^p$ with $c:=\prod_{a=1}^{p-1}[a]_F\xi\in\tilde{R}^\times$ if $\alpha\neq0$, are algebraically independent. 
Therefore, the composition \[\tilde{R}[\![\btau]\!][\![x_{[1, v]}]\!]\xrightarrow{\iota} \tilde{R}[\![f_H(\btau)^p]\!][\![f_H(x_{[1, v]})^p]\!]\inj \tilde{R}[\![\btau]\!][\![x_{[1, v]}]\!]\] is injective, which implies that $\iota$ is injective. This completes the proof. 
\end{proof}

\begin{definition}
We define the following subalgebras. 
\begin{enumerate}
\item Let $(\SH_{R[\![\btau]\!]}^{\fin}, \star_F)$ be the subalgebra of $(\SH_{R[\![\btau]\!]}, \star_F)$, generated by $1_{ne_i}\in \SH_{R[\![\btau]\!], ne_i}=R[\![\btau]\!][\![x^i_1, \cdots, x^i_n]\!]^{\mathfrak{S}_n}$, as $i$ varies in $I$ and $n\in \N$. Here $e_i$ is the dimension vector $(0, 0, \cdots, 1, 0, \cdots, 0)$ which has $1$ at position $i$ and $0$ otherwise. 
\item 
Let $(\SH_{R_1[\![\btau]\!]}^{f_H^{(1)}}, \star_{F})\subset (\SH_{R_1[\![\btau]\!]}, \star_{F})$ be the subalgebra generated by elements of the form $f(f_H(x_s^i)^p)$ and $\btau=(\tau_\alpha)_{\alpha\in[1, k]}$. 

\item Similarly to (1), let $(\SH_{\tilde{R}[\![\btau]\!]}^{\fin}, \star^{(1)}_{F_H})$ be the subalgebra of $(\SH_{\tilde{R}[\![\btau]\!], \tilde{\loc}}, \star^{(1)}_{F_H})$ generated by $1_{ne_i}\in \SH_{\tilde{R}[\![\btau]\!], ne_i}$ for $i$ varying in $I$ and $n\in \N$. As $1_{ne_i}=\iota(1_{ne_i})$, it is contained in the $\tilde{R}[\![\btau]\!]$-span of the image of $\iota$ in (4) below; in particular, it consists of power series. 
\item
Define $(\Image(\iota), \star^{(1)}_{F_H})\subset (\SH_{\tilde{R}[\![\btau]\!], \tilde{\loc}}, \star^{(1)}_{F_H})$ to be the image of $\iota$, which is a subalgebra since $\iota$ is an algebra homomorphism by Lemma \ref{lem:gamma}. We then have an isomorphism $(\SH_{\tilde{R}[\![\btau]\!]}, \star_{F_H^{(1)}}) \cong (\Image(\iota), \star^{(1)}_{F_H})$ given by $\iota$. Note that since $\iota(\btau)=f_H(\btau)^p$, 
$\Image(\iota)$ is an algebra over the ring $\tilde{R}[\![f_H(\btau)^p]\!]$. 
\end{enumerate}
\end{definition}
We then have the embeddings of $\N^I$-graded algebras
\begin{align*}
&(\SH_{R_1[\![\btau]\!]}^{\fin}, \star_F)\subset (\SH_{R_1[\![\btau]\!]}^{f_H^{(1)}}, \star_{F})\subset (\SH_{R_1[\![\btau]\!]}, \star_F), \\
&(\SH_{\tilde{R}[\![\btau]\!]}^{\fin}, \star^{(1)}_{F_H})
\subset (\tilde{R}[\![\btau]\!]\otimes_{ \tilde{R}[\![f_H(\btau)^p]\!]}\Image(\iota), \star^{(1)}_{F_H})\subset (\SH_{\tilde{R}[\![\btau]\!], \tilde{\loc}}, \star^{(1)}_{F_H}). 
\end{align*}
\begin{corollary}\label{cor:PhiRes} Under the assumption of Theorem \ref{prop:grouphomF}, 
the homomorphism $\Phi$ restricts to the following algebra homomorphisms 
\begin{align*}
&\Phi: (\SH_{R_1[\![\btau]\!]}^{\fin}, \star_F) \to (\SH_{\tilde{R}[\![\btau]\!]}^{\fin}, \star^{(1)}_{F_H})\overset{\iota}{\cong} (\tilde{R}[\![\tilde{\bold{s}}]\!]\otimes_{ \tilde{R}[\![\bold{s}]\!]}\SH_{\tilde{R}[\![\bold{s}]\!]}^{\fin}, \star_{F_H^{(1)}}), 1_{ne_i}\mapsto 1_{\frac{n}{p} e_i}, \text{if $p|n$},\\
\text{and}\,\ 
&\Phi: (\SH_{R_1[\![\btau]\!]}^{f_H^{(1)}}, \star_{F}) \to (\tilde{R}[\![\btau]\!]\otimes_{ \tilde{R}[\![f_H(\btau)^p]\!]}\Image(\iota), \star^{(1)}_{F_H}) \overset{\iota}{\cong} (\tilde{R}[\![\tilde{\bold{s}}]\!]\otimes_{ \tilde{R}[\![\bold{s}]\!]}\SH_{\tilde{R}[\![\bold{s}]\!]}, \star_{F_H^{(1)}}). 
\end{align*}
Here, the two isomorphisms are induced by $\iota$ and under $\iota$ we have $\btau\mapsto \tilde{\bold{s}}$ and $f_H(\btau)^p\mapsto \bold{s}$. 
\end{corollary}
\begin{proof}
Consider the element $f_H(x^{i}_{k(\frac{v^i}{p})+s})^p$ in $R_1[\![\btau]\!][\![x_{[1, v]}]\!]$ with $k=0, 1, \cdots, p-1, s=1, \cdots, \frac{v^i}{p}$. Under the map $\Phi$, 
$f_H(x^{i}_{k(\frac{v^i}{p})+s})^p$ goes to \begin{align*}
&f_H(x^i_{s}+_{F}[k]_F\xi)^p
= \big(f_H(x^i_{s})+_{F_H} f_H([k]_F\xi)\big)^p 
=f_H(x^i_{s})^p+_{F_H^{(1)}} 0
=f_H(x^i_{s})^p. 
\end{align*}
Therefore, any generator $f(f_H(x^{i}_{k(\frac{v^i}{p})+s})^p)$ of $(\SH_{R_1}^{f_H^{(1)}}, \star_{F})$, under $\Phi$, is  mapped to $f(f_H(x_{s}^i)^p)$. Thus, the image of $\Phi$ lands in $\Image(\iota)$. 
Therefore, $\Phi$ induces an algebra homomorphism from $(\SH_{R_1[\![\btau]\!]}^{f_H^{(1)}}, \star_{F})$ to $(\tilde{R}[\![\btau]\!]\otimes_{ \tilde{R}[\![f_H(\btau)^p]\!]}\Image(\iota), \star^{(1)}_{F_H}) $. 

By definition, $\Phi$ maps the generators $1_{ne_i}$ of $(\SH_{R_1[\![\btau]\!]}^{\fin}, \star_F)$  to $1_{\frac{n}{p} e_i}\in \SH_{\tilde{R}[\![\btau]\!]}^{\fin}$, if $p|n$, to $0$ otherwise. This shows that $\Phi$ restricts to an algebra homomorphism from $(\SH_{R_1[\![\btau]\!]}^{\fin}, \star_F)$  to $(\SH_{\tilde{R}[\![\btau]\!]}^{\fin}, \star^{(1)}_{F_H})$.  
This completes the proof. 
\end{proof}

\begin{example}\label{cor:fin_non-deformed}
In this example, we consider the case when $\btau=\bold{0}$ and $\alpha$ is the zero homomorphism.  In this case, we choose $R_1$ to be $R$. By Remark~\ref{rmk:notclosed}(1), no localization is needed here: $(\SH_{\tilde{R}}, \star^{(1)}_{F_H})$ is a subalgebra of $(\SH_{\tilde{R}, \tilde{\loc}}, \star^{(1)}_{F_H})$. 
The notation $\star_F^{(2)}$ below denotes $\star^{(1)}_{F_H}$ for $H=0$ (so that $F_H=F^{(1)}$ and $F_H^{(1)}=F^{(2)}$). It is not to be confused with $\star_{F^{(2)}}$, the shuffle product of $F^{(2)}$. 
\begin{itemize}
\item
The subalgebra $(\SH_{R}^{f_H^{(1)}}, \star_{F})\subset (\SH_{R}, \star_{F})$ becomes $(\SH^{(2)}_{R}, \star_F) \subset (\SH_{R}, \star_F)$, which is generated by symmetric functions in $\{x_{[1, v]}^{p^2}\mid v\in \N^I\}$. 
\item 
The subalgebra $(\Image(\iota), \star^{(1)}_{F_H})\subset (\SH_{\tilde{R}}, \star^{(1)}_{F_H})$ becomes 
$(\SH^{(2)}_{\tilde{R}}, \star_F^{(2)})\subset (\SH_{\tilde{R}}, \star_F^{(2)})$, which consists of symmetric functions in $\{x_{[1, v]}^{p^2}\mid v\in \N^I\}$.
\end{itemize}
Corollary \ref{cor:PhiRes} gives the following commutative diagram
\begin{equation}\label{dia:FtoF2}
\begin{tikzcd}
(\SH_{R}, \star_F) \arrow[r, "\Phi"] & (\SH_{\tilde{R}}, \star_F^{(2)})&\\
(\SH_{R}^{(2)}, \star_F) \arrow[r, "\Phi"] \arrow[u,symbol=\subseteq]& (\SH_{\tilde{R}}^{(2)}, \star_F^{(2)}) \arrow[u,symbol=\subseteq] & (\SH_{\tilde{R}}, \star_{F^{(2)}})\arrow[l, "\cong", "(-)_{(2)}"'] 
\\
(\SH_{R}^{\fin}, \star_F) \arrow[r, "\Phi"] \arrow[u,symbol=\subseteq]& (\SH_{\tilde{R}}^{\fin}, \star_F^{(2)})\arrow[u,symbol=\subseteq]& (\SH_{\tilde{R}}^{\fin}, \star_{F^{(2)}})\arrow[l, "\cong", "(-)_{(2)}"'] 
\arrow[u,symbol=\subseteq]
\end{tikzcd}
\end{equation}
where the isomorphism \begin{align*}
(-)_{(2)}: (\SH_{\tilde{R}}, \star_{F^{(2)}}) &\cong ({\SH}^{(2)}_{\tilde{R}}, \star_F^{(2)}),\\
f(x_{[1, v]})&\mapsto (f(x_{[1, v]}))_{(2)}:=f(x^{p^2}_{[1, v]}), v\in \N^I
\end{align*} is given by the map $\iota$. 
\end{example}


\subsection{The Brauer quotient and the Frobenius morphism}\label{sec:Brauer}
We recall the Brauer quotient and the Brauer morphism; we refer to \cite{The} for the Brauer morphism of $G$-algebras, and to \cite{Las} for a survey. For their role in Smith theory and functoriality modulo $p$, see \cite{TV, LL, RW}.
Let $K$ be a field of characteristic $p>0$, and let
$C$ be a finite $p$-group. Let $X$ be a finite set with an action of $C$.  Let
$
X^C
$
be the set of $C$-fixed points.
Consider the permutation representation of $C$
$
KX:=\bigoplus_{x\in X}K e_x,
c\cdot e_x=e_{cx}.
$
For each proper subgroup $C'<C$, let
\[
\operatorname{Tr}_{C'}^C:(KX)^{C'}
\longrightarrow (KX)^C,
\qquad
m\longmapsto \sum_{c\in C/C'}c\cdot m
\]
be the relative trace map. The Brauer quotient of $KX$
is defined by
\[
(KX)(C):=
(KX)^C\bigg/
\sum_{C'<C}
\operatorname{Tr}_{C'}^C\bigl((KX)^{C'}\bigr) \cong KX^C.
\]
The Brauer morphism is the algebra homomorphism
\[
\operatorname{Br}_C:
\operatorname{End}_{KC}(KX)
\longrightarrow
\operatorname{End}_K(KX^C).
\]
As an example, we take $X$ to be the finite set of fixed points of $T^*\Gr(W)$ under $T(W)$, where $W=W_0\oplus (W_1\otimes \C[\Z/p])$ with dimension $w=w_0+pw_1$. There is an action of $C\cong \Z/p$ on $T^*\Gr(W)$ induced by the action on $\C[\Z/p]$. We have $|X|=2^{w}=2^{w_0+pw_1}$ and $|X^C|=2^{w_0+w_1}$. 
We can take
\[
K=
\mathbb F_p
\bigl(
\epsilon_1^{(0)},\ldots,\epsilon_{w_0}^{(0)},
\epsilon_1^{(1)},\ldots,\epsilon_{w_1}^{(1)},
\eta,\hbar
\bigr), 
\]
where \(\epsilon_i^{(0)}, i=1, \cdots w_0\) are the equivariant parameters of \(W_0\), \(\epsilon_i^{(1)}, i=1, \cdots, w_1\) are the equivariant parameters of  \(W_1\), \(\eta\) is the equivariant parameter corresponding to a generator of $C\cong \Z/p$ and  \(\hbar\) is the cotangent deformation parameter. 

The algebra homomorphism $\Phi$ of shuffle algebras
has the same fixed-orbit mechanism as $\operatorname{Br}_C$: after the substitution defining $\Phi$, the contributions from a non-fixed orbit of partitions cancel in characteristic $p$, and the fixed partitions give the shuffle product (Section~\ref{proofTHM}).
Upon localization, the shuffle algebra acts on the equivariant cohomology theory of Nakajima quiver varieties. We expect that the induced operator $\Phi$ on the permutation modules coincides with $\operatorname{Br}_C$ in the permutation module realization. Identifying this induced operator on the permutation modules requires a compatible realization of the target shuffle algebra; we do not pursue it here. 

On the side of the shuffle algebra, the relation with the Brauer quotient can be made precise as follows. Assume $\alpha\neq0$ and that the parameters $\btau$ are formal. For $h\in H$ and $f\in R_1[\![\btau]\!][\![x_{[1, v]}]\!]$, let $(h\cdot f)(x_{[1, v]}):=f(x_{[1, v]}+_Fh)$, where all the variables are translated by $h$, and let $\Tr_H:=\sum_{h\in H}h$. For $p\mid v$ and $m:=\frac{v}{p}$, we write $x^i_{s, k}:=x^i_{km^i+s}$, so that \eqref{eq:stoxXi} reads $x^i_{s, k}\mapsto x^i_s+_F[k]_F\xi$. As in the proof of Lemma~\ref{lem:gamma}, the ring homomorphism $\tilde{R}[\![\btau]\!][\![x_{[1, m]}]\!]\to\tilde{R}[\![\btau]\!][\![x_{[1, m]}]\!]$, $x^i_s\mapsto f_H(x^i_s)^p$, $\btau\mapsto\btau$, induces an algebra monomorphism
\[
\iota_{\btau}: (\SH_{\tilde{R}[\![\btau]\!]}, \star_{F_H^{(1)}}|_{f_H(\btau)^p})\to(\SH_{\tilde{R}[\![\btau]\!], \tilde{\loc}}, \star^{(1)}_{F_H}),
\]
where $\star_{F_H^{(1)}}|_{f_H(\btau)^p}$ is the shuffle product of $F_H^{(1)}$ over $\tilde{R}[\![\btau]\!]$ in which the parameters of \S\ref{subsec:NotaSets} are $f_H(\tau_\alpha)^p$, $\alpha\in[1, k]$. Its image in degree $m$ is $\tilde{R}[\![\btau]\!][\![f_H(x_{[1, m]})^p]\!]^{\fS_m}$.
\begin{prop}\label{prop:BrauerPhi}
Assume $\alpha\neq0$ and that the parameters $\btau$ are formal.
\begin{enumerate}
\item The group $H$ acts on $(\SH_{R_1[\![\btau]\!]}, \star_F)$ by algebra automorphisms, and $\Phi(h\cdot f)=\Phi(f)$ for all $f\in\SH_{R_1[\![\btau]\!]}$ and $h\in H$. Hence $\Tr_H(\SH_{R_1[\![\btau]\!]})$ is a two-sided ideal of $\SH^H_{R_1[\![\btau]\!]}$, and $\Phi(\Tr_H(\SH_{R_1[\![\btau]\!]}))=0$.
\item For every $f\in\SH^H_{R_1[\![\btau]\!], v}$ with $p\mid v$, we have
\[
\Phi(f)\in\tilde{R}[\![\btau]\!][\![(x^i_s)^p]\!]^{\fS_m}=\tilde{R}[\![\btau]\!][\![f_H(x^i_s)^p]\!]^{\fS_m}.
\]
\item For $i\in I$ and $n\in\bbN$, let $e^i_n\in\SH_{R_1, v}$ be the $n$-th elementary symmetric function of the elements $f_H(x^i_s)$, $s\in[1, v^i]$. Then $e^i_n$ is $H$-invariant, $\Phi(e^i_{pj})=e_j\big(f_H(x^i_1)^p, \ldots, f_H(x^i_{m^i})^p\big)$, and $\Phi(e^i_n)=0$ if $p\nmid n$. Consequently, the closure of the $\tilde{R}[\![\btau]\!]$-span of $\Phi(\SH^H_{R_1[\![\btau]\!], v})$ is $\tilde{R}[\![\btau]\!][\![f_H(x_{[1, m]})^p]\!]^{\fS_m}=\iota_{\btau}(\SH_{\tilde{R}[\![\btau]\!], m})$.
\end{enumerate}
Therefore $\Phi$ factors through the Brauer quotient $\SH^H_{R_1[\![\btau]\!]}/\Tr_H(\SH_{R_1[\![\btau]\!]})$, and it induces an algebra homomorphism
\[
\overline{\Phi}: \SH^H_{R_1[\![\btau]\!]}\big/\Tr_H(\SH_{R_1[\![\btau]\!]})\longrightarrow(\SH_{\tilde{R}[\![\btau]\!]}, \star_{F_H^{(1)}}|_{f_H(\btau)^p}), \qquad \overline{\Phi}(f):=\iota_{\btau}^{-1}(\Phi(f)),
\]
whose image has a dense $\tilde{R}[\![\btau]\!]$-span. In particular, the second homomorphism of Corollary~\ref{cor:PhiRes} extends from $\SH^{f_H^{(1)}}_{R_1[\![\btau]\!]}$ to $\SH^H_{R_1[\![\btau]\!]}$, with the same target.
\end{prop}
\begin{proof}
(1) The shuffle factor $\fac_F(x_A|x_B; \btau)$ is a function of the differences $x^i_s-_Fx^j_r$ and of the parameters, which are not translated. Hence $(h\cdot f)\star_F(h\cdot g)=h\cdot(f\star_Fg)$. Let $h=[j]_F\xi$. For $f\in\SH_{R_1[\![\btau]\!], v}$ with $p\mid v$,
\[
\Phi(h\cdot f)=f\big((x^i_s+_F[k+j]_F\xi)_{i, s, k}\big)=\Phi(f),
\]
since $[p]_F\xi=0$ and $f$ is symmetric in the variables $x^i_{s, 0}, \ldots, x^i_{s, p-1}$ of each block. For $p\nmid v$ both sides are zero. For $a\in\SH_{R_1[\![\btau]\!]}$ and $g\in\SH^H_{R_1[\![\btau]\!]}$, we have $\Tr_H(a)\in\SH^H_{R_1[\![\btau]\!]}$ and $\Tr_H(a)\star_Fg=\sum_h(h\cdot a)\star_F(h\cdot g)=\Tr_H(a\star_Fg)$, and similarly $g\star_F\Tr_H(a)=\Tr_H(g\star_Fa)$. Finally, $\Phi(\Tr_H(a))=p\,\Phi(a)=0$ in $\tilde{R}$.

(2) Since $\xi$ lies in the maximal ideal of $R_1$, the substitution $x^i_{s, k}=u^i_{s, k}+_F[k]_F\xi$ is a continuous automorphism of $R_1[\![\btau]\!][\![x_{[1, v]}]\!]$, with inverse $u^i_{s, k}=x^i_{s, k}-_F[k]_F\xi$. Write $g(u):=f(x)$. Then $\Phi(f)$ is the image in $\tilde{R}[\![\btau]\!][\![x_{[1, m]}]\!]$ of $g$ restricted to $u^i_{s, k}=x^i_s$. Let $\sigma$ be the shift of the index $k$, for all $(i, s)$ at once: $(\sigma u)^i_{s, k}=u^i_{s, k+1}$, the index $k$ being taken modulo $p$. As $f$ is symmetric and $H$-invariant,
\[
g(\sigma u)=f\big((u^i_{s, k+1}+_F[k]_F\xi)_{i, s, k}\big)=f\big((u^i_{s, k}+_F[k-1]_F\xi)_{i, s, k}\big)=\big((-\xi)\cdot f\big)(x)=f(x)=g(u).
\]
Write $g=\sum_ec_eu^e$, where $e=(e^i_{s, k})$ runs over the exponent vectors. Then $c_{\sigma(e)}=c_e$, so the coefficients are constant on the $\sigma$-orbits of exponent vectors, which have size $1$ or $p$. The restriction $u^i_{s, k}\mapsto x^i_s$ maps all the monomials of one orbit to the same monomial. So an orbit of size $p$ contributes $p\,c_e\,x^{(\cdot)}$, which is zero in $\tilde{R}[\![\btau]\!][\![x_{[1, m]}]\!]$, and an exponent vector fixed by $\sigma$ has $e^i_{s, k}=e^i_{s, 0}$ for all $k$, and restricts to $\prod_{i, s}(x^i_s)^{pe^i_{s, 0}}$. Each monomial in the variables $x^i_s$ receives contributions from finitely many exponent vectors. Hence $\Phi(f)\in\tilde{R}[\![\btau]\!][\![(x^i_s)^p]\!]$, and $\Phi(f)$ is symmetric by Lemma~\ref{lem:perm_inv}. In $\tilde{R}[\![x]\!]$, we have $f_H(x)^p=f_H^{(1)}(x^p)$, where $f_H^{(1)}$ is obtained from $f_H$ by raising the coefficients to the $p$-th power. The linear coefficient of $f_H^{(1)}$ is $c^p$, with $c=\prod_{a=1}^{p-1}[a]_F\xi$, which is invertible in $\tilde{R}$ by Assumption~\ref{assump:tildeR}(3). So $f_H^{(1)}$ is invertible under composition, and $\tilde{R}[\![\btau]\!][\![(x^i_s)^p]\!]=\tilde{R}[\![\btau]\!][\![f_H(x^i_s)^p]\!]$.

(3) Since $f_H(x+_Fh)=f_H(x)$ for $h\in H$, the elements $e^i_n$ are $H$-invariant. As $\Phi(f_H(x^i_{s, k}))=f_H(x^i_s+_F[k]_F\xi)=f_H(x^i_s)$, we have, in $\tilde{R}[\![x_{[1, m]}]\!][t]$,
\[
\Phi\Big(\sum_ne^i_nt^n\Big)=\prod_{s=1}^{m^i}\big(1+f_H(x^i_s)t\big)^p=\prod_{s=1}^{m^i}\big(1+f_H(x^i_s)^pt^p\big).
\]
This gives the formulas for $\Phi(e^i_n)$. On each graded piece, $\Phi$ is a continuous ring homomorphism for the commutative multiplication of power series. Hence the image of $\Phi_v$ contains all power series in the elements $e_j(f_H(x^i_1)^p, \ldots, f_H(x^i_{m^i})^p)$, $i\in I$, $1\leq j\leq m^i$, with coefficients in the image of $R_1[\![\btau]\!]$. Their $\tilde{R}[\![\btau]\!]$-span is dense in $\tilde{R}[\![\btau]\!][\![f_H(x_{[1, m]})^p]\!]^{\fS_m}$, and by (2) the image is contained in this ring.

The algebra statement follows from (1), (2) and Theorem~\ref{prop:grouphomF}, since $\iota_{\btau}$ is an algebra monomorphism onto $\tilde{R}[\![\btau]\!][\![f_H(x_{[1, m]})^p]\!]^{\fS_m}$ in each degree $m$. For the last statement, note that $f_H(\tau_\alpha)^p=f_H^{(1)}(\tau_\alpha^p)$ with $f_H^{(1)}$ invertible under composition, so that $\tilde{R}[\![f_H(\btau)^p]\!]=\tilde{R}[\![\btau^p]\!]$. Hence $\tilde{R}[\![\btau]\!]$ is a free $\tilde{R}[\![f_H(\btau)^p]\!]$-module with the finite basis $\{\btau^a\mid a\in[0, p-1]^k\}$, and the image of $\iota_{\btau}$ is $\tilde{R}[\![\btau]\!]\otimes_{\tilde{R}[\![f_H(\btau)^p]\!]}\Image(\iota)$.
\end{proof}
\begin{remark}\label{rmk:Brauerkernel}
(1) The same argument shows that the map $\Phi^{[d]}$ of Theorem~\ref{thm2} vanishes on the relative traces $\Tr_{H'}^H(\SH^{H'}_{R_d[\![\btau]\!]})$ from all proper subgroups $H'<H$. Indeed, $\Phi^{[d]}(h\cdot f)=\Phi^{[d]}(f)$ for all $h\in H$, as the translation by $h$ permutes the variables of each block, and the index $[H:H']$ is divisible by $p$. So $\Phi^{[d]}$ factors through the Brauer quotient $\SH^H_{R_d[\![\btau]\!]}/\sum_{H'<H}\Tr_{H'}^H(\SH^{H'}_{R_d[\![\btau]\!]})$ as well.

(2) The homomorphism $\overline{\Phi}$ is not injective in general. Indeed, $H$ acts trivially on $\SH_{R_1[\![\btau]\!]}$ modulo $\xi$, so $\Tr_H(g)\equiv p\,g$ modulo $\xi$, and $\Tr_H(\SH_{R_1[\![\btau]\!]})$ is contained in $(p, \xi)\SH_{R_1[\![\btau]\!]}$. But for $p\nmid v$, the element $1_v$ is $H$-invariant and lies in the kernel of $\Phi$, while it does not lie in $(p, \xi)\SH_{R_1[\![\btau]\!]}$, since $(p, \xi)$ is contained in the maximal ideal of $R_1$. For $F=F_a$ and $R_1=\mathbb{F}_p[\![\xi]\!]$, computations in small degrees suggest that the kernel of $\overline{\Phi}$ is annihilated by $\xi^{p-1}$. In the polynomial model of \S\ref{subsec:additive}, where $\xi=1$, see Remark~\ref{rmk:polyBrauer}.
\end{remark}

\subsection{Iteration of Frobenius homomorphism}\label{sec:iteration}
In this section, we discuss the iteration of the Frobenius homomorphism $\Phi$. Let $R_d$ be a complete local Noetherian $R$-algebra with  residue characteristic $p$, which is an integral domain.
Assume we are given an injective  group homomorphism
\begin{equation*}
\alpha: (\Z/p\Z)^d \to {}_pF(R_d).
\end{equation*} Let $H$ be the image of $\alpha$. Then $H\cong (\Z/p\Z)^d$. Similarly to \S\ref{subsec:Lubin}, the series
\begin{equation}\label{def:f_H2}
f_H(x):=\prod_{h\in H} (x+_{F} h)\end{equation} is an element in $R_d[\![x]\!]$.
\begin{lemma}\label{lem:iterLubin}
There is a unique formal group law $F_H$ defined over $R_d$ such that $f_{H}: F\to F_H$ is a homomorphism of formal group laws. In particular,
\begin{equation}\label{eq:ig2}
f_{H}(u)+_{F_H} f_{H}(v)=f_{H}(u+_Fv).
\end{equation}
\end{lemma}
\begin{proof}
The uniqueness holds because $R_d$ is a domain and $f_H\neq0$, so that the substitution $u\mapsto f_H(u)$, $v\mapsto f_H(v)$ is an injective endomorphism of the ring $R_d[\![u, v]\!]$.

We prove the existence by induction on $d$, iterating Lubin's theorem from \S\ref{subsec:Lubin}. For $d=0$, we have $f_H(x)=x$ and $F_H=F$. Let $d\geq1$. Denote the standard generators of $(\Z/p\Z)^d$ by $b_1, \cdots, b_d$, put $\xi_j:=\alpha(b_j)$, and let $H'\subset H$ be the subgroup generated by $\xi_1, \cdots, \xi_{d-1}$. By induction, there is a formal group law $F_{H'}$ over $R_d$ such that $f_{H'}: F\to F_{H'}$ is a homomorphism. Consider the element
\[
\eta:=f_{H'}(\xi_d)=\prod_{h'\in H'}(\xi_d+_Fh')
\]
of the maximal ideal of $R_d$. We have $[p]_{F_{H'}}(\eta)=f_{H'}([p]_F\xi_d)=f_{H'}(0)=0$. Moreover, $\eta\neq0$: since $\alpha$ is injective, $\xi_d\notin H'$, so each factor $\xi_d+_Fh'$ is non-zero, and $R_d$ is a domain. Hence $c\mapsto [c]_{F_{H'}}\eta$ is an injective group homomorphism $\Z/p\to {}_pF_{H'}(R_d)$; let $H''$ be its image. By \S\ref{subsec:Lubin}, applied to the formal group law $F_{H'}$ over $R_d$ and the subgroup $H''$, there is a formal group law $(F_{H'})_{H''}$ over $R_d$ such that
\[
f_{H''}(y)=\prod_{c\in \Z/p}(y+_{F_{H'}}[c]_{F_{H'}}\eta)
\]
is a homomorphism from $F_{H'}$ to $(F_{H'})_{H''}$. Since $f_{H'}$ is a homomorphism, we have $[c]_{F_{H'}}\eta=f_{H'}([c]_F\xi_d)$ and
\[
f_{H''}(f_{H'}(x))=\prod_{c\in \Z/p}f_{H'}(x+_F[c]_F\xi_d)=\prod_{c\in \Z/p}\prod_{h'\in H'}(x+_F[c]_F\xi_d+_Fh')=f_H(x).
\]
Therefore $f_H=f_{H''}\circ f_{H'}$ is a homomorphism from $F$ to $F_H:=(F_{H'})_{H''}$. 
\end{proof}

Consider a ring $\tilde{R}_d$ with the following assumptions.
\begin{enumerate}
\item $\tilde{R}_d$ is a commutative ring of characteristic $p$;
\item there is a ring homomorphism from $R_d$ to $\tilde{R}_d$; 
\item for any non-zero element $h$ in $H$, the image of $h$ in $\tilde{R}_d$ is invertible.
\end{enumerate}
Denote the generators of $(\Z/p\Z)^d$ by $b_1, \cdots, b_d$. 
We then have $\langle b_i \rangle \cong \Z/p\Z$, for $i=1, \cdots, d$.
Fix $d$. For a dimension vector $v$ such that $p^d\mid v$, fix a set isomorphism
\begin{align*}
 [1, \frac{v}{p^d}]\times \{0, \ldots, p-1\} \times \cdots \times \{0, \ldots, p-1\} &\cong [1, v], \\
  (\bar{s}, a_1, \cdots, a_d) &\mapsto \bar{s}+a_1\frac{v}{p^d}+a_2\frac{v}{p^{d-1}}+\cdots +a_d \frac{v}{p}. 
\end{align*}
There is a natural action of $H$ on the set $[1, \frac{v}{p^d}]\times \{0, \ldots, p-1\} \times \cdots \times \{0, \ldots, p-1\}$ such that $b_i$ cyclically permutes the $i$-th component $\{0, \ldots, p-1\}$. It induces an action of $H$ on $[1, v]$.

Define an $R_d$-module homomorphism \begin{equation}\label{Phik}
\Phi^{[d]}: \SH_{R_d[\![\btau]\!]}\to \SH_{\tilde{R}_d[\![\btau]\!]}
\end{equation}
as follows.  \begin{enumerate}
\item If $p^d \nmid v$, then $\Phi^{[d]}_{v}$ maps the $v$-graded piece $\SH_{R_d[\![\btau]\!], v}$ to zero.
\item If $p^d \mid v$, the map $\Phi^{[d]}_v: \SH_{R_d[\![\btau]\!], v}=R_d[\![\btau]\!]
[\![x_{[1, v]} ]\!]^{\fS_v} \to \SH_{\tilde{R}_d[\![\btau]\!], \frac{v}{p^d}}
=\tilde{R}_d[\![\btau]\!]
[\![x_{[1, \frac{v}{p^d}]} ]\!]^{\fS_{\frac{v}{p^d}}}$ is the restriction of the following map $R_d[\![\btau]\!]
[\![x_{[1, v]} ]\!] \to 
\tilde{R}_d[\![\btau]\!]
[\![x_{[1, \frac{v}{p^d}]} ]\!]$, $\btau\mapsto \btau$ and
\begin{align*} x^{i}_{\bar{s}+a_1\frac{v^i}{p^d}+a_2\frac{v^i}{p^{d-1}}+\cdots +a_d \frac{v^i}{p}}\mapsto x_{\bar{s}}^i+_{F} [a_1]_{F}\xi_1+_F\cdots+_{F} [a_d]_{F}\xi_d, \end{align*}
for each $i\in I, a_j=0, 1, \cdots, p-1, \bar{s}=1, \cdots, \frac{v^i}{p^d}$. Here 
$\xi_1=\alpha(b_1), \xi_2=\alpha(b_2), \cdots, \xi_d=\alpha(b_d)$ are the generators of $H\subset {}_pF(R_d)$. 
\end{enumerate}

There is an action of $H$ on $R_d[\![\btau]\!]
[\![x_{[1, v]}]\!]$ by the shifting operator 
\[
\xi_j \cdot x^i_s= x^i_s+_{F}\xi_j, \text{ for all} \,\ i\in I, s\in [1, v^i], \text{and $j=1, \cdots, d$}.
\] 
Let 
\[(\SH_{R_d[\![\btau]\!]}^H, \star_F)=(\oplus_{v\in \N^I} R_d[\![\btau]\!]
 [\![x_{[1, v]}]\!]^{H\times \fS_v}, \star_{F})\subset  (\SH_{R_d[\![\btau]\!]}, \star_F)\] be the subspace consisting of $H\times \fS_v$-invariant elements in $R_d[\![\btau]\!]
 [\![x_{[1, v]}]\!]$ as $v$ varies in $\bbN^I$. 
 
The following is parallel to Definition \ref{shuffle:F_H(1)}.  \begin{definition}\label{def:stard}
For $v\in\bbN^I$, let $\tilde{R}_d[\![\btau]\!][\![x_{[1, v]}]\!]_{\tilde{\loc}}$ be the localization of $\tilde{R}_d[\![\btau]\!][\![x_{[1, v]}]\!]$ that inverts the elements $f_H(x^i_r-_Fx^i_s)$, for $i\in I$ and $r\neq s$ in $[1, v^i]$. We define the localized shuffle algebra $(\SH_{\tilde{R}_d[\![\btau]\!], \tilde{\loc}}, \star^{(d)}_{F_H})$, where, as a graded $\tilde{R}_d[\![\btau]\!]$-module, $\SH_{\tilde{R}_d[\![\btau]\!], \tilde{\loc}}=\bigoplus_{v\in\bbN^I} \big(\tilde{R}_d[\![\btau]\!][\![x_{[1, v]}]\!]_{\tilde{\loc}}\big)^{\fS_v}$. The multiplication $\star^{(d)}_{F_H}$ is defined similarly to \eqref{mul:starF}, where the shuffle factor is given by 
\begin{align*}
\fac_{F_H^{(d)}}((f_{(1)})^df_{H}(x_{A}) \mid 
(f_{(1)})^d f_{H}(x_{B}); 
(f_{(1)})^d f_{H}(\btau))
=\Big(\fac_{F_H}(\prod_{h\in H}(x_{A}+_{F}h) \mid 
\prod_{h\in H}(x_{B}+_{F} h); \prod_{h\in H}(\btau+_{F}h))\Big)^{p^d}.
\end{align*}
\end{definition}
 Similarly to Theorem \ref{prop:grouphomF}, we have the following result.
\begin{theorem}\label{thm2}
Assume that the parameters $\btau$ are formal variables, and let $R_d$, $\alpha$, $H$, $F_H$ and $\tilde{R}_d$ be as above. Then the map  $\Phi^{[d]}: (\SH_{R_d[\![\btau]\!]}^H, \star_{F})\to (\SH_{\tilde{R}_d[\![\btau]\!], \tilde{\loc}}, \star^{(d)}_{F_H})$ defined as the restriction of \eqref{Phik} to $\SH_{R_d[\![\btau]\!]}^H$, is an algebra homomorphism. Its image consists of power series, and it is a subalgebra of $(\SH_{\tilde{R}_d[\![\btau]\!], \tilde{\loc}}, \star^{(d)}_{F_H})$.
\end{theorem}
The proof is similar to the proof of Theorem \ref{prop:grouphomF} and we skip the proof. 

\section{Proof of Theorem \ref{prop:grouphomF}}\label{proofTHM}
\subsection{A cyclic group action}

Consider the dimension vector $v=(v^i)_{i\in I}$ of $Q$ such that $p\mid v$. We introduce an order-$p$ automorphism, denoted by $b$. Let $\langle b \rangle$ be the cyclic group generated by $b$. 
The action of $\langle b \rangle$ motivates the definition of $\Phi$ in \S\ref{eqref:grouphom}. 

There is a natural one-to-one correspondence between the two $I$-tuples of sets \[[1,\frac{v}{p}]\times\{0,\dots,p-1\}\cong [1,v]\] given as follows. 
Let $(u,k)\in [1,\frac{v}{p}]\times\{0,\dots,p-1\}$, where $u=(u_i)_{i\in I} \in [1,\frac{v}{p}]$ and $k\in \{0,\dots,p-1\}$. The bijection sends $(u,k)$ to \[(k(\frac{v^i}{p})+u_i)_{i\in I}\in [1,v].\]
For each $u=(u_i) \in [1,\frac{v}{p}]$, the image of $\{u\}\times \{0, 1, \ldots, p-1\}$ under the bijection above determines an $I$-tuple of subsets of $[1,v]$ denoted by $S_u$. 

There is a $\bbZ/p$-action on $\{0,\ldots,p-1\}$ by the cyclic permutation. This induces an action of $\bbZ/p$ on $[1,\frac{v}{p}]\times\{0,\ldots,p-1\}\cong [1, v]$. 
The automorphism induced by the element $1\in \bbZ/p$ is denoted by \[b:[1, v]\to [1, v].\]
Note that the orbit space is in natural one-to-one correspondence with $[1,\frac{v}{p}]$. 
For each $u\in [1,\frac{v}{p}]$, the corresponding orbit is $S_u$.

Recall that the set of indeterminates $x_{[1, v]}$ is indexed by $\sqcup_{i\in I}[1,v^i]$. 
For each $s\in \sqcup_{i\in I}[1,v^i]$, its $I$-component determines an $i\in I$, and its  $[1,v^i]$-component is a number
$k(\frac{v^i}{p})+u$ with $k\in \{0,1,\dots,p-1\}$ and $u\in [1,\frac{v^i}{p}]$.
We simply write $d(s):=k\in \{0,1,\dots,p-1\}$, and refer to it as the distance. The $\bbZ/p$-orbits on $[1,v^i]$ are in natural bijection with $[1,\frac{v^i}{p}]$, and hence we write 
$\bar{s}\in \sqcup_{i\in I} [1, \frac{v^i}{p}]$ for the representative of the orbit $\bbZ/p \cdot s$. 

We do not consider such a $\langle b \rangle$-action on the set $[1, v]$
if $p\nmid v$. 

\begin{example}
    In the case $I=\{\pt\}$, the above can be simplified and visualized as follows. 
Consider the following standard subsets of $[1, v]$, where $v\in \N$:
\[
S_{u}:=\left\{u, \frac{v}{p}+u, \cdots, (p-1)\frac{v}{p}+u \right\}\subset [1, v], \text{where}\,\ 1\leq u\leq \frac{v}{p}. 
\]
We then have the decomposition
\begin{equation}\label{eq:b-orbit}
S_1\sqcup S_2\sqcup \cdots \sqcup S_{\frac{v}{p}}=[1, v]. 
\end{equation}
Define an action of an automorphism $b$ on each $S_u$ by a cyclic permutation of its $p$ elements, that is, \[
b(k\frac{v}{p}+u)= (k+1)\frac{v}{p}+u, \text{ for $0\leq k\leq p-2$, and $b((p-1)\frac{v}{p}+u)=u$.}
\]
We arrange the elements in $[1, v]$ as a $p\times \frac{v}{p}$ rectangle as follows, so that the $u$-th column consists of elements in $S_u$: 
\begin{equation}\label{eq:picb0}
\xymatrix{
{1} \ar@/^1.0pc/@[red][d]^{b}& {2} \ar@/^1.0pc/@[red][d]^{b}&  & {\frac{v}{p}-1}\ar@/^1.0pc/@[red][d]^{b}& {\frac{v}{p}}\ar@/^1.0pc/@[red][d]^{b}\\ 
{\frac{v}{p}+1} \ar@/^1.0pc/@[red][d]^{b}& {\frac{v}{p}+2} \ar@/^1.0pc/@[red][d]^{b}& \cdots & {2\frac{v}{p}-1}\ar@/^1.0pc/@[red][d]^{b}& {2\frac{v}{p}}\ar@/^1.0pc/@[red][d]^{b}\\ 
\vdots \ar@/^1.0pc/@[red][d]^{b}& \vdots \ar@/^1.0pc/@[red][d]^{b}&&  \vdots\ar@/^1.0pc/@[red][d]^{b} &\vdots\ar@/^1.0pc/@[red][d]^{b}\\
{(p-1)\frac{v}{p}+1}  \ar@/^2.0pc/@[red][uuu]_{b} & {(p-1)\frac{v}{p}+2} \ar@/^2.0pc/@[red][uuu]_{b}& \cdots & {v-1}\ar@/^2.0pc/@[red][uuu]_{b}& {v}\ar@/^2.0pc/@[red][uuu]_{b}
}
\end{equation}
The $b$-action is illustrated by the red arrows. 
Thus, the cyclic group $\langle b\rangle$ generated by $b$ acts transitively on $S_u$ and \eqref{eq:b-orbit} is the  $\langle b\rangle$-orbit decomposition.

We also arrange the indeterminates $x_{[1, v]}$ as a $p\times \frac{v}{p}$ rectangle, so that the $u$-th column is labelled by the set $S_u$: 
\begin{equation}\label{eq:picb}
\xymatrix{
x_{1} \ar@/^1.0pc/@[red][d]^{b}& x_{2} \ar@/^1.0pc/@[red][d]^{b}& \cdots & x_{\frac{v}{p}-1}\ar@/^1.0pc/@[red][d]^{b}& x_{\frac{v}{p}}\ar@/^1.0pc/@[red][d]^{b}\\ 
x_{\frac{v}{p}+1} \ar@/^1.0pc/@[red][d]^{b}& x_{\frac{v}{p}+2} \ar@/^1.0pc/@[red][d]^{b}& \cdots & x_{2\frac{v}{p}-1}\ar@/^1.0pc/@[red][d]^{b}& x_{2\frac{v}{p}}\ar@/^1.0pc/@[red][d]^{b}\\ 
\vdots \ar@/^1.0pc/@[red][d]^{b}& \vdots \ar@/^1.0pc/@[red][d]^{b}&&  \vdots\ar@/^1.0pc/@[red][d]^{b} &\vdots\ar@/^1.0pc/@[red][d]^{b}\\
x_{(p-1)\frac{v}{p}+1}  \ar@/^2.0pc/@[red][uuu]_{b} & x_{(p-1)\frac{v}{p}+2} \ar@/^2.0pc/@[red][uuu]_{b}& \cdots & x_{v-1}\ar@/^2.0pc/@[red][uuu]_{b}& x_{v}\ar@/^2.0pc/@[red][uuu]_{b}
}
\end{equation}
The automorphism $b$ acts on $x_{[1, v]}$ by
$
b(x_{s})=x_{b(s)} 
$, which is a cyclic permutation vertically as illustrated in the above picture. The quotient of the $\langle b\rangle$-action on  $\{x_1, \cdots, x_{v}\}$ (the rectangle) is given by $\{x_1, \cdots, x_{\frac{v}{p}}\}$ (the first row). For each variable $x_s$, denote by $x_{\bar{s}}$ (with $\bar{s}\in [1, \frac{v}{p}]$) the unique representative such that $x_s$ and $x_{\bar{s}}$ are in the same $\langle b \rangle$-orbit. 
\end{example}

\begin{proof}[Proof of Lemma~\ref{lem:perm_inv}]
In the symmetric group $\mathfrak{S}_{{v}}$, we have commuting subgroups $(\mathfrak{S}_{\frac{v}{p}})_{i}$ according to the partition of $[1, v]$ into $p$ rows in Picture \eqref{eq:picb0}, where $i=1, \cdots, p$. Conjugation by $b$ gives a group homomorphism $(\mathfrak{S}_{\frac{v}{p}})_{i}\to (\mathfrak{S}_{\frac{v}{p}})_{i+1} $. For actions on $x_{[1, v]}$, $(\mathfrak{S}_{\frac{v}{p}})_i$ acts horizontally on row $i$ and $\langle b \rangle$ acts vertically as in the picture \eqref{eq:picb}.
We have the diagonal embedding $\Delta(\mathfrak{S}_{\frac{v}{p}})\subset \prod_{i=1}^p (\mathfrak{S}_{\frac{v}{p}})_{i}\subset \mathfrak{S}_{{v}}$. 
For any element $\sigma\in (\mathfrak{S}_{\frac{v}{p}})_{1}$, let $\tilde{\sigma}\in \Delta(\mathfrak{S}_{\frac{v}{p}})$ be the corresponding element under the isomorphism $(\mathfrak{S}_{\frac{v}{p}})_{1} \cong \Delta(\mathfrak{S}_{\frac{v}{p}})$. 
Formula-wise, we have
\[
\tilde{\sigma}=(\sigma)(b\sigma b^{-1}) (b^2\sigma b^{-2})\cdots (b^{p-1}\sigma b^{-(p-1)}) \in \mathfrak{S}_v
\] where $\sigma$ acts on the first row $x_{[1, \frac{v}{p}]}$, $b\sigma b^{-1}$ acts on the second row $x_{[\frac{v}{p}+1, 2\frac{v}{p}]}$ etc. 
For any $\mathfrak{S}_v$-invariant $f(x_{[1, v]})$, for any $\sigma\in \mathfrak{S}_{\frac{v}{p}}$, we have
\[
\sigma\cdot \Phi(f)
=\Phi(\tilde{\sigma}\cdot f)
=\Phi( f). 
\]
Therefore, $\Phi(f)$ is $\mathfrak{S}_{\frac{v}{p}}$-invariant. 
\end{proof}

\subsection{Proof of Theorem \ref{prop:grouphomF} in the case \texorpdfstring{$\alpha=0$}{alpha=0}}
In this subsection, we assume that the homomorphism $\alpha$ is zero; then the deformation parameter $\btau$ is $\bold{0}$, by the assumption of Theorem~\ref{prop:grouphomF}. We take $R_1=R$. We now prove Theorem \ref{prop:grouphomF} in this case.

\label{sec:trivial-def-shuffle}
The shuffle algebra $(\SH_R, \star_F)$ defined in \S\ref{subsec:shuffle} has the following shuffle factor 
\begin{equation}
\fac_F(x_A|x_B; \bold{0})=\prod_{i\in I}\prod_{s\in A^i}\prod_{r\in B^i}\frac{x^i_s-_{F}x^i_r}{x^i_r-_{F}x^i_s}\cdot\prod_{h\in H}\Big(
(x_{B^{\inc(h)}}-_Fx_{A^{\out(h)}})
(x_{B^{\out(h)}}-_Fx_{A^{\inc(h)}})
\Big)
\end{equation}
in $R[\![x_{[1, v]}]\!]$, where the second product is shorthand for the corresponding product over $s$ and $r$ as in \eqref{equ:fac2}. 
Note that here, due to the cancellation of denominators, no localization of $R[\![x_{[1, v]}]\!]$ is needed: each factor $\frac{x^i_s-_{F}x^i_r}{x^i_r-_{F}x^i_s}=\frac{[-1]_F(y)}{y}\big|_{y=x^i_r-_Fx^i_s}$ is a unit in $R[\![x_{[1, v]}]\!]$. 

We also notice that the subalgebra $(\SH_{\tilde{R}}, \star^{(1)}_{F_H})$ of the algebra from Definition \ref{shuffle:F_H(1)} (see Remark~\ref{rmk:notclosed}(1)) has the shuffle factor given by 
\begin{align*}
\fac_{F^{(2)}}((x_{A})^{p^2} \mid 
(x_{B})^{p^2}; 
\bold{0})=
\big(\fac_{F}(x_{A} \mid 
x_{B}; \bold{0})\big)^{p^2}.
\end{align*}
Therefore, we write $(\SH_{\tilde{R}}, \star^{(1)}_{F_H})$  simply as $(\SH_{\tilde{R}}, \star^{(2)}_{F})$.

Recall that the homomorphism $\Phi: (\SH_{R}, \star_F)\to (\SH_{\tilde{R}}, \star^{(2)}_{F})$ now takes the following form: 
\begin{enumerate}
\item If $p\nmid v$, then $\Phi_{v}$ maps the $v$-graded piece $\SH_{R, v}$ to zero. 
\item If $p\mid v$, the map $\Phi_v: \SH_{R, v}=R
[\![x_{[1, v]} ]\!]^{\fS_v} \to \SH_{\tilde{R}, \frac{v}{p}}
=\tilde{R}
[\![x_{[1, \frac{v}{p}]} ]\!]^{\fS_{\frac{v}{p}}}$ is the restriction of the map
\[
R
[\![x_{[1, v]} ]\!] \to 
\tilde{R}
[\![x_{[1, \frac{v}{p}]} ]\!],  \,\ 
x^{i}_{k(\frac{v^i}{p})+s}\mapsto x^i_{s}, \hbox{ for each }i\in I, k=0, 1, \cdots, p-1, s=1, \cdots, \frac{v^i}{p}.
\]
\end{enumerate} 
In particular, $\Phi_v$ satisfies the property $\Phi(f(x_A))=\Phi(f(x_{b(A)}))$, for any subset $A\subset [1, v]$. 
\begin{definition}
If $p\mid v$, we call the partition $(A, B)\vdash [1, v]$ an {even partition} if $A= b(A)$ (necessarily $B= b(B)$). Otherwise, we call $(A, B)$ an uneven partition. 
\end{definition} 
\begin{proof}[Proof of Theorem \ref{prop:grouphomF} for $\alpha=0$]
We now verify that $\Phi$ is an algebra homomorphism. Let $v_1, v_2$ be two dimension vectors such that $v=v_1+v_2$. Let $f(x_{[1, v_1]})\in \SH_{R, v_1}$ and $g(x_{[1, v_2]})\in \SH_{R, v_2}$, so that $f \star_F g\in \SH_{R, v}$. 
We show that 
\begin{equation}\label{eq:alghom0}
\Phi(f \star_F  g)=\Phi(f) (\star^{(2)}_{F}) \Phi(g). 
\end{equation}

There are 4 cases: 

\textbf{Case 1}: If $p\nmid v_1$ and $p\nmid v$, we have $\Phi(f)=0$ and $\Phi(f\star_F  g)=0$. This implies \eqref{eq:alghom0}. 

\textbf{Case 2}: If $p\nmid v_2$ and $p\nmid v$, we have $\Phi(g)=0$ and $\Phi(f\star_F g)=0$. This implies \eqref{eq:alghom0}.

\textbf{Case 3}: If $p\nmid v_1$ and $p\nmid v_2$, but $p|v$, we verify that 
\begin{align*}
\Phi(f \star_F g)=\sum_{A\sqcup B=[1, v], |A|=v_1} \Phi(f(x_{A})g(x_{B}) \fac_F(x_A|x_B; \bold{0}))=0. 
\end{align*}
For any partition $(A, B)\vdash [1, v]$, the condition $p\nmid |A|=v_1$ implies that $b^i(A)\neq b^j(A)$ and $b^i(B)\neq b^j(B)$ for any $0\leq i\neq  j\leq p-1$. Thus, $(A, B)$ is an uneven partition. 

Using the property  $\Phi(f(x_A))=\Phi(f(x_{b(A)}))$, for any $A\subset [1, v]$ and 
$\Phi(\fac_F(x_A|x_{B}; \bold{0}))=\Phi(\fac_F(x_{b(A)}|x_{b(B)}; \bold{0}))$, summing over the distinct pairs $(A, B)$, $(b(A), b(B))$, $\cdots$, $(b^{p-1}(A), b^{p-1}(B))$, we obtain
\begin{align*}
&\Phi\Big(f(x_{A})g(x_{B}) \fac_F(x_A|x_B; \bold{0})+ f(x_{b(A)})g(x_{b(B)}) \fac_F(x_{b(A)}|x_{b(B)}; \bold{0})+\cdots \\
&+
f(x_{b^{p-1}(A)})g(x_{b^{p-1}(B)})
 \fac_F(x_{b^{p-1}(A)}|x_{b^{p-1}(B)}; \bold{0})\Big)\\
=&p \Phi(f(x_{A})g(x_{B}) \fac_F(x_A|x_B))=0, \text{ as $\Char{\tilde{R}}=p$. }
\end{align*} 

\textbf{Case 4}:
If $p\mid v_1$ and $p\mid v_2$ (hence $p\mid v$). By the argument of Case 3 above, it remains to consider the even partition pairs $(A, B)$ with $A=b(A)$. Decomposing $A, B$ as the $\langle b\rangle$-orbits
\[
A=A_0\sqcup b(A_0)\sqcup \cdots \sqcup b^{p-1}(A_0), \,\ B=B_0\sqcup b(B_0)\sqcup \cdots \sqcup b^{p-1}(B_0), 
\]
where $(A_0, B_0)$ is a partition of $[1, \frac{v}{p}]$ with $A_0= [1, \frac{v}{p}]\cap A$ and $B_0= [1, \frac{v}{p}] \cap B$. 
We then have
\begin{align*}
&\Phi(f\star_F g)\\
=&\sum_{A\sqcup B=[1, v], |A|=v_1, A\neq b(A)} \Phi(f(x_{A}) g(x_{B})\fac_F(x_A|x_{B}))
+\sum_{A\sqcup B=[1, v], |A|=v_1, A=b(A)} \Phi\big(f(x_{A}) g(x_{B}) \fac_F(x_A|x_{B})\big)\\
=&0+\sum_{A_0\sqcup B_0=[1, \frac{v}{p}], |A_0|=\frac{v_1}{p}}\Phi(f)(x_{A_0}) \Phi(g)(x_{B_0})
\Phi\big(\prod_{a=0}^{p-1} \prod_{c=0}^{p-1}\fac_F(x_{b^a(A_0)}|
x_{b^{c}(B_0)})\big)
\\
=&\sum_{A_0\sqcup B_0=[1, \frac{v}{p}], |A_0|=\frac{v_1}{p}}\Phi(f)(x_{A_0}) \Phi(g)(x_{B_0})
\big(\fac_F(x_{A_0}|
x_{B_0}; \bold{0})\big)^{p^2}\\
=& \sum_{A_0\sqcup B_0=[1, \frac{v}{p}], |A_0|=\frac{v_1}{p}}\Phi(f)(x_{A_0}) \Phi(g)(x_{B_0})
\fac_{F^{(2)}}(x^{p^2}_{A_0}|
x^{p^2}_{B_0}; \bold{0})\\
=&\Phi(f)\star_F^{(2)}\Phi(g). 
\end{align*}
Here the second equality uses the property \eqref{eq:biproduct} of the shuffle factor. 
This completes the proof. 
\end{proof}

\subsection{Proof of Theorem \ref{prop:grouphomF} in the case \texorpdfstring{$\alpha\neq0$}{alpha nonzero}}
In this subsection, we assume $\alpha\neq 0$ and the parameters $\btau$ are formal variables; the case $\btau=\bold{0}$ follows by specialization. For the power series ring $R_1[\![\btau]\!]
[\![x_{[1, v]}]\!]$, we introduce the localization $R_1[\![\btau]\!]
[\![x_{[1, v]}]\!]_{\loc}$ that inverts elements of the form $ \prod_{i\in I}\prod_{s\in A^i}
\prod_{r\in B^i}(x^i_r-_{F}x^i_s)$ (the denominator of $\fac_{1, F}(x_A|x_B; \btau)$), for any partitions $(A, B)\vdash [1, v]$. Assume $p\mid v$, and recall the localization $\tilde{R}[\![\btau]\!][\![x_{[1, \frac{v}{p}]}]\!]_{\tilde{\loc}}$ from Definition~\ref{shuffle:F_H(1)}. By \eqref{def:f_H}, it inverts all elements of the form $x^i_r-_{F}x^i_s+_F[k]_F\xi$, for $i\in I$, $r\neq s$ and $k\in\{0, \dots, p-1\}$, since these are factors of $f_H(x^i_r-_Fx^i_s)$. Note that by Assumption~\ref{assump:tildeR}, $[k]_F\xi$ is invertible in $\tilde{R}$ if $[k]_F\xi\neq 0$ in $H$. Consequently, for $k\neq0$, these elements are already units in $\tilde{R}[\![\btau]\!][\![x_{[1, \frac{v}{p}]}]\!]$ (their constant terms are invertible), and so is $[k]_F\xi$.

Let $(\SH_{R_1[\![\btau]\!], \loc}, \star_F)$ 
be the localized shuffle algebra, where $
\SH_{R_1[\![\btau]\!], v, \loc}=(R_1[\![\btau]\!]
[\![x_{[1, v]}]\!]_{\loc})^{\mathfrak{S}_v}
$. 
\begin{lemma}\label{lem:invert}
The assignment \eqref{eq:stoxXi} induces the following commutative diagram of commutative rings
\[
\xymatrix{
\SH_{R_1[\![\btau]\!], v} \ar[r]^{\Phi} \ar@{^{(}->}[d]& {\SH}_{\tilde{R}[\![\btau]\!], \frac{v}{p}} \ar@{^{(}->}[d]\\ 
\SH_{R_1[\![\btau]\!], v, \loc} \ar[r]^{\Phi}& {\SH}_{\tilde{R}[\![\btau]\!],\frac{v}{p}, \tilde{\loc}}
}
\]
\end{lemma}
\begin{proof}
The vertical maps are injective, because the inverted elements are non-zero-divisors.
Using the assignment \eqref{eq:stoxXi} and the notation of \S\ref{proofTHM}, an element $x^i_r-_{F}x^i_s$ with $r\neq s$ maps to $[d(r)-d(s)]_F\xi$ if $\bar{r}=\bar{s}$ (in which case $d(r)\neq d(s)$), and to $x^i_{\bar{r}}-_{F}x^i_{\bar{s}}+_F[d(r)-d(s)]_F\xi$ otherwise. Both are invertible in $\tilde{R}[\![\btau]\!][\![x_{[1, \frac{v}{p}]}]\!]_{\tilde{\loc}}$. Therefore, $\Phi$ extends from $\SH_{R_1[\![\btau]\!], \loc}$ to $\SH_{\tilde{R}[\![\btau]\!], \tilde{\loc}}$. 
\end{proof}
In the rest of this section, we prove Theorem \ref{prop:grouphomF} in the case $\alpha\neq0$.

\begin{proof}[Proof of Theorem \ref{prop:grouphomF} for $\alpha\neq0$]
We now verify that $\Phi$ is an algebra homomorphism. Let $v_1, v_2$ be two dimension vectors such that $v=v_1+v_2$. Let $f(x_{[1, v_1]})\in \SH_{R_1[\![\btau]\!], v_1}^H$ and $g(x_{[1, v_2]})\in \SH_{R_1[\![\btau]\!], v_2}^H$, so that $f\star_F g\in \SH_{R_1[\![\btau]\!], v}^H$. 
We show that 
\begin{equation}\label{eq:alghommain}
\Phi(f\star_{F} g)=\Phi(f)\star^{(1)}_{F_H}\Phi(g). 
\end{equation}

\textbf{Case 1}: If $p\nmid v_1$ and $p\nmid v$, we have $\Phi(f)=0$ and $\Phi(f\star_F g)=0$. This implies \eqref{eq:alghommain}. 

\textbf{Case 2}: If $p\nmid v_2$ and $p\nmid v$, we have $\Phi(g)=0$ and $\Phi(f\star_F g)=0$. This implies \eqref{eq:alghommain}.

\textbf{Case 3}: If $p\nmid v_1$ and $p\nmid v_2$, but $p|v$. 
All the partitions $(A, B)\vdash [1, v]$ are uneven, that is, $A\sqcup B=[1, v]$ and  $A\neq bA$, as $|A|=v_1$ is not divisible by $p$. Recall from \S\ref{proofTHM} the decomposition of $[1, v]$ into the $\langle b\rangle$-orbits $S_u$, indexed by $u\in\bigsqcup_{i\in I}[1, \frac{v^i}{p}]$; for $I=\{\pt\}$, this is \eqref{eq:b-orbit}. Write $$A=\bigsqcup_{u}A_u, \text{ and}\,\  B=\bigsqcup_{u} B_{u}, $$ where $A_u:=A\cap S_u$ and $B_u:=B\cap S_u$. 
So we have $A_u\sqcup B_u=S_u$ for each $u$. In the picture \eqref{eq:picb0}, $A_u$ and $B_u$ are subsets of the $u$-th column. Below, $u$ and $u'$ run over $\bigsqcup_{i\in I}[1, \frac{v^i}{p}]$, and the vertex labels of the variables are suppressed.

We claim that the two elements $\fac_F(x_A|x_B; \btau)$ and $\fac_F(x_{b(A)}|x_{b(B)}; \btau)$ in $R_1[\![\btau]\!]
[\![x_{[1, v]}]\!]_{\loc}$ have the same image in $\tilde{R}[\![\btau]\!]
[\![x_{[1, \frac{v}{p}]}]\!]_{\tilde{\loc}}$ under $\Phi$. We now show the claim. By property \eqref{eq:biproduct}, we have
\begin{align*}
&\fac_{F}(x_A\mid x_{B}; \btau)=\prod_{u, u'}
\fac_{F}(x_{A_u}\mid x_{B_{u'}}; \btau). 
\end{align*}
Under the map $\Phi$, the element $x_{s}$ in $x_{A_u}$ is mapped to $x_{\bar{s}}+_{F}[d(s)]_{F}\xi$, where $d(s)\in \bbZ$ is the ``distance'' between $s$ and $\bar{s}$, which is determined by $b^{d(s)}(x_{\bar{s}})=x_{s}$. Similarly, $x_{r}$ in $x_{B_{u'}}$ is mapped to $x_{\bar{r}}+_{F}[d(r)]_{F}\xi$. 
The image of $\fac_{F}(x_A\mid x_{B})$ under $\Phi$ is given by
\begin{align}
&\Phi(\prod_{u, u'}
\fac_{F}(x_{A_u}\mid x_{B_{u'}}; \btau))
=\prod_{u, u'} \Phi(\prod_{x_s\in x_{A_u}, x_r\in x_{B_{u'}}}
\fac_{F}(x_s \mid x_r; \btau) )\notag\\
=&\prod_{u, u'} \prod_{x_s\in x_{A_u}, x_r\in x_{B_{u'}}}
\fac_{F}(x_{\bar{s}}+_{F}[d(s)]_F\xi \mid x_{\bar{r}}+_{F}[d(r)]_F\xi; \btau) \notag \\
=&\prod_{u, u'} \prod_{x_s\in x_{A_u}, x_r\in x_{B_{u'}}}
\fac_{F}(x_{\bar{s}}+_{F}[d(s)-d(r)]_F\xi \mid x_{\bar{r}}; \btau).\label{Phifac1}
\end{align}

We now compute the image of $\fac_{F}(x_{b(A)}\mid x_{b(B)}; \btau)$ under $\Phi$. Clearly $(bA, bB)$ is a partition of $[1, v]$ with $|bA|=v_1$. The set $bA$ has the following decomposition 
$ bA=\bigsqcup_{u} b(A_u)$. 
Under the map $\Phi$, for elements $x_{s}$ in  $x_{A_u}$, $b(x_{s})$ is mapped to 
$\{x_{\bar{s}}+_{F}[d(s)+1]_{F}\xi\}$. Similarly, for elements $x_{r}$ in  $x_{B_{u'}}$, $b(x_{r})$ is also mapped to 
$\{x_{\bar{r}}+_{F}[d(r)+1]_{F}\xi\}$.
We have 
\begin{align}
&\Phi (\fac_{F}(x_{b(A)}\mid x_{b(B)}; \btau))
=\prod_{u, u'} \Phi(
\fac_{F}(x_{b(A_u)}\mid x_{b(B_{u'})}; \btau)) \notag\\
=&\prod_{u, u'} \prod_{x_s\in x_{A_u}, x_r\in x_{B_{u'}}}
\fac_{F}(x_{\bar{s}}+_{F}[d(s)+1]_F\xi \mid x_{\bar{r}}+_{F}[d(r)+1]_F\xi; \btau) \notag\\
=&\prod_{u, u'} \prod_{x_s\in x_{A_u}, x_r\in x_{B_{u'}}}
\fac_{F}(x_{\bar{s}}+_{F}[d(s)-d(r)]_F\xi \mid x_{\bar{r}}; \btau).\label{Phifac2}
\end{align}
Comparing \eqref{Phifac1} and \eqref{Phifac2}, we have \begin{equation}\label{eq:facequal}\Phi (\fac_{F}(x_{A}\mid x_{B}; \btau))=\Phi (\fac_{F}(x_{b(A)}\mid x_{b(B)}; \btau)).
\end{equation}
This shows the claim.



For any element $h(x_{[1, v]})$ in $R_1[\![\btau]\!]
[\![x_{[1, v]}]\!]^{H}$, we have that $h(x_{[1, v]})$ is invariant under the action of $H$. That is, 
\begin{equation}\label{eq:invh}
h(x_{[1, v]})=\xi\cdot h( x_{[1, v]}). 
\end{equation} 

We claim that 
\begin{equation}\label{eq:claimh}
\Phi(h(x_{[1, v]}))=\Phi(h(b(x_{[1, v]}))). 
\end{equation}
We now verify the claim. We have 
\begin{align}
\xi\cdot\Phi(h(x_{[1, v]}))=\Phi(h( x_s+_{F}\xi))=
h(( x_{\bar{s}}+_{F} [d(s)]_{F}\xi)+_{F}\xi)
= h( x_{\bar{s}}+_{F} [d(s)+1]_{F}\xi), \label{eq:phih1}
\end{align}
where $\bar{s}\in [1, \frac{v^i}{p}]$, and $d(s)$ is the distance from $s$ to $\bar{s}$. 

We also have
\begin{align}
\Phi(h(b\cdot x_{[1, v]}))=\Phi(h(b\cdot( x_s)))=
 h( x_{\bar{s}}+_{F} [d(s)+1]_{F}\xi). \label{eq:phih2}
\end{align}
The formulas \eqref{eq:phih1} and \eqref{eq:phih2} show that $\Phi(h(x_{[1, v]}+_{F}\xi))=\Phi(h(b\cdot x_{[1, v]}))$. Using the property of $h$ that $\Phi(h(x_{[1, v]}+_{F}\xi))=\Phi(h(x_{[1, v]}))$, we deduce the equality \eqref{eq:claimh}. This implies the claim.

Now choose $h(x_{[1, v]})$ to be  $f(x_A) \cdot g(x_{B})$, where $f(x_A)\in R_1[\![\btau]\!]
[\![x_{A}]\!]^{H \times \fS_{|A|}}$, and $g(x_B)\in R_1[\![\btau]\!]
[\![x_{B}]\!]^{H\times \fS_{|B|}}$. Clearly, $f(x_A) \cdot g(x_{B})$ satisfies the property \eqref{eq:invh}. By \eqref{eq:claimh}, we have
\begin{equation}\label{eq:Phiqual}
\Phi(f(x_A) g(x_{B}))
= 
\Phi(f(x_{b(A)}) g(x_{b(B)}) ). 
\end{equation}
Now for any elements $f(x_{[1, v_1]}), g(x_{[1, v_2]})$ of $(\SH_{R_1[\![\btau]\!]}^H, \star_{F})$, $f$ and $g$ are invariant under the $H$-action. 
By definition, we have
\begin{align*}
\Phi(f\star_F g)=&\sum_{A\sqcup B=[1, v], |A|=v_1, A\neq b(A)} \Phi(f(x_{A}) g(x_{B})\fac_{F}(x_A|x_{B}; \btau))
\end{align*}
Summing over the distinct pairs $(A, B)$, $(b(A), b(B))$, $\cdots$, $(b^{p-1}(A), b^{p-1}(B))$, by \eqref{eq:facequal} and \eqref{eq:Phiqual} we obtain
\begin{align*}
&\Phi\Big(f(x_{A})g(x_{B}) \fac_F(x_A|x_B; \btau)+ f(x_{b(A)})g(x_{b(B)}) \fac_F(x_{b(A)}|x_{b(B)}; \btau)+\cdots \\
&+
f(x_{b^{p-1}(A)})g(x_{b^{p-1}(B)})
 \fac_F(x_{b^{p-1}(A)}|x_{b^{p-1}(B)}; \btau)\Big)\\
=&p \Phi(f(x_{A})g(x_{B}) \fac_F(x_A|x_B; \btau))=0, \text{ as $\Char{\tilde{R}}=p$. }
\end{align*} 
This shows $\Phi(f\star_F g)=0=\Phi(f)\star^{(1)}_{F_H}\Phi(g)$, for any $f, g$ in $(\SH_{R_1[\![\btau]\!]}^H, \star_{F})$. 

\textbf{Case 4}: If $p\mid v_1$ and $p\mid v_2$ (hence $p \mid v$), then by the argument of Case 3 we only need to consider the even partitions $(A, B)\vdash [1, v]$ with $A=b(A)$ and $B=b(B)$. Decomposing $A, B$ as the $\langle b\rangle$-orbits
\[
A=A_0\sqcup b(A_0)\sqcup \cdots \sqcup b^{p-1}(A_0), \,\ B=B_0\sqcup b(B_0)\sqcup \cdots \sqcup b^{p-1}(B_0), 
\]
where $(A_0, B_0)\vdash [1, \frac{v}{p}]$ are defined by $A_0= [1, \frac{v}{p}]\cap A$ and $B_0= [1, \frac{v}{p}] \cap B$.

Using the computation in \textbf{Case 3} and the property \eqref{eq:biproduct}, we have
\begin{align*}
&\Phi(f\star_F g)\\
=&\sum_{A\sqcup B=[1, v], |A|=v_1, A\neq b(A)} \Phi(f(x_{A}) g(x_{B})\fac_{F}(x_A|x_{B};\btau))
+\sum_{A\sqcup B=[1, v], |A|=v_1, A=b(A)} \Phi(f(x_{A}) g(x_{B}) \fac_{F}(x_A|x_{B}; \btau))\\
=&0+\sum_{A_0\sqcup B_0=[1, \frac{v}{p}], |A_0|=\frac{v_1}{p}}\Phi(f(x_{A})) \Phi(g(x_{B}))
\Phi(\prod_{a=0}^{p-1} \prod_{c=0}^{p-1}\fac_{F}(x_{b^a(A_0)}|
x_{b^{c}(B_0)}; \btau))
\\
=&\sum_{A_0\sqcup B_0=[1, \frac{v}{p}], |A_0|=\frac{v_1}{p}}\Phi(f)(x_{A_0}) \Phi(g)(x_{B_0})
\Big(\fac_{F_H}(f_{H}(x_{A_0}) \mid 
f_{H}(x_{B_0}); f_{H}(\btau))\Big)^p\\
=&\Phi(f)(x_{[1, \frac{v_1}{p}]})\star^{(1)}_{F_H} \Phi(g)(x_{[1, \frac{v_2}{p}]}). 
\end{align*}
Here the third equality follows from the computations below
\begin{align*}
&\Phi(\prod_{a=0}^{p-1} \prod_{c=0}^{p-1}\fac_{F}(x_{b^a(A_0)}|
x_{b^{c}(B_0)}; \btau))\\
=&\prod_{a=0}^{p-1} \prod_{c=0}^{p-1}\fac_{F}(x_{A_0}+_{F}[a]_F\xi\mid 
x_{B_0}+_{F}[c]_F\xi; \btau)&&\text{(by definition of $\Phi$)}\\
=& \prod_{a=0}^{p-1} \prod_{c=0}^{p-1}\fac_{F}(x_{A_0}+_{F}[a-c]_F\xi\mid 
x_{B_0}; \btau)&&\text{(by definition of $\fac_F(x_A|x_B; \btau)$)}\\
=&\Big(\prod_{k=0}^{p-1}\fac_{F}(x_{A_0}+_{F}[k]_F\xi\mid 
x_{B_0}; \btau)\Big)^p &&\text{(by relabeling $k=a-c$ and $[p]_F\xi=0$)}\\
=&\Big(f_{H}(\fac_{F}(x_{A_0}\mid 
x_{B_0}; \btau))\Big)^p &&\text{(by definition of $f_{H}$, applied to each factor)}\\
=& \Big(\fac_{F_H}(f_{H}(x_{A_0}) \mid 
f_{H}(x_{B_0}); f_{H}(\btau))\Big)^p &&\text{(by formula \eqref{eq:ig})}
\end{align*}
In the step using the definition of $f_H$, the map $f_H$ is applied to each linear factor of $\fac_F$. All the identities above hold in $\tilde{R}[\![\btau]\!][\![x_{[1, \frac{v}{p}]}]\!]_{\tilde{\loc}}$, by Lemma~\ref{lem:invert}.
This completes the proof. 
\end{proof}
To illustrate the computations in Case 4, we have the following example. 
\begin{example}
The setup is as in Example \ref{ex:p=3}. Let $Q$ be the $A_1$-quiver and let $p=3$. 
For any elements $f(x_1, x_2, x_3)$ and $g(x_1, x_2, x_3)$ in $\SH_{R_1[\![\btau]\!], 3}^H$, we have
\begin{equation}\label{eq:f*gp=3}
f\star_F g=\sum_{A\sqcup B=[1, 6], |A|=3} \Big(f(x_{A})g(x_{B})\prod_{i\in A}
\prod_{j\in B}\frac{x_i-_{F}x_j+_F\tau}{x_j-_{F}x_i}\Big)
\end{equation}
Note that there are ${6\choose 3}=20$ summands in the above, corresponding to the $20$ partitions $(A, B)$ of $[1, 6]$ such that $|A|=|B|=3$. 

Among them, we have two even partitions fixed by the action of $b$ given by 
\[
(A, B)=(\{1, 3, 5\}, \{2, 4, 6\}) \,\ \text{or} \,\ (A, B)=(\{2, 4, 6\}, \{1, 3, 5\}).  
\]
All other $18$ partitions are uneven. Under the map $\Phi$, the sum of the $18$ summands in \eqref{eq:f*gp=3} corresponding to the uneven partitions goes to zero: they form $6$ orbits of size $3$ under $\langle b\rangle$, the summands in each orbit have the same image, and $\Char{\tilde{R}}=3$. 
Recall that, for the restriction of $\Phi$ to $\SH_{R_1[\![\btau]\!], 6}$, we have
\[x_1\mapsto x_1, x_3\mapsto x_1+_{F}\xi, x_5\mapsto x_1+_{F}[2]_F\xi,
x_2\mapsto x_2, x_4\mapsto x_2+_{F}\xi, x_6\mapsto x_2+_{F}[2]_F\xi.
\]
As a consequence, 
when $(A, B)=(\{1, 3, 5\}, \{2, 4, 6\})$, we have
$\Phi(f(x_1, x_3, x_5) g(x_2, x_4, x_6))= f(x_1, x_1+_F\xi, x_1+_{F}[2]_F\xi) g(x_2, x_2+_F\xi, x_2+_{F}[2]_F\xi) $, and
\begin{align*}
&\Phi\Big ( \prod_{i\in A}
\prod_{j\in B}\frac{x_i-_{F}x_j+_F\tau}{x_j-_{F}x_i}\Big)\\
=& \Phi 
\Bigg( \frac{x_1-_{F}x_2+_F\tau}{x_2-_{F}x_1}
\frac{x_1-_{F}x_4+_F\tau}{x_4-_{F}x_1}\frac{x_1-_{F}x_6+_F\tau}{x_6-_{F}x_1}\\
&\phantom{\Phi 
\Bigg(}\frac{x_3-_{F}x_2+_F\tau}{x_2-_{F}x_3}
\frac{x_3-_{F}x_4+_F\tau}{x_4-_{F}x_3}\frac{x_3-_{F}x_6+_F\tau}{x_6-_{F}x_3}\\
&\phantom{\Phi 
\Bigg(}\frac{x_5-_{F}x_2+_F\tau}{x_2-_{F}x_5}
\frac{x_5-_{F}x_4+_F\tau}{x_4-_{F}x_5}\frac{x_5-_{F}x_6+_F\tau}{x_6-_{F}x_5}\Bigg)\\
=&  \frac{x_1-_{F}x_2+_F\tau}{x_2-_{F}x_1}
\frac{x_1-_{F}x_2-_{F}\xi+_F\tau}{x_2+_{F}\xi-_{F}x_1}\frac{x_1-_{F}x_2-_{F}[2]_F\xi+_F\tau}{x_2+_{F}[2]_F\xi-_{F}x_1}\\
&\frac{x_1+_{F}\xi-_{F}x_2+_F\tau}{x_2-_{F}x_1-_{F}\xi}
\frac{x_1-_{F}x_2+_F\tau}{x_2-_{F}x_1}\frac{x_1-_{F}x_2-_{F}\xi+_F\tau}{x_2-_{F}x_1+_{F}\xi}\\
&\frac{x_1-_{F}x_2+_F[2]_F\xi+_F\tau}{x_2-_{F}x_1-_F[2]_F\xi}
\frac{x_1-_{F}x_2+_{F}\xi+_F\tau}{x_2-_{F}x_1-_{F}\xi}\frac{x_1-_{F}x_2+_F\tau}{x_2-_{F}x_1} \\
=&\left(\frac{x_1-_{F}x_2+_F\tau}{x_2-_{F}x_1}
\frac{x_1-_{F}x_2-_{F}\xi+_F\tau}{x_2+_{F}\xi-_{F}x_1}\frac{x_1-_{F}x_2-_{F}[2]_F\xi+_F\tau}{x_2+_{F}[2]_F\xi-_{F}x_1}\right)^3\\
=&\left(\frac{f_H(x_1)-_{F_H} f_H(x_2)+_{F_H}f_H(\tau)}{f_H(x_2)-_{F_H} f_H(x_1)}\right)^3
\end{align*}
Similarly, when $(A, B)=(\{2, 4, 6\}, \{1, 3, 5\})$, we have
\begin{align*}
&\Phi\Bigg(f(x_2, x_4, x_6) g(x_1, x_3, x_5)\prod_{i\in A}
\prod_{j\in B}\frac{x_i-_{F}x_j+_F\tau}{x_j-_{F}x_i}\Bigg)\\
=& f(x_2, x_2+_F\xi, x_2+_{F}[2]_F\xi) g(x_1, x_1+_F\xi, x_1+_{F}[2]_F\xi)
\left(\frac{f_H(x_2)-_{F_H} f_H(x_1)+_{F_H}f_H(\tau)}{f_H(x_1)-_{F_H} f_H(x_2)}\right)^3. 
\end{align*}
This shows directly that 
\begin{align*}
&\Phi(f(x_1, x_2, x_3)\star_F g(x_1, x_2, x_3))\\
=&f(x_1, x_1+_F\xi, x_1+_{F}[2]_F\xi) g(x_2, x_2+_F\xi, x_2+_{F}[2]_F\xi)
\left(\frac{f_H(x_1)-_{F_H} f_H(x_2)+_{F_H}f_H(\tau)}{f_H(x_2)-_{F_H} f_H(x_1)}\right)^3 \\& 
+
f(x_2, x_2+_F\xi, x_2+_{F}[2]_F\xi) g(x_1, x_1+_F\xi, x_1+_{F}[2]_F\xi)
\left(\frac{f_H(x_2)-_{F_H} f_H(x_1)+_{F_H}f_H(\tau)}{f_H(x_1)-_{F_H} f_H(x_2)}\right)^3\\ 
=&\Phi(f(x_1, x_2, x_3)) \star_{F_H}^{(1)}
\Phi(g(x_1, x_2, x_3))
\end{align*} in this example.
\end{example}

\begin{remark}\label{rmk:otherkernels}
The proof above uses only two properties of the shuffle factor $\fac_F$: it satisfies \eqref{eq:biproduct}, and it is a product, over the pairs $(s, r)\in A\times B$, of factors which depend only on the colours of $s$ and $r$ and on the difference $x_s-_Fx_r$. The second property gives \eqref{eq:facequal}, and so the cancellation in Case 3. So the same proof applies to the following shuffle algebras. For $i, j\in I$, let $\zeta_{ij}(z)=z^{-m_{ij}}a_{ij}(z)$, with $a_{ij}\in R_1[\![\btau]\!][\![z]\!]$, $m_{ij}\in\bbN$, and $m_{ij}=0$ if $i\neq j$. Let $\star_\zeta$ be defined by \eqref{mul:starF}, with the factor
\[
\fac_\zeta(x_A|x_B):=\prod_{i, j\in I}\prod_{s\in A^i}\prod_{r\in B^j}\zeta_{ij}(x^i_s-_Fx^j_r)
\]
in place of $\fac_F(x_A|x_B; \btau)$. Then, by the argument of Lemma~\ref{lem:invert} and of the proof above, for $f\in\SH^H_{R_1[\![\btau]\!], v_1}$ and $g\in\SH^H_{R_1[\![\btau]\!], v_2}$ we have $\Phi(f\star_\zeta g)=\Phi(f)\star_{\zeta'}\Phi(g)$ in $\tilde{R}[\![\btau]\!][\![x_{[1, \frac{v}{p}]}]\!]_{\tilde{\loc}}$, where
\[
\zeta'_{ij}(z):=\Big(\prod_{k\in\bbZ/p}\zeta_{ij}(z+_F[k]_F\xi)\Big)^p.
\]
Let $\ell(z)=[\epsilon]_F(z)+_Ft$, with $\epsilon\in\{\pm1\}$ and $t$ in the maximal ideal of $R_1[\![\btau]\!]$. Then $\prod_{k\in\bbZ/p}\ell(z+_F[k]_F\xi)=f_H\big(\ell(z)\big)=[\epsilon]_{F_H}(f_H(z))+_{F_H}f_H(t)$, by \eqref{eq:ig}. Hence, if each $\zeta_{ij}$ is a product of integral powers of such factors, then $\zeta'_{ij}$ is the product of the same powers of the factors $[\epsilon]_{F_H^{(1)}}(f_H(z)^p)+_{F_H^{(1)}}f_H(t)^p$. That is, linear factors remain linear in the coordinate $f_H(x)^p$, with $t\mapsto f_H(t)^p$. This is the case for the shuffle algebras of \cite{YZ14}, which give Theorem~\ref{prop:grouphomF}, and for the shuffle formula of the cohomological Hall algebra of a quiver without potential \cite{KS}, together with its analogue in which the additive formal group law is replaced by $F$.
\end{remark}

\section{Examples from Morava \texorpdfstring{$E$}{E}-theories}\label{sec:Morava}
In this section, we give examples of rings $R, \tilde{R}, \tilde{R}_d$ that come from the Morava $E$-theories. 

\subsection{Universal isogeny of Morava $E$-theory}\label{subsec:MoravaR1}
There are many versions of the Morava $E$-theory. We focus on the integral version of Hopkins and Miller, denoted by $E_n^*$, $n\in \N$. 
Interested readers are referred to \cite{HKR,Rez98} for details. The Morava theory $E_n^*$ is associated to the universal deformation of a height $n$ formal group law over a perfect field $k$ of characteristic $p$. Denote by $W(k)$ the ring of Witt vectors of $k$. Then, \[E^0_n=W(k)[\![u_1,\dots,u_{n-1}]\!].\] Take $R$ from Theorem~\ref{prop:grouphomF} to be this coefficient ring $E^0_n$, and $F$ to be the corresponding formal group law, which is determined by the formula
\[
c_1^{E_n}(\calL\otimes \calM)=F(c_1^{E_n}(\calL), c_1^{E_n}(\calM)), 
\] for any two line bundles $\calL, \calM$. 
  
The notation is as in Example~\ref{ex:shufflealgebras}. Recall that $E^0_n(B\bbZ/p)\cong R[\![\xi]\!]/([p]_F(\xi))$,  and that the map $R\to E^0_n(B\bbZ/p)$ has the universal property \cite[Proposition~5.12]{HKR} that, over $E^0_n(B\bbZ/p)$, there is a universal group homomorphism \begin{equation}\label{uniphi}
\phi_{\mathrm{uni}}:\bbZ/p\cong (\bbZ/p)^*\to {}_{p}F(E^0_n(B\bbZ/p)), \end{equation}
where $(\bbZ/p)^*=\Hom(\bbZ/p, S^1)$ is the character group of $\bbZ/p$.
The map $\phi_{\mathrm{uni}}$ can be described as follows.
For any $\chi\in (\bbZ/p)^*$, we have the map on the classifying spaces $B\bbZ/p \to BS^1=\bbC\PP^{\infty}$.
It induces a map $\chi^*: E^0_n(\bbC\PP^{\infty})\to E^0_n( B\bbZ/p)$. As $E_n$ is complex oriented and even periodic, there exists a class $x\in  E^0_n(\bbC\PP^{\infty})$ which gives rise to an isomorphism $E_n(\bbC\PP^{\infty})=E^0_n[\![x]\!]$.
Let $c_1(\chi):=\chi^*(x)\in E^0_n(B\bbZ/p)$
be the first Chern class of $\chi$. Then, $\phi_{\mathrm{uni}}(\chi)\in {}_{p}F(E^0_n(B\bbZ/p))$ is the map \[R[\![x]\!]/[p]_F(x)\to E^0_n(B\bbZ/p)\] sending $x$ to $c_1(\chi).$ More explicitly, $1\in \bbZ/p\cong (\bbZ/p)^*$ goes to the element $\phi_{\mathrm{uni}}(1)=(x\mapsto \xi)\in {}_{p}F(E^0_n(B\bbZ/p))$.

Let $\langle p\rangle_F(x):=[p]_F(x)/x\in R[\![x]\!]$, so that $[p]_F(\xi)=\xi\cdot \langle p\rangle_F(\xi)$. As in \eqref{eq:R1univ}, we define
\begin{equation}\label{eq:R1Morava}
R_1:=R[\![\xi]\!]/(\langle p\rangle_F(\xi))=E^0_n(B\bbZ/p)/(\langle p\rangle_F(\xi)),
\end{equation}
and we take $\alpha$ from Theorem~\ref{prop:grouphomF} to be the composition of $\phi_{\mathrm{uni}}$ with the quotient map $E^0_n(B\bbZ/p)\to R_1$, so that $\alpha(1)=\xi$.
\begin{lemma}\label{lem:R1regular}
The ring $R_1$ in \eqref{eq:R1Morava} is a complete regular local ring of dimension $n$, and it is free of rank $p^n-1$ as an $R$-module. In particular, $R_1$ is a Noetherian integral domain. Moreover, $\xi$ lies in the maximal ideal of $R_1$, and $\xi\neq0$ in $R_1$; hence $\alpha$ is injective.
\end{lemma}
\begin{proof}
The ring $R[\![\xi]\!]=W(k)[\![u_1,\dots,u_{n-1}, \xi]\!]$ is a complete regular local ring of dimension $n+1$, with maximal ideal $\fm=(p, u_1, \dots, u_{n-1}, \xi)$. Since $[p]_F(\xi)\in p\xi+\xi^2R[\![\xi]\!]$, we have $\langle p\rangle_F(\xi)\in p+\xi R[\![\xi]\!]$. Thus $\langle p\rangle_F(\xi)$ lies in $\fm$, but not in $\fm^2$, and the quotient $R_1$ is a complete regular local ring of dimension $n$. As $F$ has height $n$ modulo $(p, u_1, \dots, u_{n-1})$, the series $[p]_F(\xi)$ is congruent to a unit multiple of $\xi^{p^n}$ modulo $(p, u_1, \dots, u_{n-1}, \xi^{p^n+1})$. By the Weierstrass preparation theorem, $\langle p\rangle_F(\xi)$ is therefore a unit times a monic polynomial in $\xi$ of degree $p^n-1$ over $R$, so that $R_1$ is free of rank $p^n-1$ over $R$. Finally, suppose that $\xi=0$ in $R_1$, that is, $\xi=\langle p\rangle_F(\xi)g(\xi)$ for some $g\in R[\![\xi]\!]$. Setting $\xi=0$ gives $p\, g(0)=0$, hence $g(0)=0$ and $g=\xi g_1$ for some $g_1\in R[\![\xi]\!]$. Then $1=\langle p\rangle_F(\xi)g_1(\xi)$, which is impossible, as $\langle p\rangle_F(\xi)\in\fm$.
\end{proof}
By Lemma~\ref{lem:R1regular}, Lubin's theorem (\cite[Theorem~1.4]{Lub67}; see \S\ref{subsec:Lubin}) yields a formal group law $F_H(u,v)\in R_1[\![u,v]\!]$ such that the formal series $f_H$ \eqref{def:f_H} is a homomorphism of formal group laws $f_H:F\to F_H$ over $R_1$.
 \subsection{Transchromatic map}
 \label{subse:st}
Following \cite{St}, fix an integer $t$ such that $0\leq t <n$. 
Let $L_{K(t)}(E_n)$ be the localization of $E_n$ with respect to Morava $K(t)$-theory. The coefficient ring is given by \cite[Theorem~1.5.4]{Ho}
\[
L_t:=L_{K(t)}E^0_n \cong W(k)[\![u_1,\dots,u_{n-1}]\!][u^{-1}_t ]^\wedge_{(p, u_1,...,u_{t-1})} . 
\] In other words, the ring $L_t$ is obtained from $E_n^0$ by inverting the element $u_{t}$ and then completing with respect to the ideal $(p, u_1, \cdots, u_{t-1})$. 
Let $\Lambda_k:=(\Z/p^k)^{n-t}$ and let $C'_t:=\colim_k L_t\otimes_{E_n^0}E^0_n(B\Lambda_k)$. 
By \cite[\S 2.8]{St}, there is a canonical map for each $k\in \Z_{>0}$, 
\[
E_n^0(B\Lambda_k) \to L_t\otimes_{E_n^0} E_n^0(B\Lambda_k)\to C_t,  
\]
where $C_t$ is obtained from $C_t'$ by the following localization. We refer interested readers to \cite[Proposition~2.17]{St} for the universal properties of the map $L_t\to C_t$.
Consider the short exact sequence $0\to \mathbb{G}_0\to \mathbb{G}\to \mathbb{G}_{et}\to 0$, where $\mathbb{G}$ is the $p$-divisible group of $E_n$ base changed to $L_t$, $\mathbb{G}_0$ is the formal group associated to $L_{K(t)}E_n$ and $\mathbb{G}_{et}$ is an ind-\'etale $p$-divisible group. By \cite[Prop. 2.5]{St}, there is an isomorphism of rings $\calO_{\mathbb{G}_{et}[p^k]}\cong L_t [y]/(j_k (y))$, where $j_k (y)$ is a
monic polynomial of degree $p^{k(n-t)}$.

Let $A$ be an $L_t$-algebra, and let $\phi: \Lambda_k^{*}\to A\otimes \mathbb{G}_{et}[p^k]$ be a homomorphism. For any $\alpha\in \Lambda_k^*$, the map on global sections induced by $\phi(\alpha)$ is
\[
\phi(\alpha)^*: A\otimes_{L_t} L_t[y]/(j_k(y))\to A. 
\]
We have a function $\phi_y: \Lambda_k^{*}\to A$, defined by $\phi_y(\alpha):=\phi(\alpha)^*(y)$. 

By \cite[Lemma 2.11]{St}, there is an isomorphism
\[
\Hom_{L_t}(L_t\otimes_{E_n^0} E_n^0(B\Lambda_k), A)\cong 
\Hom(\Lambda_k^*, A\otimes \mathbb{G}[p^k]). 
\]
Taking $A$ to be $L_t\otimes_{E_n^0} E_n^0(B\Lambda_k)$, there is a canonical map
\[
\phi_{\text{can}}: \Lambda_k^*\to L_t\otimes_{E_n^0} E_n^0(B\Lambda_k) \otimes \mathbb{G}[p^k]
\to L_t\otimes_{E_n^0} E_n^0(B\Lambda_k)\otimes \mathbb{G}_{et}[p^k]
\] corresponding to the identity map on $L_t\otimes_{E_n^0} E_n^0(B\Lambda_k)$. 

 Let $S_k$ be the multiplicative subset of $L_t\otimes_{E_n^0} E_n^0(B\Lambda_k)$ generated by $\phi_{\text{can}, y}(\alpha)$, $0\neq\alpha\in\Lambda_k^*$. 
 Define
\begin{equation}\label{eq:RingC}
C^k_t := S_k^{-1} \bigl(L_t \otimes_{E^0_n} E^0_n(B\Lambda_k)\bigr). 
\end{equation}

Now let $k=1$ and $d=n-t$. We have
\[
E_n^0(B(\Z/p\Z)^{d}) \cong R[\![\xi_1, \cdots, \xi_d]\!]/([p]_F(\xi_1), \cdots, [p]_F(\xi_d)).
\]
Similarly to \eqref{uniphi}, the map $R\to E_n^0(B(\Z/p\Z)^{d})$ carries the universal group homomorphism
\[\alpha^{\mathrm{uni}}: (\bbZ/p)^d \cong ((\bbZ/p)^d)^*\to {}_{p}F(E_n^0(B(\Z/p\Z)^{d})),\]
which sends the $j$-th standard generator $b_j$ to $\xi_j$. 
For the formal group law $F_H$, as in the case $d=1$, we pass to the quotient of $E_n^0(B(\Z/p\Z)^{d})$ which classifies level structures in the sense of Drinfeld \cite[\S4]{Dri74} (see also \cite[\S7]{Str97}).
\begin{definition}\label{def:Rd}
Let ${P_d}(x)$ be the monic polynomial $\prod_{a\in(\Z/p)^d}(x-\alpha^{\mathrm{uni}}(a))$. Define $J_d\subseteq E_n^0(B(\Z/p\Z)^{d})$ to be the smallest ideal such that
\[
{P_d}(x)\mid {[p]_F}(x)
\qquad\text{in }(E_n^0(B(\Z/p\Z)^{d})/J_d)[\![x]\!]. 
\] Equivalently, $J_d$ is the smallest ideal of $E_n^0(B(\Z/p\Z)^{d})$ for which there exists a power series $Q(x)\in(E_n^0(B(\Z/p\Z)^{d})/J_d)[\![x]\!]$ satisfying
$
{[p]_F}(x)={P_d}(x)Q(x)
$. 
We define
\[
R_d:=E_n^0(B(\Z/p\Z)^{d})/J_d.
\]
Let $\alpha: (\bbZ/p)^d\to {}_pF(R_d)$ be the composition of $\alpha^{\mathrm{uni}}$ with the quotient map, and let $H$ be the image of $\alpha$.
\end{definition}
\begin{remark}
For $d=1$, the ring $R_1$ is the ring \eqref{eq:R1Morava}. In general, set $R_0:=R$ and $H_0:=0$, and for $d\geq1$ let $H_{d-1}\subset {}_pF(R_{d-1})$ be the image of the level structure over $R_{d-1}$. Then
\[
R_d\cong R_{d-1}[\![\xi_d]\!]/(g_d(\xi_d)), \qquad\text{where}\quad g_d(x):=[p]_F(x)/f_{H_{d-1}}(x)\in R_{d-1}[\![x]\!].
\]
Similarly to Lemma \ref{lem:R1regular}, the ring $R_d$ is a complete regular local ring of dimension $n$, and it is finite and flat over $R$. In particular, $R_d$ is a Noetherian integral domain. Moreover, $\alpha$ is injective, so that $H\cong(\bbZ/p)^d$.
\end{remark}
We have ring homomorphisms $E^0_n(B(\bbZ/p)^d)\to L_t\otimes_{E^0_n}E^0_n(B\Lambda_1)\to C^1_t$, under which every non-zero element of $H$ becomes invertible. By Lemma~\ref{lem:iterLubin}, there is a formal group law $F_H$ over $R_d$ such that $f_H: F\to F_H$ is a homomorphism. Along $R_d\to C_t^1$, the data $f_H:F\to F_H$ over $R_d$ extend to $C_t^1$; the extension is also denoted by $f_H:F\to F_H$.

\begin{remark}\label{rem:tilR0}
It follows from \cite[Proposition~2.17]{St} that under the assumption that $t>0$, the quotient ring $C_t^1/(p)$ is non-zero.  Indeed, $p\in I_t=(p, u_1, \ldots, u_{t-1})$, $L_t/I_t\neq 0$ if $t>0$, and it is asserted in {\it loc. cit.} that the map $L_t/I_t\to C_t/I_t$ is faithfully flat; hence $C_t/I_t\neq 0$, and consequently $C_t/(p)\neq 0$. The canonical map $L_t\otimes_{E_n^0}E_n^0(B\Lambda_1)\to C_t$ above extends to $C^1_t$, as $C_t$ is obtained from $C'_t$ by inverting the elements of the sets $S_k$; so the ring $C^1_t/(p)$ is non-zero as well. 

Notice that in contrast, if $t=0$, then it follows from \cite[Proposition 6.2 and Lemma 6.3]{HKR} that $p^{-1}$ exists in $C_t$. 
\end{remark}

Theorem \ref{thm2} implies the following. 
\begin{corollary}\label{cor:MoravaPhi}
Let $C_{t}^1/(p)$ be the quotient ring of $C_t^1$ by the ideal generated by $p$. Assume $0< d< n$. Then the homomorphism 
\[
\Phi^{[d]}: (\SH_{R_d[\![\btau]\!]}^H, \star_{F})\to (\SH_{C_{n-d}^1/(p)[\![\btau]\!], \tilde{\loc}}, \star^{(d)}_{F_H})
\] defined via \eqref{Phik} is an algebra homomorphism, where the target is the localized shuffle algebra of Definition~\ref{def:stard}.   
\end{corollary}

\subsection{Specialization at roots of unity}\label{subsec:rootsof1}
In this subsection, we specialize the parameter $\btau$ at a root of unity.
\subsubsection{}Let $R$ be the commutative base ring, and let $R_1, \tilde{R}$ be defined as in \S\ref{subsec:Lubin} and \S\ref{subsec:tildeR}.
Recall that the algebra homomorphism $\Phi$ in Theorem \ref{prop:grouphomF}, restricted to $R_1[\![\btau]\!]$, is given by \begin{align*}
\Phi|_{R_1[\![\btau]\!]}: & R_1[\![\btau]\!]\to \tilde{R}[\![\btau]\!]\cong \tilde{R}[\![\tilde{\bold{s}}]\!], \btau\mapsto \btau \mapsto \tilde{\bold{s}}. 
\end{align*}
In Corollary \ref{cor:PhiRes}, there is a ring extension
\[\tilde{R}[\![\bold{s}]\!]\inj \tilde{R}[\![\tilde{\bold{s}}]\!], \bold{s}\mapsto  f_H(\tilde{\bold{s}})^{p}\]
 Thus, if the parameter $\btau$ is a root of unity, then the parameter $\tilde{\bold{s}}$ satisfies the same equation as $\btau$; likewise, if the parameter $\bold{s}$ is a root of unity, then the parameter $f_H({\bold{\tilde{s}}})^{p}$ satisfies the same equation as $\bold{s}$. 
 
Assume that $\btau$ is a $p^2$-th root of $1$ satisfying the equation 
\[
[p]_{F}\btau=h, \text{ and $[p]_{F}h=0$, }
\] where $h$ is any element in $H \cong \Z/p\Z$. In the case when $h=0$, $\btau$ is a $p$-th root of unity. 
Thus, $\btau$ satisfies the equation $
[p^2]_{F}\btau=[p]_F([p]_F\btau)=[p]_F(h)=0$.
The parameter $\tilde{\bold{s}}$ satisfies the equation: $[p]_{F}\tilde{\bold{s}}=h$ and $[p^2]_{F}\tilde{\bold{s}}=0$. 
As a consequence, 
\[
0=
(\prod_{h'\in H}([p]_{F}\tilde{\bold{s}}+_{F}h'))^p
=
(f_H([p]_{F}\tilde{\bold{s}}))^p
=([p]_{F_H}f_H(\tilde{\bold{s}}))^p
=[p]_{F_H^{(1)}}(f_H(\tilde{\bold{s}})^p). 
\]
Thus, $\bold{s}$ satisfies the equation $ [p]_{F_H^{(1)}}(\bold{s})=0$.

Thus, consider the quotient ring $R_1[\![\btau]\!]/([p]_{F}(\btau)-h)$ and the ring extension $$\tilde{R}[\![\bold{s}]\!]/([p]_{F_H^{(1)}}(\bold{s}))\inj  \tilde{R}[\![\tilde{\bold{s}}]\!]/
([p]_{F}(\tilde{\bold{s}})-h). $$
The homomorphism $\Phi$ in Theorem \ref{prop:grouphomF} induces the following algebra homomorphisms
\begin{align}
\Phi: (\SH_{R_1[\![\btau]\!]/([p]_{F}(\btau)-h) }^{\fin}, \star_F) \to &(\SH_{\tilde{R}[\![\btau]\!]/([p]_{F}(\btau)-h)}^{\fin}, \star^{(1)}_{F_H}) \notag \\ \cong &(\tilde{R}[\![\tilde{\bold{s}}]\!]/([p]_{F}(\tilde{\bold{s}})-h)\otimes_{ \tilde{R}[\![\bold{s}]\!]/([p]_{F_H^{(1)}}(\bold{s}))}\SH_{\tilde{R}[\![\bold{s}]\!]}^{\fin}, \star_{F_H^{(1)}}),\notag \\
\text{and}\,\ 
\Phi: (\SH_{R_1[\![\btau]\!]/([p]_{F}(\btau)-h)}^{f_H^{(1)}}, \star_{F}) \to &(\tilde{R}[\![\btau]\!]/([p]_{F}(\btau)-h)\otimes_{ \tilde{R}[\![f_H(\btau)^p]\!]}\Image(\iota), \star^{(1)}_{F_H}) \\ \cong \notag &(\tilde{R}[\![\tilde{\bold{s}}]\!]/([p]_{F}(\tilde{\bold{s}})-h)\otimes_{ \tilde{R}[\![\bold{s}]\!]/([p]_{F_H^{(1)}}(\bold{s}))}\SH_{\tilde{R}[\![\bold{s}]\!]}, \star_{F_H^{(1)}}). \label{Phi:roots of 1}
\end{align} 

\subsubsection{}
Let $E$ be a complex-oriented, even periodic cohomology theory and let $\mathbb{G}_E:=\text{Spf}(E^0(BS^1))$ be the associated formal group.
Fixing a coordinate $x: \mathcal{O}_{\mathbb{G}_E}\cong E^0[\![x]\!]$ for the formal group $\mathbb{G}_E$, we have a formal group law $F$ in $E^0[\![x, y]\!]$. Let $\mathbb{G}_E[p^k]=\Spec(E^0(B\Z/p^k))$. 

Now take $E=E_n$. Consider the base change $L_t\otimes \mathbb{G}_E$ of $\mathbb{G}_E$ to $L_t$, and the formal group $\mathbb{G}_{L_{K(t)}E_n}$ associated to $L_{K(t)}E_n$. On the level of $p^k$-torsion, by \cite[Prop.~2.3]{St}, $(L_t\otimes \mathbb{G}_E)[p^k]$ is the spectrum of the ring
\[
L_t\otimes_{E_n^0} E_n^0(B\Z/p^k)
\cong L_t\otimes _{E_n^0} E_n^0[\![x]\!]/[p^k](x)\cong L_t[x]/(f_k(x)), 
\] and 
$(\mathbb{G}_{L_{K(t)}E_n})[p^k]$ is the spectrum of 
\[
(L_{K(t)}E_n)^0(B\Z/p^k) \cong L_t[\![x]\!]/([p^k](x))\cong L_t[\![x]\!]/(g_k(x)), 
\]
where $f_k(x)$ is a monic degree $p^{kn}$ polynomial, $g_k(x)$ is a monic degree $p^{kt}$ polynomial, and $f_k(x)=g_k(x)h_k(x)$, for some monic polynomial $h_k(x)$ of degree $p^{k(n-t)}$. Since $h_k(0)$ is a unit in $L_t$ ($u_t$ is invertible), $h_k$ is a unit in $L_t[\![x]\!]$. Hence $L_t[\![x]\!]/(f_k)=L_t[\![x]\!]/(g_k)$ has rank $p^{kt}$. 
We have the surjective ring homomorphism (see \cite[Prop.~2.4]{St}) 
\[
L_t\otimes_{E_n^0} E_n^0(B\Z/p^k)\surj (L_{K(t)}E_n)^0(B\Z/p^k).
\]

Now consider the pair $(R, F)$, where $R=E_n^0$, and $F$ is the associated formal group law from Morava theory $E_n$. We have
$L_t\otimes_{E_n^0} E_n^0(B\Z/p)
\cong L_t\otimes _{E_n^0} E_n^0[\![x]\!]/([p]_{F}(x))\cong L_t[x]/(f_1(x)), 
$ which is a free module over $L_t$ of rank $p^n$. The number $n$ is the height of the $p$-divisible group ($t$ from $\mathbb{G}_0$ plus $n-t$ from $\mathbb{G}_{et}$); the formal group of $F$ over $L_t$ has height $t$ in the sense of the rank of the $p$-torsion. 

Recall that there is a ring homomorphism $(L_{K(t)}E_n)^0\to C_t$, and let $\tilde{R}_d$ be the quotient $C_{n-d}/(p)$ with $t=n-d$ as in Corollary \ref{cor:MoravaPhi}. Consider the formal group law $(\tilde{R}_d, F)$ whose coefficient ring is $\tilde{R}_d=C_{n-d}/(p)$.  We have
$\tilde{R}_d[\![x]\!]/([p]_{F}(x))\cong \tilde{R}_d[\![x]\!]/(g_1(x))$, which is a free module over $\tilde{R}_d$ of rank $p^{t}=p^{n-d}$. The number $n-d$ is the height of $(\tilde{R}_d, F)$ over the ring $\tilde{R}_d$. Over $\tilde{R}_d$, $f_H(x)=c\,x+O(x^2)$ with $c=\prod_{0\neq h\in H}h$ a unit, so $f_H$ is an isomorphism $F\cong F_H$. Frobenius twisting preserves the property that $[p]$ is a unit times a monic polynomial of degree $p^{n-d}$. Thus, there is a non-zero homomorphism $(f_{(1)})^d \circ f_H$ from $(\tilde{R}_d, F)$ to $(\tilde{R}_d, F_H^{(d)})$.  The module $\tilde{R}_d [\![x]\!]/([p]_{F_H^{(d)}}(x))$ is free over $\tilde{R}_d$ of rank $p^{n-d}$. Thus, $(\tilde{R}_d, F_H^{(d)})$ has height $n-d$ in this sense. Therefore, the algebra homomorphism $\Phi^{[d]}$ from Corollary \ref{cor:MoravaPhi} drops the height of the formal group law by $d$. 

\section{The additive shuffle algebra and the hyperalgebra}\label{sec:additive}
Let $F=F_a$ be the additive formal group law, and let $Q$ be a Dynkin quiver of an algebraic group $G$ with Lie algebra $\fg$. We now compare the Frobenius homomorphism $\Phi$ on the subalgebra $(\SH_{R[\btau]}^{\fin}, \star^{\tw})$ of constant loops of the twisted additive shuffle algebra, obtained from Theorem~\ref{prop:grouphomF} in the case $\alpha\neq0$ in \S\ref{subsec:additive} below, with that on the algebra of distributions of $G$. The latter is also known as the hyperalgebra. Throughout this section, we use the twisted multiplications $\star^{\tw}$ and $\star^{(1), \tw}$ of Definition~\ref{def:twisted}.

\subsection{The twisted additive shuffle algebra}\label{subsec:twisted}
\begin{definition}\label{def:twisted}
The \emph{twisted additive shuffle algebra} $(\SH_{\tilde{R}[\![\btau]\!]}, \star^{\tw})$ has the same underlying graded $\tilde{R}[\![\btau]\!]$-module as the shuffle algebra $(\SH_{\tilde{R}[\![\btau]\!]}, \star_{F_a})$ of the additive formal group law, and its multiplication $\star^{\tw}$ is defined by \eqref{mul:starF}, with the shuffle factor
\[
\fac^{\tw}(x_A|x_B; \btau):=(-1)^{\langle |A|, |B|\rangle}\fac_{F_a}(x_A|x_B; \btau)
\]
in place of $\fac_{F_a}(x_A|x_B; \btau)$, where $\langle\ , \ \rangle$ is the Euler form of $Q$ (\S\ref{subsec:NotaSets}). In other words, $f\star^{\tw}g=(-1)^{\langle v_1, v_2\rangle}f\star_{F_a}g$ for $f\in\SH_{\tilde{R}[\![\btau]\!], v_1}$ and $g\in\SH_{\tilde{R}[\![\btau]\!], v_2}$. Similarly, for $F=F_a$ and $\tilde{R}$, $\alpha$ as in Definition~\ref{shuffle:F_H(1)}, let $\star^{(1), \tw}$ be the multiplication $\star^{(1)}_{F_H}$ twisted by the same sign, that is, the multiplication with the shuffle factor
\[
(-1)^{\langle |A|, |B|\rangle}\Big(\fac_{F_H}(f_{H}(x_{A}) \mid f_{H}(x_{B}); f_{H}(\btau))\Big)^p.
\]
\end{definition}
Lemma~\ref{lem:gamma} and the case $\alpha\neq0$ of Theorem~\ref{prop:grouphomF} hold for the twisted multiplications. The sign is needed for the comparison with $U(\fg)^+$ in Lemma~\ref{lem:gtoSH}. 
This is consistent with \cite{YZ14}, where the Yangian is compared with a twisted version of the cohomological Hall algebra, whose multiplication differs from the untwisted one by a sign coming from the Euler--Ringel form \cite[\S0.4 and \S5.6]{YZ14}.

\subsection{}
Let $U(\fg)_{\Q}$ be the enveloping algebra of a simple Lie algebra $\fg$ over $\bbQ$. Denote its Chevalley generators by $e_i, f_i, h_i$, $i\in I$. 
Let $U(\fg)_{\Z}^{\Int}$ be the $\bbZ$-subalgebra of $U(\fg)_{\Q}$ generated by the divided powers \[
e_i^{(n)}:=\frac{e_i^{n}}{n!}, \,\ 
f_i^{(n)}:=\frac{f_i^{n}}{n!}, i\in I. 
\] 
Let $U(\fg)_{\mathbb{F}_p}:=U(\fg)_{\Z}^{\Int}\otimes _{\Z}\mathbb{F}_p$ be the specialization of $U(\fg)_{\Z}^{\Int}$ at the finite field $\mathbb{F}_p=\Z/p$. Denote by $U(\fg)_{\mathbb{F}_p}^{+}$ the positive half generated by $e_i^{(n)}$, $i\in I$. The algebra $U(\fg)_{\mathbb{F}_p}$ is the algebra of distributions of $G$ (see \cite[Part 1, chapter 7]{J}). The following result is classical; nevertheless, we include a proof here.
\begin{prop}\label{prop:Frg}
There is a Frobenius algebra homomorphism $\Fr: U(\fg)_{\mathbb{F}_p}^{+}\to U(\fg)_{\mathbb{F}_p}^{+}$ such that 
\[
e_i^{(n)}\mapsto
\begin{cases}
e_i^{(\frac{n}{p})}& \text{if $p|n$}, \\
0 & \text{otherwise}.
\end{cases}
\]
\end{prop}
\begin{proof}
This essentially follows from \cite{J}. Let $G$ be a semisimple algebraic group over the finite field $\mathbb{F}_p$ and $\mathbb{F}_p[G]$ the ring of regular functions on $G$. Let $\Dist(G)=\Dist(G, 1)$ be the algebra of distributions with support in $1$. That is, 
\[
\Dist(G)=\{\mu: \mathbb{F}_p[G]\to \mathbb{F}_p\mid \exists n\in \bbN, \mu(I^{n+1})=0\}, 
\]
where $I=\{f\in \mathbb{F}_p[G]\mid f(1)=0\}$. 
The Frobenius morphism $\Fr: G\to G$ induces an algebra homomorphism  $\Fr: \Dist(G)\to \Dist(G)$. 
By \cite[P163]{J}, we have an isomorphism of $\mathbb{F}_p$-modules
\[
\Dist(G)\cong \bigotimes_{\alpha\in R^+} \Dist(U_\alpha) \otimes \Dist(T) \otimes \bigotimes_{\alpha\in R^+} \Dist(U_{-\alpha}), 
\]
where $UTU_{-}\subset G$ is the big cell (an open subscheme of $G$) and $R^+$ is the set of positive roots. We will focus on the positive part $\bigotimes_{\alpha\in R^+} \Dist(U_\alpha)$. As $U_\alpha$ is the additive group $G_a$, it suffices to consider the case when $G=G_a$. Identify $G_a=\Spec(\mathbb{F}_p[T])$. By \cite[P101]{J}, the algebra of distributions $\Dist(G_{a, \C})$ can be identified with the polynomial ring $\C[\gamma_1]$, where $\gamma_1$ is the element such that $\gamma_1(T)=1$ and $\gamma_1(T^m)=0$ for $m\neq 1$. The algebra of distributions $\Dist(G_{a,\bbZ})$ is the $\bbZ$-lattice in $\bbC[\gamma_1]$ spanned by all $\gamma_n:=\frac{\gamma_1^{n}}{n!}$. We have
\[
\gamma_{n} (T^m)=\begin{cases}
1, & \text{if $m=n$}\\
0, & \text{otherwise}. 
\end{cases}
\]
Now under the Frobenius $\Fr: \Dist(G_a)\to \Dist(G_a), \gamma_n\mapsto \Fr(\gamma_n)$, we have 
\[\Fr(\gamma_n)(T^m)=\gamma_n(\Fr^*(T^m))=\gamma_n(T^{mp})=
\begin{cases}
1, & \text{if $n=mp$}\\
0, & \text{otherwise}. 
\end{cases}
\text{Therefore, $\Fr(\gamma_n)=\begin{cases}
\gamma_{\frac{n}{p}}, & \text{if $p\mid n$}\\
0, & \text{otherwise}. 
\end{cases} $}
\]
Here the formula $\Fr^*(T)=T^p$ follows from \cite[\S 9.4]{J}.
Now let $(e_{\alpha})_{\alpha\in R^+}$ be a basis of the Lie algebra  $\fg^+_{\bbQ}$. Then, the elements 
$\{ e_{\alpha}^{(n)}:=\frac{e_{\alpha}^{n}}{n!} \mid  n\in \bbN\}$ form a basis of $\Dist(U_\alpha)$ (see \cite[P163]{J}). Under the identification $U_\alpha\cong G_a$, we have $e_{\alpha}^{(n)}\mapsto \gamma_n$. This implies the assertion. 
\end{proof}
\begin{remark}\label{rmk:LusztigFr}
Let $p\neq 2$. 
Let $U_{\mathscr{B}}(\fg)$ be the quantum group at a $p$th root of unity (see \cite{Lu90} for the definition), where $\mathscr{B}$ is the quotient ring of $\bbZ[q, q^{-1}]$ by the ideal generated by the $p$-th cyclotomic polynomial.  Proposition \ref{prop:Frg} also follows from the discussion in \cite[\S 8.15]{Lu90}, which we now review. By \cite[Cor 8.14]{Lu90}, there is a unique $\mathscr{B}$-algebra homomorphism (the quantum Frobenius) $\chi_{\mathscr{B}}: U_{\mathscr{B}}(\fg)\to U_{\bbZ}(\fg)\otimes {\mathscr{B}}$, which is given by
\[
\chi_{\mathscr{B}}(E_i^{(n)})=
\begin{cases}
E_i^{(\frac{n}{p})}& \text{if $p|n$}, \\
0 & \text{otherwise}.
\end{cases}, \,\ 
\chi_{\mathscr{B}}(F_i^{(n)})=
\begin{cases}
F_i^{(\frac{n}{p})}& \text{if $p|n$}, \\
0 & \text{otherwise}.
\end{cases}, \,\ \text{and $\chi_{\mathscr{B}}(K_i^{\pm})=K_i^{\pm}$, $i\in I$.}
\]
We can regard the finite field $\mathbb{F}_p$ as a $\mathscr{B}$-algebra with $q$ acting as $1$. Applying the functor $\otimes_{\mathscr{B}} \mathbb{F}_p$, we have $U_{\mathscr{B}}(\fg) \otimes_{\mathscr{B}} \mathbb{F}_p=:\tilde{U}(\fg)_{\mathbb{F}_p}$ and $\chi_{\mathscr{B}}$ becomes the $\mathbb{F}_p$-algebra homomorphism 
\[
\chi_{p}: \tilde{U}(\fg)_{\mathbb{F}_p}\to \tilde{U}(\fg)_{\mathbb{F}_p}
\]
defined by the same formulas as $\chi_{\mathscr{B}}$. Let $U(\fg)_{\mathbb{F}_p}$ be the quotient of the $\mathbb{F}_p$-algebra $\tilde{U}(\fg)_{\mathbb{F}_p}$ by the ideal generated by the central elements $K_i-1$, $i\in I$. Then, $U(\fg)_{\mathbb{F}_p}$ is the hyperalgebra of a semisimple algebraic group $G$ defined over $\mathbb{F}_p$ and $\chi_p$ induces on $U(\fg)_{\mathbb{F}_p}$ an endomorphism which coincides with that induced from the Frobenius morphism $G\to G$. The homomorphism $\Fr$ in Proposition \ref{prop:Frg} is the morphism $\chi_p$ on the positive part of $U(\fg)_{\mathbb{F}_p}$.  
\end{remark}

\subsection{}\label{subsec:additive}
In this subsection, we spell out a special case of Theorem \ref{prop:grouphomF}. 
Note that in the setting below, $\xi=1$ is a unit of $R_1=\mathbb{F}_p$, not an element of its maximal ideal. So this example lies outside the setting of \S\ref{subsec:Lubin}. With $\xi$ formal instead, that is, with $R_1=\mathbb{F}_p[\![\xi]\!]$ and $\tilde{R}=\mathbb{F}_p(\!(\xi)\!)$ as in Example~\ref{ex:needLoc}, one stays in the setting of \S\ref{subsec:Lubin} and of Theorem~\ref{prop:grouphomF}. On the constant loops, $\Phi$ is then given by the same formula $1_{ne_i}\mapsto 1_{\frac{n}{p}e_i}$ (for $p\mid n$), since the constant loops do not involve $\xi$. So we expect Proposition~\ref{prop:recover_hyper} below to hold in that setting, with $\mathbb{F}_p[\btau]$ replaced by $R_1[\![\btau]\!]$ in the source of $\Phi$ and by $\tilde{R}[\![\btau]\!]$ in its target, with the same proof. We use the polynomial rings $\mathbb{F}_p[\btau][x]$ in this subsection. 
For $F=F_a$, the proof of Theorem~\ref{prop:grouphomF} in the case $\alpha\neq0$ applies verbatim to the polynomial shuffle algebras, where the localization $\tilde{\loc}$ of Definition~\ref{shuffle:F_H(1)} now inverts the polynomials $f_H(x^i_r-x^i_s)=\prod_{k\in\mathbb{F}_p}(x^i_r-x^i_s+k)$, for $i\in I$ and $r\neq s$ (in polynomial rings, $x^i_r-x^i_s+k$ is not a unit for $k\neq0$).

Let $R=\bbZ$ and let $R_1=\tilde{R}=\mathbb{F}_p$ be the finite field with $p$ elements. Let $F=F_a$ be the additive formal group law over $\bbZ$. Let $\alpha: \Z/p\to \mathbb{F}_p$ be the identity and $H=\mathbb{F}_p$. We then have that
\[
f_{H}(x)=\prod_{h\in \mathbb{F}_p}(x+h)=x^p-x\in \mathbb{F}_p[x]
    \]
is the Artin-Schreier polynomial. 
Indeed, each element $h$ in $\mathbb{F}_p$ 
  satisfies the equation $h^p=h$. Thus, $-h$ is a root of the polynomial $x^p-x$. Therefore, we have the decomposition $\prod_{h\in \mathbb{F}_p}(x+h)=x^p-x$ as above.

We have the following equality in $\mathbb{F}_p[u, v]$: 
\[
f_{H}(u+v)=(u+v)^p-(u+v)=(u^p-u)+(v^p-v)=f_H(u)+f_H(v). 
\]
This implies that $F_H$ is the additive formal group law $F_a$. 
  
We now verify that $\mathbb{F}_p$ satisfies the assumptions of $\tilde{R}$ in \S\ref{subsec:tildeR}, that is, for any non-zero  element $h$ in $H$, $h$ is invertible in $\tilde{R}$. This is clear, since $\mathbb{F}_p$ is a field. 

We are now in the situation that $\alpha$ is non-zero, and the deformation parameters $\btau$ are formal variables.  By Theorem \ref{prop:grouphomF}, there is an algebra homomorphism
\[
\Phi: (\SH_{\mathbb{F}_p[\btau]}^H, \star^{\tw})\to (\SH_{\mathbb{F}_p[\btau], \tilde{\loc}}, \star^{(1), \tw}), 
\]
such that on the component $v$ with $p|v$, $\Phi_v$ is determined by the formula
\[
\text{$x_{s+k\frac{v}{p}}\mapsto x_s+k$, for $s\in [1, \frac{v}{p}]$ and $0\leq k \leq p-1$. }
\]
We now spell out the source $(\SH_{\mathbb{F}_p[\btau]}^H, \star^{\tw})$ and target $(\SH_{\mathbb{F}_p[\btau], \tilde{\loc}}, \star^{(1), \tw})$ in this case. 

For the source $(\SH_{\mathbb{F}_p[\btau]}^H, \star^{\tw})\subset (\SH_{\mathbb{F}_p[\btau]},  
\star^{\tw})$: it consists of symmetric polynomials $f(x^i_s)$ such that $f(x^i_s)=f(x^i_s+1)$ (all variables shifted simultaneously). For example, the constant functions $f=1_{v}$, $v\in \N^I$, satisfy this property, and any symmetric polynomial in the elements $\prod_{h\in H} (x^i_s+h)=(x^i_s)^p-x^i_s$ lies in $\SH_{\mathbb{F}_p[\btau]}^H$.

Let $(\SH_{\mathbb{F}_p[\btau]}^{f_H^{(1)}}, \star^{\tw})\subset (\SH_{\mathbb{F}_p[\btau]}, \star^{\tw})$ be the subalgebra generated by elements of the form $(\prod_{h\in H} (x^i_s+h))^p=((x^i_s)^p-x^i_s)^p$ and $\btau$. We then have
\[
(\SH_{\mathbb{F}_p[\btau]}^{f_H^{(1)}}, \star^{\tw})
\subset
(\SH_{\mathbb{F}_p[\btau]}^H, \star^{\tw})\subset  
(\SH_{\mathbb{F}_p[\btau]}, \star^{\tw}). 
\]

For the target $(\SH_{\mathbb{F}_p[\btau], \tilde{\loc}}, \star^{(1), \tw})$, the shuffle factor is
\begin{align*}
&(-1)^{\langle |A|, |B|\rangle}\Big(\fac_{F_a}(f_{H}(x_{A}) \mid
f_{H}(x_{B}); f_{H}(\btau))\Big)^p \\
=& \fac^{\tw}((x_A^p-x_A)^p \mid
(x_B^p-x_B)^p; (\btau^p-\btau)^p).
\end{align*}
Using $F_a^{(1)}=F_a$, by Lemma \ref{lem:gamma}, we have an algebra homomorphism
\[
\iota: (\SH_{\mathbb{F}_p[\btau]}, \star^{\tw})\to (\SH_{\mathbb{F}_p[\btau], \tilde{\loc}}, \star^{(1), \tw})
\] induced from the ring homomorphism
$
\mathbb{F}_p[\btau][x_{[1, v]}]\to \mathbb{F}_p[\btau][x_{[1, v]}]
$ with assignments $x^i_s \mapsto ((x^i_s)^p-x^i_s)^p$ and $\tau_\alpha\mapsto (\tau_\alpha^{p}-\tau_\alpha)^p$.

Let $(\Image(\iota), \star^{(1), \tw})\subset (\SH_{\mathbb{F}_p[\btau], \tilde{\loc}}, \star^{(1), \tw})$ be the image of $\iota$, which is a subalgebra. We then have an isomorphism $(\SH_{\mathbb{F}_p[\mathbf{s}]}, \star^{\tw}) \cong (\Image(\iota), \star^{(1), \tw})$ given by $\iota$. In particular, $s_\alpha \mapsto (\tau_\alpha^{p}-\tau_\alpha)^p$. 
Consider the ring extension 
\[
\mathbb{F}_p[\bold{s}]\subset \mathbb{F}_p[\tilde{\bold{s}}], \bold{s} \mapsto ((\tilde{\bold{s}})^p-\tilde{\bold{s}})^p=(\tilde{\bold{s}})^{p^2}-\tilde{\bold{s}}^p. 
\] 
The algebra homomorphism $\Phi$ induces a homomorphism 
\[
\Phi: (\SH_{\mathbb{F}_p[\btau]}^{f_H^{(1)}}, \star^{\tw}) \to (\mathbb{F}_p[{\btau}]\otimes_{\mathbb{F}_p[\btau^{p^2}-\btau^p]} \Image(\iota), \star^{(1), \tw}) \cong (\mathbb{F}_p[\tilde{\bold{s}}]\otimes_{\mathbb{F}_p[\bold{s}]}\SH_{\mathbb{F}_p[\mathbf{s}]}, \star^{\tw}), 
\]
such that $((x^i_s)^p-x^i_s)^p\mapsto ((x^i_s)^p-x^i_s)^p \mapsto x^i_s$ and $\btau\mapsto \tilde{\bold{s}}$ and $\btau^{p^2}-\btau^p\mapsto \bold{s}$. 
The target $(\mathbb{F}_p[\tilde{\bold{s}}]\otimes_{\mathbb{F}_p[\bold{s}]}\SH_{\mathbb{F}_p[\mathbf{s}]}, \star^{\tw})$ above is the base change to $\mathbb{F}_p[\tilde{\bold{s}}]$ of the twisted additive shuffle algebra over $\mathbb{F}_p[\bold{s}]$. We now explain how it is related to the Yangian of $\fg$. For a commutative ring $A$, let
\[
\SH^{\sph}_{A[\bold{s}]}\subset \SH_{A[\bold{s}]}
\]
be the \textit{spherical subalgebra}, that is, the $A[\bold{s}]$-subalgebra generated by the graded pieces $\SH_{A[\bold{s}], ne_i}$ of degree $ne_i$, for $i\in I$ and $n\geq 1$. If $A$ is a field of characteristic zero, the pieces of degree $e_i$, $i\in I$, already generate the spherical subalgebra, and the spherical subalgebra is identified with the positive part of the Yangian $Y_{\hbar}(\fg)$ of $\fg$; see \cite[Theorem~7.1]{YZ14}, and the discussion after Definition~\ref{def:twisted} for the sign. Over $\bbZ$, the pieces of degree $ne_i$ contain the divided powers of the elements of degree $e_i$; for instance, $1_{ne_i}=\frac{1}{n!}(1_{e_i})^{\star^{\tw} n}$ by \eqref{eq:binormial}. Thus $\SH^{\sph}_{\bbZ[\bold{s}]}$ is an integral form of the positive part of the Yangian, in the same way as $U(\fg)^{\Int}_{\bbZ}$, which is generated by the divided powers, is an integral form of $U(\fg)_{\bbQ}$. Accordingly, we regard $\SH^{\sph}_{\mathbb{F}_p[\bold{s}]}$ as the positive part of the Yangian over $\mathbb{F}_p[\bold{s}]$. With this understanding, the target above contains the positive part of the Yangian over $\mathbb{F}_p[\bold{s}]$, base changed to $\mathbb{F}_p[\tilde{\bold{s}}]$.
%
%

Recall that the Yangian $Y_{\hbar}(\fg)$ contains the enveloping algebra $U(\fg)$ as a subalgebra, for every value of $\hbar$. Correspondingly, the spherical subalgebra contains the subalgebra $\SH^{\fin}$ of constant loops, generated by the elements $1_{ne_i}$, for $i\in I$ and $n\geq 1$, which is the image of $U(\fg)^+$ under the homomorphism of Lemma~\ref{lem:gtoSH} below. Over a field $A$ of characteristic zero this gives $\SH^{\fin}_{A[\bold{s}]}\cong U(\fg)^+_A\otimes_AA[\bold{s}]$. In this sense, the subalgebra of constant loops is independent of the deformation parameters, on both sides. Taking the constant loops on both sides, we have an algebra homomorphism
\[
\Phi: (\SH_{\mathbb{F}_p[\btau]}^{\fin}, \star^{\tw}) \to
(\SH_{\mathbb{F}_p[\btau]}^{\fin}, \star^{(1), \tw}), \qquad 1_{ne_i}\mapsto \begin{cases} 1_{\frac{n}{p}e_i}, & \text{if $p\mid n$,}\\ 0, & \text{otherwise.}\end{cases}
\]
Here $(\SH_{\mathbb{F}_p[\btau]}^{\fin}, \star^{(1), \tw})$ denotes the $\mathbb{F}_p[\btau]$-subalgebra of the target generated by the elements $1_{ne_i}$. As $\iota(1_{ne_i})=1_{ne_i}$, the homomorphism $\iota$ identifies it with $\mathbb{F}_p[\tilde{\bold{s}}]\otimes_{\mathbb{F}_p[\bold{s}]}(\SH_{\mathbb{F}_p[\bold{s}]}^{\fin}, \star^{\tw})$, which, by the independence of the deformation parameters, is $(\SH_{\mathbb{F}_p[\btau]}^{\fin}, \star^{\tw})$ again.




\begin{remark}\label{rmk:ordering}
The order of specializing the parameter $\btau$ to zero in $(\SH_{R[\btau]}, \star^{\tw})$ and taking the constant loops (the subalgebra generated by $\{1_{ne_i}\mid i\in I, n\in \N\}$) matters. If we first specialize $\btau$ to $0$ and then take the constant loops, we obtain a commutative algebra. (Indeed, for the twisted shuffle factor of Definition~\ref{def:twisted}, one checks directly that $\fac^{\tw}(x_B\mid x_A;\bold{0})=\fac^{\tw}(x_A\mid x_B;\bold{0})$, so that $(\SH_R, \star^{\tw})$ itself is commutative.) If we instead take the constant loops in $(\SH_{R[\btau]}, \star^{\tw})$ first and then specialize the parameter $\btau$ to zero, we obtain the positive part $U(\fg)^+$ of the enveloping algebra $U(\fg)$. 
\end{remark}

\subsection{}
Assume the weights are chosen as in \cite[Remark 3,2]{YZ14}.  That is, 
for any pair of vertices $i$ and $j$ with arrows $h_1,\ldots,h_a$ from $i$ to $j$, let $m_{h_p}=a+2-2p$ and $m_{h_p^*}=-a+2p$. Let the $T$-action on $T^*\operatorname{Rep}(Q,v)$ factor through $\mathbb{G}_m$, i.e., via $\tau_1=\tau_2=\hbar/2$, where $\hbar$ is the weight of $\mathbb{G}_m$.
We then have $t_i=t_{h_p}+t_{h^*_p}=\hbar$ for any vertex $i$ and arrow $h_p$. See Remark \ref{rmkYZ14}. 
\begin{lemma}\label{lem:gtoSH}
Let $Q$ be the Dynkin quiver of $\fg$. 
There is an algebra homomorphism $U(\fg)_{\mathbb{F}_p}^{+} \to 
({\SH}_{\mathbb{F}_p[\btau]}^{\fin}, \star^{\tw})$ such that $e_i^{(n)}\mapsto 1_{n e_i}$. 
\end{lemma}
\begin{proof}
It is straightforward to verify that the following assignment
\[
f: U(\fg)_{\bbQ}^{+} \to 
({\SH}_{\bbQ[\btau]}^{\fin}, \star^{\tw})\subset ({\SH}_{\bbQ[\btau]}, \star^{\tw}), e_i\mapsto 1_{e_i}
\]
extends to an algebra homomorphism. In particular, the verification of the  Serre relations follows from \cite[the proof of Theorem 7.1]{YZ14}. Here the sign in Definition~\ref{def:twisted} is needed. 

We now show that the above map $f$ sends the generator $e_i^{(n)}$ to $1_{ne_i}$. 
We first claim that in the shuffle algebra $(\SH^{\fin}_{\bbQ[\btau]}, \star^{\tw})$, we have the equality
\begin{equation}\label{eq:binormial}
1_{me_i}\star^{\tw} 1_{ne_i}={m+n\choose m} 1_{(m+n) e_i},
\end{equation}
 where ${m+n\choose m}$ is the ordinary binomial coefficient. 
We now verify \eqref{eq:binormial}. As $\fg$ is a simple Lie algebra, there are no loops in $Q$. So only the sign in Definition~\ref{def:twisted} and the factor \eqref{equ:fac1} contribute, and, writing $x_s:=x^i_s$, we have
\begin{align*}
1_{me_i}\star^{\tw} 1_{ne_i}=(-1)^{mn}\sum_{(A, B)\vdash [1, m+n], |A|=m}\ \prod_{s\in A}\prod_{r\in B}\frac{x_s-x_r+t_i}{x_r-x_s}.
\end{align*}
This is a polynomial in $x_{[1, m+n]}$ and $\btau$ that is homogeneous of degree $0$ (as $F=F_a$), hence a constant. Setting $\btau=\bold{0}$, each summand becomes $(-1)^{mn}$, so that $1_{me_i}\star^{\tw} 1_{ne_i}=(-1)^{mn}(-1)^{mn}{m+n\choose m}1_{(m+n) e_i}={m+n\choose m} 1_{(m+n) e_i}$.
This implies \eqref{eq:binormial}.

A straightforward induction on $n$, together with \eqref{eq:binormial},  implies that 
\[
\overbrace
{1_{e_i}\star^{\tw} \cdots \star^{\tw} 1_{e_i}}^{n\text{ copies}}
=n! 1_{ne_i}. 
\]
 Therefore, $f(e_i^{(n)})=
  \frac{f(e_i)^n}{n!}
   =\frac{(1_{e_i})^n}{n!}
 =1_{ne_i}$, 
for any $i\in I$. 

As a consequence, $f$ induces an algebra homomorphism on the integral forms
\[
f: U(\fg)_{\bbZ}^{+} \to 
({\SH}_{\bbZ[\btau]}^{\fin}, \star^{\tw}), e_i^{(n)}\mapsto 1_{ne_i}. 
\]

Base changing from $\bbZ$ to $\mathbb{F}_p$, we obtain an algebra homomorphism 
\[
f: U(\fg)_{\mathbb{F}_p}^{+} \to 
({\SH}_{\mathbb{F}_p[\btau]}^{\fin}, \star^{\tw}), e_i^{(n)}\mapsto 1_{ne_i}. 
\]
This completes the proof. 
\end{proof}
Based on Proposition \ref{prop:Frg} and Lemma \ref{lem:gtoSH}, we therefore have the following. 
\begin{prop}\label{prop:recover_hyper}
    The following
diagram commutes
\begin{equation}\label{eq:diagFr}
\xymatrix{
U(\fg)_{\mathbb{F}_p}^{+}\ar[r]^{f} \ar[d]_{\Fr}& ({\SH}_{\mathbb{F}_p[\btau]}^{\fin}, \star^{\tw}) \ar[d]^{\Phi}\\
U(\fg)_{\mathbb{F}_p}^{+}\ar[r]^{\iota\circ f} & (\SH_{\mathbb{F}_p[\btau]}^{\fin}, \star^{(1), \tw})
}
\text{such that, if $p| n$, then}\,\
\xymatrix{
e^{(n)}_i \ar@{|->}[r] \ar@{|->}[d]_{\Fr}& 1_{ne_{i}} \ar@{|->}[d]^{\Phi}\\
e_i^{(\frac{n}{p})}\ar@{|->}[r] &  1_{\frac{n}{p}e_{i}}
}
\end{equation}
Here the bottom map is the composition of $ f: U(\fg)_{\mathbb{F}_p}^{+} \to ({\SH}_{\mathbb{F}_p[\bold{s}]}^{\fin}, \star^{\tw})$ from Lemma \ref{lem:gtoSH}, with the parameters denoted by $\bold{s}$, and the homomorphism $\iota$ from \S\ref{subsec:additive}; it sends $e_i^{(n)}$ to $\iota(1_{ne_i})=1_{ne_i}$.
\end{prop}
\begin{proof}
All the maps in the diagram are algebra homomorphisms, so it suffices to compare the two compositions on the generators $e_i^{(n)}$ of $U(\fg)_{\mathbb{F}_p}^{+}$. By the definition of $\Phi$, we have $\Phi(1_{ne_i})=1_{\frac{n}{p}e_i}$ if $p\mid n$, and $\Phi(1_{ne_i})=0$ otherwise. By Proposition~\ref{prop:Frg}, this is the image of $\Fr(e_i^{(n)})$ under $\iota\circ f$.
\end{proof}

Motivated by the commutative diagram \eqref{eq:diagFr}, $\Phi$ in Theorem \ref{prop:additiveF}, in the case $\alpha\neq0$ and for the twisted multiplications, should be thought of as the Frobenius morphism on the shuffle algebras, which is an affinization of the Frobenius from \eqref{eq:diagFr}.

\begin{remark}\label{rmk:Lucas}
On the constant loops, Theorem~\ref{prop:grouphomF}, in the form of \S\ref{subsec:additive}, is a Lucas congruence. Let $i\in I$, and let $m, n\in\bbN$ with $p\mid m+n$. By \eqref{eq:binormial}, we have $1_{me_i}\star^{\tw}1_{ne_i}=\binom{m+n}{m}1_{(m+n)e_i}$ in $(\SH^{\fin}_{\mathbb{F}_p[\btau]}, \star^{\tw})$, and similarly in the target of $\Phi$, since $\iota(1_{le_i})=1_{le_i}$ for all $l$. Applying $\Phi$ to both sides, we obtain, in $\mathbb{F}_p$,
\[
\binom{m+n}{m}=0\quad\text{if } p\nmid m, \qquad\qquad \binom{m+n}{m}=\binom{(m+n)/p}{m/p}\quad\text{if } p\mid m.
\]
These are the cases of Lucas' theorem in which the lowest $p$-adic digit of $m+n$ is $0$. 
For a general formal group law $F$, the elements $1_{me_i}\star_F1_{ne_i}$, which are power series in the variables and the parameters, play the role of the binomial coefficients, and Theorem~\ref{prop:grouphomF} is a congruence of Lucas type for them. Compare the role of binomial coefficients in \cite{F}.
\end{remark}

\begin{remark}\label{rmk:polyBrauer}
In the polynomial setting of \S\ref{subsec:additive}, the analogue of Proposition~\ref{prop:BrauerPhi} holds with polynomial rings, and without completions. The group $H=\mathbb{F}_p$ acts on $(\SH_{\mathbb{F}_p[\btau]}, \star^{\tw})$ by algebra automorphisms, translating all the variables at once, and $\Phi$ vanishes on $\Tr_H(\SH_{\mathbb{F}_p[\btau]})$, by the proof of Proposition~\ref{prop:BrauerPhi}(1). For the image of $\Phi$, one more argument is needed, since $\mathbb{F}_p[x^p]\neq\mathbb{F}_p[(x^p-x)^p]$. Let $f\in\SH_{\mathbb{F}_p[\btau], v}$ with $p\mid v$, and let $m=\frac{v}{p}$. The translation $x^i_s\mapsto x^i_s+1$ of a single variable permutes cyclically the images $x^i_s+k$, $k\in\mathbb{F}_p$, of the variables of the corresponding block. As $f$ is symmetric, $\Phi(f)$ is invariant under these translations, and hence $\Phi(f)\in\mathbb{F}_p[\btau][(x^i_s)^p-x^i_s]$, by the description of the invariants of $\mathbb{F}_p[x]$ under $x\mapsto x+1$ (Artin--Schreier). If moreover $f$ is $H$-invariant, then the proof of Proposition~\ref{prop:BrauerPhi}(2), with the change of variables $u^i_{s, k}=x^i_{s, k}-k$, gives $\Phi(f)\in\mathbb{F}_p[\btau][(x^i_s)^p]$. If all the partial derivatives $\partial/\partial x^i_s$ of a polynomial $g\big((x^i_s)^p-x^i_s\big)$ vanish, then $g$ is a polynomial in the $p$-th powers of its arguments, since $\frac{d}{dx}(x^p-x)=-1$. Hence
\[
\Phi(\SH^H_{\mathbb{F}_p[\btau], v})\subset\mathbb{F}_p[\btau]\big[\big((x^i_s)^p-x^i_s\big)^p\big]^{\fS_m},
\]
and the right hand side is the image of the homomorphism $\iota_{\btau}: x^i_s\mapsto((x^i_s)^p-x^i_s)^p$, $\btau\mapsto\btau$. As in Proposition~\ref{prop:BrauerPhi}(3), the elementary symmetric functions of the elements $(x^i_s)^p-x^i_s$ show that the inclusion is an equality. Therefore, $\Phi$ induces a surjective algebra homomorphism
\[
\SH^H_{\mathbb{F}_p[\btau]}\big/\Tr_H(\SH_{\mathbb{F}_p[\btau]})\longrightarrow(\mathbb{F}_p[\tilde{\bold{s}}]\otimes_{\mathbb{F}_p[\bold{s}]}\SH_{\mathbb{F}_p[\bold{s}]}, \star^{\tw}),
\]
in the notation of \S\ref{subsec:additive}; in other words, the homomorphism of \S\ref{subsec:additive} extends from $\SH^{f_H^{(1)}}_{\mathbb{F}_p[\btau]}$ to $\SH^H_{\mathbb{F}_p[\btau]}$, and it is surjective. Computations in small degrees suggest that it is an isomorphism, that is, that the kernel of $\Phi$ on $\SH^H_{\mathbb{F}_p[\btau]}$ consists of the traces. In the formal setting of Proposition~\ref{prop:BrauerPhi}, the corresponding homomorphism is not injective (Remark~\ref{rmk:Brauerkernel}(2)).
\end{remark}
\appendix
\section{The infinitesimal limit \texorpdfstring{$\alpha_p$}{alpha p}}\label{sec:alphap}
In this appendix we study
the homomorphism $\Phi$ of Theorem~\ref{prop:grouphomF} in the limit as $\xi=0$, with the parameters $\btau$ kept.

\subsection{The Hasse invariant}\label{subsec:HF}
Let $p$ be a prime, let $R$ be a commutative ring in which $p=0$, and let $F(x, y)\in R[\![x, y]\!]$ be a commutative one-dimensional formal group law. We write
\[
w(x):=\frac{\partial F}{\partial y}(x, 0)\in R[\![x]\!], \qquad w(0)=1. 
\]
The coefficient of $x^p$ in $[p]_F(x)$ is called the {\it Hasse invariant} of $F$, denoted by $h_F$. 

Differentiating $F(F(x, y), z)=F(x, F(y, z))$ in $z$ at $z=0$ gives
\begin{equation}\label{ah:eq:inv}
w(F(x, y))=\frac{\partial F}{\partial y}(x, y)\,w(y), \qquad\text{and, by symmetry,}\qquad w(F(x, y))=\frac{\partial F}{\partial x}(x, y)\,w(x).
\end{equation}
Let $R'$ be a commutative $R$-algebra, and let $x_1, \ldots, x_n$ be variables. 
For $f\in R'[\![x_1, \ldots, x_n]\!]$ and a new variable $\epsilon$ we write
\[
f(x+_F\epsilon):=f(x_1+_F\epsilon, \ldots, x_n+_F\epsilon)=\sum_{j\geq0}\epsilon^jD_F^{(j)}f,
\]
and
\[D_F:=D_F^{(1)}=\sum_{s=1}^nw(x_s)\frac{\partial}{\partial x_s}.
\]
As $f\mapsto f(x+_F\epsilon)$ is a ring homomorphism, $D_F$ is a derivation.

Recall from \S\ref{subsec:tildeR} that the relative Frobenius
$f_{(1)}:F\to F^{(1)}$ is given by $f_{(1)}(x)=x^p$.
Its kernel, called the \emph{Frobenius kernel} of $F$, is
the finite group scheme $\Spec R[x]/(x^p)$ with group law
induced by $F$.

We write $\alpha_p$ for the Frobenius kernel of the additive
group $\mathbb{G}_{a,R}$. Thus,
$
\alpha_p=\Spec R[t]/(t^p)
$
with the additive group law.
For every $R$-algebra $A$, both kernels have the same
underlying set of $A$-points,
$
  \{a\in A\mid a^p=0\}.
$
The group law on $\ker(f_{(1)})(A)$ is $a+_F b=F(a,b)$,
whereas that on $\alpha_p(A)$ is ordinary addition. 

The following lemma shows that these two group schemes
are isomorphic if and only if $h_F=0$, or equivalently,
if there is a coordinate in which $D_F=d/dx$. 

The Hasse invariant measures the failure of the Frobenius
kernel of $F$ to be additive. Indeed, the invariant
derivations of $F$ form a free $R$-module of rank one
generated by $D_F$. In characteristic $p$, the $p$-th
power of an invariant derivation is again an invariant
derivation. As we show below,
$
D_F^p=h_FD_F.
$

\Omit{The identity $D_F^p=h_FD_F$ says that the invariant
derivations of $F$ form a restricted Lie algebra with
$D_F^{[p]}=h_FD_F$. Equivalently, the element
$\partial^p-h_F\partial$ is central in the Ore extension
$A[\partial]$ with $\partial f-f\partial=D_F(f)$ for $f\in A$,
where $A$ is either $R'[\![x_1, \ldots, x_n]\!]$ or the shuffle
algebra $(\SH_{R'[\![\btau]\!]}, \star_F)$. (As the shuffle
factor depends only on the parameters and on the differences
of the variables, $D_F$ is a derivation of $\star_F$ as well.)
This element generates the $p$-centre of the enveloping
algebra $R'[\partial]$ of the Lie algebra $R'D_F$, and on a
module over $A[\partial]$ it acts as the $p$-curvature along
$D_F$. For the translation $T_\xi\colon f\mapsto f(x+_F\xi)$ by
a $p$-torsion point $\xi$ of $F$, the corresponding statement
is $T_\xi^p=1$.}

\begin{lemma}\label{ah:lem:phi}
The following are equivalent.
\begin{enumerate}
\item[(i)] $h_F=0$.
\item[(ii)] $D_F^p=0$.
\item[(iii)] There is $\phi\in R[\![x]\!]$ with $D_F\phi=1$.
\item[(iv)] 
The Frobenius kernel of $F$ is isomorphic
to $\alpha_p$ as a group scheme over $R$.
\end{enumerate}
\end{lemma}

\begin{proof}
(i)$\Leftrightarrow$(ii): We show that $D_F^p=h_F\,D_F$; as $D_F(x)=w(x)$ is a unit, this gives (i)$\Leftrightarrow$(ii).  
Let $\epsilon_1, \ldots, \epsilon_p$ be variables, and let $S:=\epsilon_1+_F\cdots+_F\epsilon_p$. For every $f$ we have $f(x+_F\epsilon_1+_F\cdots+_F\epsilon_p)=\sum_mS^mD_F^{(m)}f$, and the coefficient of $\epsilon_1\cdots\epsilon_p$ on the left hand side is $D_F^pf$. The series $S$ is symmetric, without constant term. For $\emptyset\neq T\subset\{1, \ldots, p\}$, let $s_{|T|}$ be the coefficient of $\prod_{t\in T}\epsilon_t$ in $S$; it depends only on $|T|$. The coefficient of $\epsilon_1\cdots\epsilon_p$ in $S^m$ is the sum, over the ordered partitions of $\{1, \ldots, p\}$ into $m$ non-empty sets $T_1, \ldots, T_m$, of $\prod_js_{|T_j|}$, that is,
\[
\sum_{b_1+\cdots+b_m=p,\ b_j\geq1}\frac{p!}{b_1!\cdots b_m!}\prod_js_{b_j}.
\]
For $m\geq2$ all the multinomial coefficients are divisible by $p$, and for $m=1$ we get $s_p$. Hence $D_F^p=s_pD_F$. Finally, $[p]_F(x)=S(x, \ldots, x)$, so $h_F$ is the sum of the coefficients of all the monomials of degree $p$ in $S$. The cyclic group of order $p$ permutes these monomials, the coefficients are constant on the orbits, and the only fixed monomial is $\epsilon_1\cdots\epsilon_p$. So $h_F=s_p$ in $R$.

(i)$\Rightarrow$(iii): let $c:=D_F^{p-1}(-x^{p-1})$ and $\phi:=D_F^{p-2}\big(-x^{p-1}c^{-1}\big)$. We have $D_Fc=D_F^p(-x^{p-1})=0$ and $c(0)=-(p-1)!=1$. Then $D_F(c^{-1})=0$, so $D_F^{p-1}(-x^{p-1}c^{-1})=c^{-1}c=1$, that is, $D_F\phi=1$; and $\phi=-(p-1)!\,x+O(x^2)$. (iii)$\Rightarrow$(i): $0=D_F^{p-1}(1)=D_F^p\phi=h_FD_F\phi=h_F$.

(iii)$\Rightarrow$(iv) is routine.

(iv)$\Rightarrow$(i): $D_F$ preserves the ideal $(x^p)$, and on $R[x]/(x^p)$ it is an invariant derivation of the Frobenius kernel. The invariant derivations of $\alpha_p=\Spec R[t]/(t^p)$ are the multiples of $d/dt$, and their $p$-th powers are zero. So $D_F^p(x)=h_Fw(x)$ is zero modulo $x^p$, and $h_F=0$.
\end{proof}
\begin{remark}
The identity $D_F^p=h_FD_F$ endows the Lie algebra
$\mathfrak g=R'D_F$ of invariant derivations of $F$
with a restricted Lie algebra structure given by
$D_F^{[p]}=h_FD_F$. In particular, the $p$-centre
of its universal enveloping algebra
$U(\mathfrak g)=R'[\partial]$ is generated by
$\partial^p-h_F\partial$. Let $A$ be either $R'[\![x_1,\ldots,x_n]\!]$ or
the shuffle algebra $(\SH_{R'[\![\btau]\!]},\star_F)$.
Consider the Ore extension $A[\partial;D_F]$ defined by
$
[\partial,f]=D_F(f), f\in A.
$
The element $\partial^p-h_F\partial$ remains central
in this extension. 
On an $A[\partial;D_F]$-module, writing $\nabla_{D_F}$
for the action of $\partial$, this central element
acts by the $p$-curvature
\[
\nabla_{D_F}^p-\nabla_{D_F^{[p]}}
=\nabla_{D_F}^p-h_F\nabla_{D_F}.
\]

Similarly, for the translation
$T_\xi\colon f\mapsto f(x+_F\xi)$ by a $p$-torsion
point $\xi$ of $F$, the identity $T_\xi^p=1$ implies
that $T^p-1$ is central in the skew Laurent extension
$A[T^{\pm1};T_\xi]$ defined by
$Tf=T_\xi(f)T$ for $f\in A$.
\end{remark}
\begin{remark}\label{ah:rmk:examples}
Examples with $h_F=0$: the additive formal group law ($\phi=x$); the Honda formal group laws of height $n\geq2$, hence the Morava $K$-theories $K(n)$ for $n\geq2$; the formal groups of supersingular elliptic curves. Examples with $h_F\neq0$: the multiplicative formal group law $x+y+xy$ ($h_F=1$, $D_F=\sum_s(1+x_s)\partial/\partial x_s$), the Honda law of height $1$, the formal groups of ordinary elliptic curves.


\end{remark}

\subsection{The theorem}
For a commutative ring $R'$, we write
\[
\Phi\colon\SH_{R'[\![\btau]\!]}\to\SH_{R'[\![\btau]\!]}
\]
for the map of \eqref{defPhi} specialized at $\xi=0$.
Its restriction $\Phi_v$ to degree $v$ is zero if $p\nmid v$.
If $p\mid v$, then
\[
\Phi_v\colon\SH_{R'[\![\btau]\!],v}\to
\SH_{R'[\![\btau]\!],\frac{v}{p}}
\]
is the diagonal restriction $x^i_{\ell\frac{v^i}{p}+s}\mapsto X^i_s$,
for $i\in I$, $0\leq\ell\leq p-1$ and $1\leq s\leq\frac{v^i}{p}$,
where $X^i_s$ are the variables of the target.
Recall from \S\ref{proofTHM} that the sets $S_u$ are
the $\langle b\rangle$-orbits. With this notation,
$\Phi$ sends $x_s$ to $X_u$ for every $s\in S_u$.

The following is the analogue of Theorem~\ref{prop:grouphomF} in the limit $H$ tending to the infinitesimal group scheme $\alpha_p$.
\begin{theorem}\label{ah:thm:main}
Let $F$ be as in \S\ref{subsec:HF}, and let $R'$ be a
commutative $R$-algebra in which the Hasse invariant $h_F$
vanishes. Write $\SH=\SH_{R'[\![\btau]\!]}$ and let $D_F$ be
as in \S\ref{subsec:HF}.

\begin{enumerate}
\item For all $f,g\in\ker D_F$, we have
\[
  \Phi(f\star_F g)
  =\Phi(f)\star''_F\Phi(g),
\]
where $\star''_F$ is given by \eqref{mul:starF} with shuffle
factor $\fac_F(x_A\mid x_B;\btau)^{p^2}$.

\item The diagonal restriction induces an isomorphism of
$R'[\![\btau]\!]$-algebras
\[
  \overline{\Phi}\colon
  \frac{\ker D_F}{D_F^{p-1}(\SH)}
  \xrightarrow{\ \sim\ }
  \bigl(R'[\![\btau]\!]\otimes_{R'[\![\mathbf{s}]\!]}
  \SH_{R'[\![\mathbf{s}]\!]},\star_{F^{(2)}}\bigr),
\]
where the base change is given by
$\mathbf{s}\mapsto\btau^{p^2}$.
The isomorphism is characterized by
\[
  \Phi(f)(X)=\bigl(\overline{\Phi}([f])\bigr)(X^{p^2}),
  \qquad f\in\ker D_F.
\]
\end{enumerate}
\end{theorem}
\begin{proof}
(1) We follow the proof of Theorem~\ref{prop:grouphomF} in
\S\ref{proofTHM}, keeping its notation.
Let $v=v_1+v_2$, $f\in\SH_{v_1}$ and $g\in\SH_{v_2}$. We prove the first assertion,
\[
 \Phi(f\star_F g)=\Phi(f)\star''_F\Phi(g),
\]
under the weaker hypothesis that $D_F^{p-1}f=D_Fg=0$ or
$D_Ff=D_F^{p-1}g=0$.

\textbf{Cases 1 and 2.} If $p\nmid v$, then $p\nmid v_1$
or $p\nmid v_2$, so both sides vanish.

\textbf{Case 3.} Suppose $p\nmid v_1$, $p\nmid v_2$ and $p\mid v$.
Every partition $(A,B)\vdash[1,v]$ with $|A|=v_1$ is uneven,
since $A=b(A)$ would imply $p\mid v_1$. Recall that diagonal
restriction $\Phi$ is the substitution $x_s\mapsto X_u$
for every $s\in S_u$, where $S_u$ is a $\langle b\rangle$-orbit. We show that whenever $p\mid v$,
the sum over all uneven partitions restricts to zero. We shall
also use this in Case~4. Since $\btau$ is formal, the individual
summands may have poles along these diagonals
(Remark~\ref{rmk:twocases}).

Write $T_{A,B}=f(x_A)g(x_B)\fac_F(x_A\mid x_B;\btau)$.
Simultaneous translation by $+_F$ preserves the differences
$x_s-_Fx_r$, so $D_F$ kills the shuffle factor and is a derivation
of $\star_F$. If $D_Fg=0$, the Leibniz rule gives
\[
 D_F^jT_{A,B}=(D_F^jf)(x_A)\,g(x_B)\,
                   \fac_F(x_A\mid x_B;\btau),\qquad j\geq0.
\]
If $D_Ff=0$, the same formula holds with $D_F^j$ acting on $g$
instead. In either case $D_F^{p-1}T_{A,B}=0$.

Fix an order on the $\langle b\rangle$-orbits $S_u$.
For each uneven partition choose the first $S_u$ for which
$A_u=A\cap S_u$ and $B_u=B\cap S_u$ are both nonempty.
With $\phi$ as in Lemma~\ref{ah:lem:phi} over $R'$, define
\[
 \theta_A=\frac{1}{|A_u|}\sum_{s\in A_u}\phi(x_s),\qquad
 P_{A,B}=\sum_{j=0}^{p-2}
 \frac{(-1)^j\theta_A^{j+1}}{(j+1)!}\,D_F^jT_{A,B}.
\]
Since $0<|A_u|<p$, we have $D_F\theta_A=1$, and the sum
telescopes to give $D_FP_{A,B}=T_{A,B}$. For $f,g\in\ker D_F$
we simply have $P_{A,B}=\theta_AT_{A,B}$.

Let $P=\sum_{A\ne b(A)}P_{A,B}$, with $|A|=v_1$ understood.
Every permutation $\sigma$ preserving each $S_u$ preserves the
choice of orbit, so $\sigma P_{A,B}=P_{\sigma A,\sigma B}$
and $\sigma P=P$. Let $\mathcal L$ be the localization of
$R'[\![\btau]\!][\![x_{[1,v]}]\!]$ obtained by inverting only
differences of variables of the same colour in distinct orbits.
We claim that $P\in\mathcal L$.

To clear the denominators within each orbit, put
\[
 V=\prod_u\prod_{\substack{s,r\in S_u\\s<r}}(x_r-x_s).
\]
Each $P_{A,B}$ is a power series times the shuffle factor.
By \eqref{equ:fac1}, each possible denominator within an orbit
is $x_r-_Fx_s$, a unit times $x_r-x_s$, and occurs at most once.
Thus the ordinary product $V\cdot P_{A,B}$ lies in $\mathcal L$.

Fix distinct $s,r$ in the same orbit. If both lie in $A$ or both
in $B$, then $V\cdot P_{A,B}$ vanishes at $x_s=x_r$. Otherwise
$\sigma=(s\,r)$ pairs $(A,B)$ with another uneven partition.
Since $\sigma V=-V$, their contributions to $V\cdot P$ sum to
\[
 V\cdot P_{A,B}+V\cdot P_{\sigma A,\sigma B}
 =V\cdot P_{A,B}-\sigma(V\cdot P_{A,B}),
\]
which also vanishes at $x_s=x_r$.
Hence $x_r-x_s$ divides $V\cdot P$ in $\mathcal L$.
On this diagonal all inverted differences and all other factors
of $V$ remain differences of distinct variables, hence
non-zero-divisors over $R'[\![\btau]\!]$.
We may therefore divide out the factors of $V$ successively,
proving the claim.

The derivation $D_F$ preserves $\mathcal L$, and $\Phi$
extends to it after we invert the corresponding differences
$X_u-X_{u'}$ in the target. For distinct $s,r\in S_u$, the transposition
$(s\,r)$ fixes $P$ and interchanges
$w(x_s)\partial P/\partial x_s$ and $w(x_r)\partial P/\partial x_r$.
These terms therefore have the same diagonal restriction.
Choosing $s_u\in S_u$ for each $u$, we obtain
\[
 \Phi\!\left(\sum_{A\ne b(A)}T_{A,B}\right)
 =\Phi(D_FP)
 =\sum_u p\,\Phi\!\left(w(x_{s_u})
                    \frac{\partial P}{\partial x_{s_u}}\right)=0,
\]
since $|S_u|=p$ and $p=0$ in $R'$. This proves Case~3.

\textbf{Case 4.} Suppose $p\mid v_1$ and $p\mid v_2$.
By Case~3 only even partitions contribute. As in
\S\ref{sec:trivial-def-shuffle}, write
$A=\bigsqcup_{k=0}^{p-1}b^k(A_0)$ and
$B=\bigsqcup_{k=0}^{p-1}b^k(B_0)$, with
$A_0=A\cap[1,v/p]$ and $B_0=B\cap[1,v/p]$.
Here every denominator involves distinct orbits, so we may
restrict term by term. By \eqref{eq:biproduct} the shuffle
factor is a product of $p^2$ factors indexed by
$(b^k(A_0),b^\ell(B_0))$, all with the same restriction.
Hence
\[
 \Phi(f\star_Fg)
 =\sum_{\substack{A_0\sqcup B_0=[1,v/p]\\ |A_0|=v_1/p}}
 \Phi(f)(X_{A_0})\Phi(g)(X_{B_0})
 \fac_F(X_{A_0}\mid X_{B_0};\btau)^{p^2}
 =\Phi(f)\star''_F\Phi(g) .
\]

(2) 
Since $D_F$ is a derivation and $D_F^p=0$ by
Lemma~\ref{ah:lem:phi}, $D_F^{p-1}(\SH)$ is a two-sided ideal
of $\ker D_F$. For $p\mid v$, the last calculation in Case~3
applies to any $h\in\SH_v$ in place of $P$, by symmetry.
For $p\nmid v$ we have $\Phi|_{\SH_v}=0$ by definition.
Thus $\Phi\circ D_F=0$ on $\SH$. In particular,
$\Phi\circ D_F^{p-1}=0$. 
 The restriction of $\Phi$ to $\ker D_F$ induces an
$R'[\![\btau]\!]$-linear map
\[
 \delta\colon \ker D_F/D_F^{p-1}(\SH)\longrightarrow\SH,
 \qquad [f]\longmapsto\Phi(f) .
\]
We first prove that $\delta$ is injective. 

For $v=pm$, let $e^i_r$ denote the $r$-th elementary symmetric
polynomial in the $(x_s^i)^p$. These polynomials lie in $\ker D_F$
since $D_F$ kills $p$-th powers. Each $X_u^i$ occurs $p$ times
under diagonal restriction. Using $(1+z)^p=1+z^p$, we obtain
\[
\begin{aligned}
 \sum_{r=0}^{v^i}\Phi(e^i_r)t^r
 =\Phi\!\left(\prod_{s=1}^{v^i}(1+(x_s^i)^pt)\right)
 &=\prod_{u=1}^{m^i}\bigl(1+(X_u^i)^pt\bigr)^p
  =\prod_{u=1}^{m^i}\bigl(1+(X_u^i)^{p^2}t^p\bigr).
\end{aligned}
\]
Comparing coefficients of $t^{pj}$ gives
$\Phi(e^i_{pj})=e_j((X_1^i)^{p^2},\ldots,(X_{m^i}^i)^{p^2})$,
as in Proposition~\ref{prop:BrauerPhi}(3).

\emph{Injectivity.}
By Lemma~\ref{ah:lem:phi}, there exists a coordinate $\phi$
such that $\phi(0)=0$ and $D_F\phi=1$. In this coordinate,
$D_F$ becomes $D=\sum_s\partial/\partial x_s$.
The change of coordinates commutes with diagonal restriction
and preserves the subring of power series in the $X_u^{p^2}$,
since $\phi(X)^{p^2}$ is a series in $X^{p^2}$ with leading
term $X^{p^2}$. It therefore suffices to work with $D$.
Since $D$ lowers degree by one, we may work degree by degree
with polynomials over $k=\mathbb F_p$, then extend scalars
to $R'[\![\btau]\!]$.

We claim that the homology of $D$ on $k[x_{[1,v]}]^{\mathfrak S_v}$
vanishes if $p\nmid v$. For $v=pm$ it has the same graded
dimension as $k[X_{[1,m]}^{p^2}]^{\mathfrak S_m}$. We now prove the claim. 
For one colour with $n$ variables, the Schur basis gives the isomorphism 
$
 \bigwedge^n k[t]\xrightarrow{\sim}k[x_1,\ldots,x_n]^{\mathfrak S_n}$ by $t^{a_1}\wedge\cdots\wedge t^{a_n}
 \longmapsto s_\lambda(x_1,\ldots,x_n)
 =\frac{\det(x_r^{a_s})}{\det(x_r^{s-1})},
$
where $0\leq a_1<\cdots<a_n$ and $\lambda_{n+1-s}=a_s-s+1$.
The Vandermonde denominator has degree $\binom n2$, so
$\deg s_\lambda=\sum_s a_s-\binom n2$. Note that  the above map intertwines
the derivation induced by $d/dt$ with $D$.

Write $k[t]=\bigoplus_{j\geq0}V_j$, where
$V_j=t^{pj}\operatorname{span}_k\{1,t,\ldots,t^{p-1}\}$.
Each $V_j$ is stable under $d/dt$. Applying the above identification
to each colour decomposes $k[x_{[1,v]}]^{\mathfrak S_v}$ into
$D$-stable summands
\[
W=\bigotimes_{i\in I}\bigotimes_{j\geq0}\bigwedge^{n_{ij}}V_j,
 \qquad 0\leq n_{ij}\leq p,\qquad \sum_{j\geq0}n_{ij}=v^i.
\]
Suppose $0<n_{ij}<p$ for some $(i,j)$. Define $E\colon V_j\to V_j$ by
$
 E(t^{pj+a})=
 \begin{cases}
 t^{pj+a+1},&0\leq a<p-1,\\
 0,&a=p-1.
 \end{cases}
$
Then $[d/dt,E]=\mathrm{id}_{V_j}$. Extend $E$ by the Leibniz rule
to $\bigwedge^{n_{ij}}V_j$ and tensor it with the identity on all
other factors of $W$. 
One can verify that $[D,E]=n_{ij}\,\mathrm{id}_W$.
For $z\in\ker(D|_W)$, iterating $DE^r z=r n_{ij}E^{r-1}z$ gives
\[
 D^{p-1}E^{p-1}z=(p-1)!\,n_{ij}^{p-1}z.
\]
The scalar is invertible, so $z\in D^{p-1}(W)$.

If every $n_{ij}$ is $0$ or $p$, then $W$ is one-dimensional
and $D|_W=0$, since differentiating any factor of
$t^{pj}\wedge\cdots\wedge t^{pj+p-1}$ gives zero or a repeated
wedge factor. Thus only these lines contribute to the homology,
and necessarily $v=pm$. For each colour $i$, let
$j_1<\cdots<j_{m^i}$ be the indices with $n_{ij_r}=p$.
Subtracting the degree of the Vandermonde denominator, we obtain
the degree contributed by this colour: 
$
 \sum_{r=1}^{m^i}\sum_{a=0}^{p-1}(pj_r+a)-\binom{pm^i}{2}
 =p^2\sum_{r=1}^{m^i}(j_r-r+1).
$
The assignment $b_r=j_r-r+1$ gives a bijection
\[
 \{(j_1,\ldots,j_{m^i})\in\mathbb Z^{m^i}\mid 0\leq j_1<\cdots<j_{m^i}\}
 \longleftrightarrow
 \{(b_1,\ldots,b_{m^i})\in\mathbb Z^{m^i}\mid 0\leq b_1\leq\cdots\leq b_{m^i}\}.
\]
The tuples on the right index the monomial symmetric functions
in $(X_1^i)^{p^2},\ldots,(X_{m^i}^i)^{p^2}$ of the corresponding
degrees $p^2\sum_r b_r$. Taking all colours together proves the claim.

For $v=pm$, the coefficient calculation above shows that
$\Phi$ maps the ordinary monomials in the $e^i_{pj}$,
$i\in I$, $1\leq j\leq m^i$, to a basis of
$k[X_{[1,m]}^{p^2}]^{\mathfrak S_m}$.
Their homology classes are therefore linearly independent
and, by the claim, form a basis of the homology.
Hence $\delta$ is injective.

\emph{Surjectivity.}
Extending scalars, passing to power series and returning to the
original coordinates, we obtain
\[
 (\operatorname{im}\delta)_m
 =R'[\![\btau]\!][\![X_{[1,m]}^{p^2}]\!]^{\mathfrak S_m}
 \xrightarrow{\ \sim\ }
 R'[\![\btau]\!][\![X_{[1,m]}]\!]^{\mathfrak S_m},
 \qquad g(X^{p^2})\longmapsto g(X).
\]
Since $R'[\![\btau]\!]$ is finite free over $R'[\![\mathbf{s}]\!]$
via $\mathbf{s}\mapsto\btau^{p^2}$, the ring on the right is
the degree-$m$ component of the target in (2).
Thus $\overline{\Phi}$ is bijective. Finally, by (1) and the identity
\[
 \fac_F(X_{A_0}\mid X_{B_0};\btau)^{p^2}
 =\fac_{F^{(2)}}(X_{A_0}^{p^2}\mid X_{B_0}^{p^2};\btau^{p^2}),
\]
$\overline{\Phi}$ is an algebra homomorphism.
\end{proof}

\begin{remark}
  For every $F$ and $R'$ as in Theorem~\ref{ah:thm:main}, without the hypothesis $h_F=0$, we have $\Phi(1_{e_i}\star_F1_{(p-1)e_i})=h_Ft_i^{p-1}$ for every vertex $i$ without loops, while $\Phi(1_{e_i})=0$. So, if $h_Ft_i^{p-1}\neq0$, the map $\Phi$ is not multiplicative on $\ker D_F$; over a field, this is the case if $h_F\neq0$, for instance if $F$ has height $1$, and $t_i\neq0$. If $t_i=\tau_1+_F\tau_2$ as in Remark~\ref{rmkYZ14}, then the coefficient of $\tau_1^{p-1}$ in $h_Ft_i^{p-1}$ is $h_F$; so, for these parameters and a vertex without loops, the first statement of Theorem~\ref{ah:thm:main} holds for all $f, g\in\ker D_F$ if and only if $h_F=0$ in $R'$.

  Over a field, $h_F=0$ if and only if the height of $F$ is at least $2$. Over a ring $R'$ which is not reduced, the hypothesis $h_F=0$ of Theorem~\ref{ah:thm:main} cannot be weakened to the condition that $F$ has height at least $2$ at every point of $\Spec R'$, that is, that $h_F$ is nilpotent. For example, let $R'=\mathbb{F}_p[\varepsilon]/(\varepsilon^2)$, and let $F$ be the formal group law with logarithm $x+\frac{\varepsilon}{p}x^p$, that is, $F(x, y)=x+y-\varepsilon\sum_{j=1}^{p-1}\frac1p\binom pjx^jy^{p-j}$. It is the additive law modulo $\varepsilon$, and $[p]_F(x)=\varepsilon x^p$, so $h_F=\varepsilon$, and $\Phi(1_{e_i}\star_F1_{(p-1)e_i})=\varepsilon t_i^{p-1}$, which is not zero, for instance, for $t_i=\tau_1+_F\tau_2$ as in Remark~\ref{rmkYZ14}.
\end{remark}
\subsection{The additive case and $p$-dg algebras}\label{subsec:alphap}
For the moduli stack $\mathcal{M}$ of objects of an abelian category, there is a morphism $\Psi:[\ast/\mathbb{G}_m]\times\mathcal{M}\to\mathcal{M}$ which is the identity on points and which acts on the automorphism groups by $(\lambda, \mu)\mapsto\lambda\mu$.
Taking homology of $\Psi$ gives a map  \cite[Definition~2.5]{GJT22}
\[
H_*([\ast/\mathbb{G}_m])\otimes_RH_*(\mathcal{M})\longrightarrow H_*([\ast/\mathbb{G}_m]\times\mathcal{M})\xrightarrow{\ H_*(\Psi)\ }H_*(\mathcal{M}).
\]
Under the duality between $H_*([\ast/\mathbb{G}_m])$ and
$H^*([\ast/\mathbb{G}_m])$, this map corresponds to
\[
e^{zD}: H_*(\mathcal{M})\longrightarrow H_*(\mathcal{M})\,\hat\otimes_R\,H^*([\ast/\mathbb{G}_m])\longrightarrow H_*(\mathcal{M})[\![z]\!].
\]
By \cite[Theorem~2.6]{GJT22}, which is attributed there to Joyce, $e^{zD}$ is the translation operator of a graded vertex algebra structure on the homology of $\mathcal{M}$, with shifted grading.

For an oriented theory with formal group law $F$, the same $\Psi$ gives the coaction $f\mapsto f(x+_Fc)$, and its linear term is the operator $D_F$.

In characteristic $p$, when $F$ is additive, the linear term $D$ of Joyce's coaction $\Psi^*$ on equivariant cohomology 
is a derivation with $D^p=0$, that is, an action of $\alpha_p$.

 The centre of the KLR algebra $R(\nu)$ of a simply laced quiver without loops is $\bigotimes_i\Sym_{\nu_i}=H^*_{G_\nu}(\mathrm{pt})$ \cite[Theorem~2.9]{KL09}.
In characteristic $p$, $D$ makes the centres of the KLR algebras, $\SH=k[\btau]\otimes\bigoplus_\nu Z(R(\nu))$ with $Z(R(\nu))=\Sym(\nu)$ formally into $p$-dg algebras, with $D$, which is the lowering operator $z=\sum_r\partial/\partial x_r$ of \cite[(1.3)]{EQ}, in the role which Elias and Qi give to the raising operator $\mathrm{d}=\sum_rx_r^2\partial/\partial x_r$.


The homology $\ker D/D^{p-1}(\SH)$ is the analogue for $\alpha_p$ of the Brauer quotient $\SH^H/\Tr_H(\SH)$ of Proposition~\ref{prop:BrauerPhi}. 
By Theorem~\ref{ah:thm:main}, $\Phi$ is an algebra homomorphism from $\ker D$ onto the shuffle algebra twisted twice by the Frobenius: the degree $v$ goes to $\frac{v}{p}$, the polynomial degrees are multiplied by $p^2$, and $\mathbf{s}\mapsto\btau^{p^2}$. It vanishes on $D^{p-1}(\SH)$, so it identifies the homology of $\SH$, with its Hall-type product, with this twisted shuffle algebra. 


\section{Quantization parameters at \(p\)-torsion points} \label{app:resonance}
In this appendix, we explain how Theorem~\ref{prop:grouphomF} and its proof extend beyond characteristic $p$ (\S\ref{subsec:general}). The extension covers the case in which the quantization parameters are specialized at points of $H$ such that the parameter $t_i$ of every vertex $i$ is non-zero. In this case $\Phi$ is an algebra homomorphism on the whole shuffle algebra, in any characteristic (Lemma~\ref{lem:unevenvanish} and Example~\ref{ex:general}(2)). 

\subsection{A general statement}\label{subsec:general}
The proof of Theorem~\ref{prop:grouphomF} in the case $\alpha\neq0$ uses the assumption $\Char(\tilde{R})=p$ in two places only: to show that the contributions of the uneven partitions cancel, and to rewrite the $p$-th power of the shuffle factor of $F_H$ as the shuffle factor of the Frobenius twist $F_H^{(1)}$, as in \eqref{eq:fac}. In this subsection we isolate the first of these. The resulting statement contains both the case $\alpha\neq0$ of Theorem~\ref{prop:grouphomF} and a homomorphism defined on the whole shuffle algebra, in any characteristic, for parameters specialized at points of $H$ such that the parameter $t_i$ of every vertex $i$ is non-zero (Theorem~\ref{thm:general}(2) and Example~\ref{ex:general}(2)).

Let $R$, $F$, $R_1$ and $\alpha$ be as in \S\ref{subsec:Lubin}, with $\alpha\neq0$, and let $\xi=\alpha(1)$. Let $\tilde{R}$ be a commutative ring with a ring homomorphism $R_1\to\tilde{R}$ such that the image of every non-zero element of $H$ is invertible in $\tilde{R}$. We do not assume that $\tilde{R}$ has characteristic $p$. The image of $f_H$ in $\tilde{R}[\![x]\!]$ has the form $f_H(x)=c\,x+O(x^2)$, with $c=\prod_{a=1}^{p-1}[a]_F\xi$, and $c$ is invertible in $\tilde{R}$. Hence $f_H$ has an inverse $f_H^{-1}$ under composition, and $F_H(u, v):=f_H\big(F(f_H^{-1}(u), f_H^{-1}(v))\big)$ is the unique formal group law over $\tilde{R}$ such that $f_H: F\to F_H$ is a homomorphism of formal group laws. In particular, $F_H$ satisfies \eqref{eq:ig}, and when the formal group law $F_H$ of \S\ref{subsec:Lubin} is defined over $R_1$, it is its base change to $\tilde{R}$.

We consider two situations for the quantization parameters.
\begin{enumerate}
\item[(a)] \textit{Formal parameters.} We let $\mathcal{O}:=R_1[\![\btau]\!]$ and $\tilde{\mathcal{O}}:=\tilde{R}[\![\btau]\!]$.
\item[(b)] \textit{Parameters at $p$-torsion points.} We fix $\tau^0=(\tau^0_1, \dots, \tau^0_k)$ with $\tau^0_\beta\in H$ for all $\beta\in[1, k]$, and we let $\mathcal{O}:=R_1$, regarded as an $R_1[\![\btau]\!]$-algebra via $\tau_\beta\mapsto\tau^0_\beta$, and $\tilde{\mathcal{O}}:=\tilde{R}$. The elements $t_i$, $t_h$ and $t_{h^*}$ of \S\ref{subsec:NotaSets} then specialize to elements $t_i^0$, $t_h^0$ and $t_{h^*}^0$ of $H$.
\end{enumerate}
In both situations, let $(\SH_{\mathcal{O}}, \star_F)$ be the shuffle algebra over $\mathcal{O}$, with $\SH_{\mathcal{O}, v}=\mathcal{O}[\![x_{[1, v]}]\!]^{\fS_v}$ and with the multiplication \eqref{mul:starF}, where in situation (b) the parameters $\btau$ are specialized to $\tau^0$. Let $\SH^H_{\mathcal{O}}\subset\SH_{\mathcal{O}}$ be the subalgebra of $H$-invariant elements, as in \S\ref{subsec:mainthm}. Let
\[\Phi: \SH_{\mathcal{O}}\to\SH_{\tilde{\mathcal{O}}}\]
be defined as in \S\ref{eqref:grouphom}: it is zero on $\SH_{\mathcal{O}, v}$ if $p\nmid v$, and if $p\mid v$ it is given by the substitution \eqref{eq:stoxXi}, followed by the base change along $R_1\to\tilde{R}$. Finally, let $\tilde{\mathcal{O}}[\![x_{[1, v]}]\!]_{\tilde{\loc}}$ be the localization that inverts the elements $f_H(x^i_r-_Fx^i_s)$, for $i\in I$ and $r\neq s$, and let $(\SH_{\tilde{\mathcal{O}}, \tilde{\loc}}, \star^{[p]}_{F_H})$ be the localized shuffle algebra defined as in Definition~\ref{shuffle:F_H(1)}, with the shuffle factor
\begin{equation}\label{eq:facp}
\Big(\fac_{F_H}(f_{H}(x_{A}) \mid
f_{H}(x_{B}); f_{H}(\btau))\Big)^p,
\end{equation}
which is given by the same formula as \eqref{eq:fac}, and where in situation (b) the parameters $f_H(\btau)$ are replaced by $f_H(\tau^0)=\bold{0}$. The multiplication $\star^{[p]}_{F_H}$ is associative, since \eqref{eq:facp} satisfies the analogue of \eqref{eq:biproduct}. If $p=0$ in $\tilde{R}$, then $\star^{[p]}_{F_H}=\star^{(1)}_{F_H}$ by \eqref{eq:fac}. Recall the notion of even and uneven partitions from \S\ref{sec:trivial-def-shuffle}.

\begin{theorem}\label{thm:general}
With the notation above, the following holds in each of the situations (a) and (b).
\begin{enumerate}
\item Assume that $p\cdot\Phi(\fac_F(x_A|x_B; \btau))=0$ for every $v$ with $p\mid v$ and every uneven partition $(A, B)\vdash[1, v]$. Then
\[\Phi: (\SH^H_{\mathcal{O}}, \star_F)\to (\SH_{\tilde{\mathcal{O}}, \tilde{\loc}}, \star^{[p]}_{F_H})\]
is an algebra homomorphism.
\item Assume that $\Phi(\fac_F(x_A|x_B; \btau))=0$ for every $v$ with $p\mid v$ and every uneven partition $(A, B)\vdash[1, v]$. Then
\[\Phi: (\SH_{\mathcal{O}}, \star_F)\to (\SH_{\tilde{\mathcal{O}}, \tilde{\loc}}, \star^{[p]}_{F_H})\]
is an algebra homomorphism.
\end{enumerate}
\end{theorem}
\begin{proof}
We follow the proof of Theorem~\ref{prop:grouphomF} for $\alpha\neq0$ in \S\ref{proofTHM}, whose notation we keep. Lemma~\ref{lem:invert} and its proof hold without change, since they only use that the non-zero elements of $H$ are invertible in $\tilde{R}$; so $\Phi$ extends to the shuffle factors. Cases 1 and 2 are as before. In Cases 3 and 4, consider an uneven partition $(A, B)$ and its translates $(b^k(A), b^k(B))$, $0\leq k\leq p-1$, which are pairwise distinct. Under the assumption of (2), each of the corresponding $p$ summands of $f\star_Fg$ is mapped to zero by $\Phi$. Under the assumption of (1), the elements $f$ and $g$ are $H$-invariant, so by \eqref{eq:facequal} and \eqref{eq:Phiqual} these $p$ summands have the same image under $\Phi$, and their sum is mapped to
\[
p\cdot\Phi\big(f(x_A)g(x_B)\big)\cdot\Phi\big(\fac_F(x_A|x_B; \btau)\big)=0.
\]
Thus, in both cases, only the even partitions in Case 4 contribute to $\Phi(f\star_Fg)$. For an even partition $(A, B)$, the computation in the proof of Theorem~\ref{prop:grouphomF} for $\alpha\neq0$ gives $\Phi(f(x_A)g(x_B))=\Phi(f)(x_{A_0})\Phi(g)(x_{B_0})$ and
\[
\Phi\big(\fac_F(x_A|x_B; \btau)\big)=\Big(\fac_{F_H}(f_{H}(x_{A_0}) \mid
f_{H}(x_{B_0}); f_{H}(\btau))\Big)^p.
\]
This computation uses $[p]_F\xi=0$ and the identity \eqref{eq:ig} over $\tilde{R}$, but not the characteristic of $\tilde{R}$. Summing over the even partitions, we obtain $\Phi(f\star_Fg)=\Phi(f)\star^{[p]}_{F_H}\Phi(g)$.
\end{proof}
\begin{lemma}\label{lem:unevenvanish}
In situation (b), assume that $t^0_i\neq0$ for all $i\in I$. Then $\Phi(\fac_F(x_A|x_B; \tau^0))=0$ for every $v$ with $p\mid v$ and every uneven partition $(A, B)\vdash[1, v]$.
\end{lemma}
\begin{proof}
Since $(A, B)$ is uneven, there are a vertex $i\in I$ and a $\langle b\rangle$-orbit $S\subset[1, v^i]$ which meets both $A^i$ and $B^i$. Write $t^0_i=[c]_F\xi$ with $c\in\{1, \dots, p-1\}$. The distance function $d$ of \S\ref{proofTHM} identifies $S$ with $\bbZ/p$, in such a way that $b$ acts by $d\mapsto d+1$. Since $c$ generates $\bbZ/p$, and since $A^i\cap S$ and $B^i\cap S$ are both non-empty, there is an element $s\in A^i\cap S$ such that $r:=b^c(s)$ lies in $B^i\cap S$. Then $\bar{r}=\bar{s}$ and $d(r)-d(s)\equiv c$ modulo $p$. The numerator of \eqref{equ:fac1} contains the factor $x^i_s-_Fx^i_r+_Ft_i$, and by \eqref{eq:stoxXi} we have
\[
\Phi(x^i_s-_Fx^i_r+_Ft^0_i)=[d(s)-d(r)]_F\xi+_F[c]_F\xi=0.
\]
As the denominators of $\fac_F(x_A|x_B; \tau^0)$ are mapped to invertible elements (Lemma~\ref{lem:invert}), we conclude that $\Phi(\fac_F(x_A|x_B; \tau^0))=0$.
\end{proof}
\begin{example}\label{ex:general}
(1) Assume that $p=0$ in $\tilde{R}$. Then the assumption of Theorem~\ref{thm:general}~(1) holds trivially, and $\star^{[p]}_{F_H}=\star^{(1)}_{F_H}$. In situation (a), Theorem~\ref{thm:general}~(1) is the algebra homomorphism of Theorem~\ref{prop:grouphomF} in the case $\alpha\neq0$.

(2) In situation (b), assume that $t^0_i\neq0$ for all $i\in I$. By Lemma~\ref{lem:unevenvanish}, the assumption of Theorem~\ref{thm:general}~(2) holds, without any assumption on the characteristic of $\tilde{R}$. 
The specialization of the parameters at $p$-torsion points of the formal group is the analogue of the specialization of the quantum parameter at a root of unity. 

For instance, for the Morava $E$-theory of height $n$ and the ring $R_1$ of \eqref{eq:R1Morava}, one can take $\tilde{R}=C^1_{n-1}$ of \eqref{eq:RingC} itself, instead of the quotient $C^1_{n-1}/(p)$ used in Corollary~\ref{cor:MoravaPhi}. Indeed, the map $E^0_n(B\bbZ/p)\to C^1_{n-1}$ of \S\ref{sec:Morava} factors through $R_1$, since $\xi$ is invertible in $C^1_{n-1}$ and $\xi\cdot\langle p\rangle_F(\xi)=[p]_F(\xi)=0$, and the non-zero elements of $H$ are invertible in $C^1_{n-1}$. 


\end{example}
\begin{remark}\label{rmk:variants}
The proofs of Theorem~\ref{thm:general} and Lemma~\ref{lem:unevenvanish} only use the following properties of the shuffle factor: the multiplicativity \eqref{eq:biproduct}; the fact that each factor of $\fac_F(x_A|x_B; \btau)$ is a function of a difference $x_s-_Fx_r$ with $s\in A$ and $r\in B$, so that $\fac_F$ is invariant under the simultaneous translation of all the variables by $\xi$; and, for Lemma~\ref{lem:unevenvanish}, the fact that for each $i\in I$ the shuffle factor vanishes along $x^i_s-_Fx^i_r+_Ft_i=0$, or along $x^i_r-_Fx^i_s+_Ft_i=0$, for $s\in A^i$ and $r\in B^i$ (in the second case, the proof of Lemma~\ref{lem:unevenvanish} applies with $c$ replaced by $-c$). Therefore, the statements remain valid, with the same proofs, in the following variants.
\begin{enumerate}
\item For other normalizations of the shuffle factor: for example, when the factor $\frac{x^i_s-_{F}x^i_r+_Ft_i}{x^i_r-_{F}x^i_s}$ in \eqref{equ:fac1} is replaced by $\frac{x^i_s-_{F}x^i_r+_Ft_i}{x^i_s-_{F}x^i_r}$ or by $\frac{x^i_r-_{F}x^i_s+_Ft_i}{x^i_r-_{F}x^i_s}$; or with a sign twist as in Remark~\ref{rmk:signtwist}, applied to the source and, raised to the $p$-th power, to the target (this works in any characteristic, as $(-1)^{p^2m}=(-1)^{pm}$). In general, the shuffle factor of the target is the image under $\Phi$ of the shuffle factor of an even partition, that is,
\[
\prod_{a, c\in\bbZ/p}\fac(x_{A_0}+_F[a]_F\xi\mid x_{B_0}+_F[c]_F\xi)=\Big(\prod_{k\in\bbZ/p}\fac(x_{A_0}+_F[k]_F\xi\mid x_{B_0})\Big)^p.
\]
\item For the additive and the multiplicative formal group laws, with polynomials in the variables $x^i_s$, respectively Laurent polynomials in the variables $1-x^i_s$, in place of power series. In this setting, $\xi$ need not be topologically nilpotent.

\end{enumerate}
\end{remark}

\begin{remark}\label{rmk:defect}
We explain more explicitly the obstruction to $\Phi$ being an
algebra homomorphism on the whole shuffle algebra. For each $i\in I$, let
\[
\pi_i:=\prod_{a\in H\setminus\{0\}}(t_i+_F a)
\in\tilde{\mathcal O},
\]
with $t_i^0$ in place of $t_i$ in situation (b).
Thus $f_H(t_i)=t_i\pi_i$.

Let $p\mid v$, let $(A, B)\vdash[1, v]$ be an uneven partition, and let $S\subset[1, v^i]$ be a $\langle b\rangle$-orbit which meets both $A^i$ and $B^i$. Then $\Phi(\fac_F(x_A|x_B; \btau))$ is a multiple of $\pi_i$. Indeed, as in the proof of Lemma~\ref{lem:unevenvanish}, for each $k\in\{1, \dots, p-1\}$ there is an element $s\in A^i\cap S$ such that $r:=b^k(s)$ lies in $B^i\cap S$, and then $\Phi(x^i_s-_Fx^i_r+_Ft_i)=t_i+_F[-k]_F\xi$. For different $k$ these are different factors of the numerator of \eqref{equ:fac1}, and their product is mapped to $\pi_i$. The denominators are mapped to invertible elements (Lemma~\ref{lem:invert}). Consequently, by the proof of Theorem~\ref{thm:general},
for all $f,g\in\SH_{\mathcal O}$ we have
\[
\Phi(f\star_F g)\equiv
\Phi(f)\star^{[p]}_{F_H}\Phi(g)
\pmod{(\pi_i\mid i\in I)}.
\]

\Omit{
The following example illustrates the two ways in which
the contributions of uneven partitions vanish.
Let $i\in I$ be a vertex without loops and let
$f\in\SH_{\mathcal O,e_i}$. Then
$\Phi(f)=\Phi(1_{(p-1)e_i})=0$, whereas
\[
\Phi(f\star_F 1_{(p-1)e_i})
=\frac{\pi_i}{c}\Tr_H(f),
\qquad
\Tr_H(f):=\sum_{a\in H}f(x+_F a),
\qquad
c:=\prod_{a\in H\setminus\{0\}}a.
\]
Indeed, \eqref{eq:stoxXi} maps the $p$ variables to
$x+_F[k]_F\xi$, $0\leq k\leq p-1$, and the summand
of~\eqref{mul:starF} in which the variable of $f$ is mapped
to $x+_F[k]_F\xi$ has image
\[
f(x+_F[k]_F\xi)\prod_{j=1}^{p-1}
\frac{[-j]_F\xi+_F t_i}{[j]_F\xi}
=\frac{\pi_i}{c}\cdot f(x+_F[k]_F\xi).
\]

Thus, in characteristic $p$, the right hand side of the
trace formula vanishes for $H$-invariant $f$, since
$\Tr_H(f)=pf=0$. On the other hand, if $\pi_i=0$, it
vanishes for arbitrary $f$ in any characteristic.
These correspond respectively to the two cases of
Theorem~\ref{thm:general}.

Moreover, taking $f(x)=\prod_{a\in H\setminus\{0\}}(x+_F a)$,
we have $f(0)=c$ and $f(a)=0$ for every non-zero $a\in H$.
Evaluating at $x=0$ gives
$
\left.\Phi(f\star_F 1_{(p-1)e_i})\right|_{x=0}=\pi_i.
$
Hence, for each vertex $i$ without loops, the condition
$\pi_i=0$ is also necessary for $\Phi$ to be multiplicative
on the whole shuffle algebra.
}

In situation (b), the condition $\pi_i=0$ is equivalent to
$t_i^0\neq0$, recovering Lemma~\ref{lem:unevenvanish}.
In situation (a), each $\pi_i$ is a unit, since its
constant term $\prod_{a\in H\setminus\{0\}}a$ is
invertible. Thus the above congruence is vacuous
in the formal power series setting. 
The congruence is nontrivial in the polynomial
setting of Remark~\ref{rmk:variants}(2), when the
quantization parameters are also polynomial variables.

For the additive formal group law,
$
\pi_i=t_i^{p-1}-\xi^{p-1}
=\prod_{j=1}^{p-1}(t_i-j\xi).
$
Thus $\Phi$ is multiplicative on the whole shuffle algebra
whenever $t_i\in H\setminus\{0\}$ for all $i\in I$, without
requiring the individual parameters $\tau_\beta$, $t_h$ and
$t_{h^*}$ to lie in $H$. For the weights of Remark~\ref{rmkYZ14}, we have
$t_i=\tau_1+\tau_2$ for all $i\in I$.
Thus the condition $t_i\in H\setminus\{0\}$
for all $i\in I$ is equivalent to
\[
\tau_1+\tau_2=j\xi
\quad\text{for some }j\in\{1,\ldots,p-1\}.
\]\end{remark}
\newcommand{\arxiv}[1]
{\texttt{\href{http://arxiv.org/abs/#1}{arXiv:#1}}}
\newcommand{\doi}[1]
{\texttt{\href{http://dx.doi.org/#1}{doi:#1}}}
\renewcommand{\MR}[1]
{\href{http://www.ams.org/mathscinet-getitem?mr=#1}{MR#1}}

\end{document}